\documentclass[oneside,11pt]{amsart}

\usepackage{amssymb,amsfonts,amsmath,amsthm}
\usepackage{mathtools,amscd}
\usepackage[T1]{fontenc}
\usepackage{lmodern}
\usepackage{microtype}
\usepackage[a4paper,margin=3cm,top=2.8cm,bottom=2.75cm,headsep=9mm]{geometry}
\usepackage{enumitem}
\usepackage{url}
\usepackage{color}
\usepackage[colorlinks]{hyperref}
\hypersetup{
pdfauthor={Pengfei Huang and Tao Su},
pdftitle={Trace coordinates at infinity and the geometric P=W conjecture},
bookmarksnumbered,
pdfstartview={FitH},
breaklinks=true,
linkcolor=blue,
urlcolor=blue,
citecolor=blue,
bookmarksdepth=2
}
\usepackage[nameinlink,capitalise,noabbrev]{cleveref}

\allowdisplaybreaks
\newtheorem{thm}{Theorem}[section]
\newtheorem{cor}[thm]{Corollary}
\newtheorem{prop}[thm]{Proposition}
\newtheorem{lem}[thm]{Lemma}

\theoremstyle{definition}

\newtheorem{constr}[thm]{Construction}
\newtheorem{setting}[thm]{Setting}
\newtheorem{example}[thm]{Example}

\theoremstyle{remark}
\newtheorem{rem}[thm]{Remark}

\numberwithin{equation}{section}

\crefname{thm}{theorem}{theorems}
\Crefname{thm}{Theorem}{Theorems}
\crefname{prop}{proposition}{propositions}
\Crefname{prop}{Proposition}{Propositions}
\crefname{lem}{lemma}{lemmas}
\Crefname{lem}{Lemma}{Lemmas}
\crefname{cor}{corollary}{corollaries}
\Crefname{cor}{Corollary}{Corollaries}
\crefname{defn}{definition}{definitions}
\Crefname{defn}{Definition}{Definitions}
\crefname{constr}{construction}{constructions}
\Crefname{constr}{Construction}{Constructions}
\crefname{setting}{setting}{settings}
\Crefname{setting}{Setting}{Settings}
\crefname{example}{example}{examples}
\Crefname{example}{Example}{Examples}
\crefname{rem}{remark}{remarks}
\Crefname{rem}{Remark}{Remarks}

\renewcommand{\Re}{\operatorname{Re}}

\newcommand{\C}{\mathbb C}
\newcommand{\R}{\mathbb R}
\newcommand{\Z}{\mathbb Z}
\newcommand{\Q}{\mathbb Q}
\newcommand{\id}{\mathrm{id}}
\newcommand{\tr}{\operatorname{tr}}
\newcommand{\ev}{\mathrm{ev}}
\newcommand{\Dol}{\mathrm{Dol}}
\newcommand{\B}{\mathrm B}
\newcommand{\SL}{\mathrm{SL}}
\newcommand{\GL}{\mathrm{GL}}
\newcommand{\PGL}{\mathrm{PGL}}
\newcommand{\ord}{\mathrm{ord}}
\newcommand{\Div}{\mathrm{div}}
\newcommand{\cA}{\mathcal A}
\newcommand{\cS}{\mathcal S}
\newcommand{\cU}{\mathcal U}
\newcommand{\cT}{\mathcal T}
\newcommand{\cL}{\mathcal L}

\title[Trace coordinates and geometric $P=W$]{Trace Coordinates at Infinity and the\\ Geometric $P=W$ Conjecture}
\author{Pengfei Huang}
\address{School of Mathematics, Nanjing University, Nanjing 210093, China}
\email{pfhwangmath@gmail.com}
\author{Tao Su}
\address{Beijing Institute of Mathematical Sciences and Applications, Beijing, China}
\email{sutao@bimsa.cn}
\date{}
\begin{document}
\pagenumbering{arabic}
\raggedbottom
\begin{abstract}
Let $X$ be a compact Riemann surface of genus $g\geq 2$ and let $G$ be either $\SL_n(\C)$ or $\GL_n(\C)$, $n\geq 2$. We prove the geometric $P=W$ conjecture for the character variety $M_{\mathrm B}^d(X,G)$ in every degree $d$. Near any prescribed smooth cyclic direction, traces in the standard representation form holomorphic coordinates at infinity, and their growth over an arbitrarily small ball of directions determines the homotopy class of the comparison map. Along each nearby ray, the space of logarithmic limits of Hitchin fibers has dimension equal to the rank of the lattice of relations among the real periods.
\end{abstract}
\maketitle

\setcounter{tocdepth}{1}
\begingroup
\small
\tableofcontents
\endgroup
\vspace{-1em}

\section{Introduction}\label{sec:introduction}

\subsection{Character varieties and Higgs bundles}\label{sec:intro-setting}

Let $X$ be a compact Riemann surface of genus $g\geq2$ with canonical bundle $K_X$, and let $G$ be either $\SL_n(\C)$ or $\GL_n(\C)$, $n\geq2$. Fix $x\in X$ and choose standard generators of $\pi_1(X\setminus\{x\})$ whose product of commutators is a positive meridian about $x$. For $d\in\Z$ and $\zeta=\exp(2\pi\mathrm i d/n)$, let
$$
 M=M_\B^d(X,G)=\Bigl\{(A_1,B_1,\ldots,A_g,B_g)\in G^{2g}\ \Big|\ \prod_{i=1}^g[A_i,B_i]=\zeta\,\id\Bigr\}\Big/\!\!\Big/G
$$
be the \emph{character variety of degree $d$}. Its points are the conjugacy classes of semisimple representations of $\pi_1(X\setminus\{x\})$ with monodromy $\zeta\,\id$ around $x$. For $d=0$ we recover the ordinary character variety $M_\B(X,G)=\mathrm{Hom}(\pi_1(X),G)/\!/G$.

On the Dolbeault side, let $M_\Dol^d(X,G)$ be the moduli space of polystable Higgs bundles $(E,\varphi)$ of rank $n$ and degree $d$, with $\det E\cong\mathcal O_X(dx)$ and $\tr\varphi=0$ in the special linear case. The nonabelian Hodge correspondence of Hitchin, Donaldson, Corlette and Simpson \cite{Cor88,Don87,Hit87,Sim88,Sim90,Sim92,Sim94a,Sim94b} gives a homeomorphism of moduli spaces (\Cref{sec:nah})
$$
\Psi:M_\Dol^d(X,G)\longrightarrow M.
$$

Write $\det(\lambda\,\id-\varphi)=\lambda^n+\sum_{j=1}^n a_j\lambda^{n-j}$. The \emph{Hitchin map} \cite{Hit87b,Nit91} is
\begin{align*} h: M_\Dol^d(X,G)&\longrightarrow\cA_G=\bigoplus_{j=j_0}^n H^0(X,K_X^{\otimes j})\\ (E,\varphi)&\longmapsto(a_j)_{j\geq j_0},
\end{align*}
where $j_0=2$ for $\SL_n(\C)$ and $j_0=1$ for $\GL_n(\C)$. Let $b=\dim_\C\cA_G$ and $N=\dim_\C M$. Then $h$ is proper and $N=2b$ (\Cref{prop:moduli}).

\subsection{The geometric \texorpdfstring{$P=W$}{P=W} conjecture}\label{sec:intro-conjecture}

Katzarkov, Noll, Pandit and Simpson \cite[Conjecture~5]{KNPS15}, \cite[Conjecture~11.1]{Sim16} conjectured that, near infinity, $\Psi$ relates the Hitchin fibration to the combinatorics of the boundary of a compactification of $M$. Fix a Hermitian norm on $\cA_G$ for which the summands are mutually orthogonal. Let $S(\cA_G)$ be its unit sphere and consider the \emph{radial Hitchin map}
$$
 \chi=\frac{h}{\|h\|}: U_\Dol=\{\|h\|>R\}\longrightarrow S(\cA_G).
$$

On the Betti side, let $(Y,D)$ be a projective divisorial log terminal (dlt) compactification of $M$ with reduced boundary $D=Y\setminus M=\sum_iD_i$. The \emph{dual boundary complex} $\Delta(D)$ has one vertex for each $D_i$ and one $(k-1)$-simplex for each connected component of a nonempty intersection of $k$ distinct $D_i$. On a deleted neighborhood $U_\B$ of $D$, a partition of unity subordinate to small neighborhoods of the $D_i$ provides the barycentric coordinates of the \emph{boundary evaluation} $\ev:U_\B\to\Delta(D)$ (\Cref{constr:evaluation}). The homotopy class of $\ev$ near infinity is independent of the choices (\Cref{lem:evindependent}).

For every such $(Y,D)$, the conjecture asks for a homotopy equivalence $\Phi$ making the following diagram commute up to homotopy near infinity \cite[Conjecture~4.2.7]{MMS22}.
\begin{equation}\label{eq:square}
 \begin{CD}
 U_\Dol @>{\Psi}>> U_\B\\
 @V{\chi}VV @VV{\ev}V\\
 S(\cA_G) @>{\Phi}>> \Delta(D)
 \end{CD}
\end{equation}

\begin{thm}\label[thm]{thm:main}
For every $d\in\Z$, the geometric $P=W$ conjecture holds for $M_\B^d(X,G)$. For a fixed boundary evaluation, $\Phi$ is unique up to homotopy.
\end{thm}

By Hardt's triviality theorem, we may choose $R\gg0$ and $U_\B$ so that $\Psi(U_\Dol)\hookrightarrow U_\B$ is a homotopy equivalence (\Cref{sec:proofmain}).

\subsection{Relation with our work on reductive groups}\label{sec:intro-reductive}

Our local argument works in every degree; in degree zero it gives a new proof of the comparison in \cite[Theorem~A]{Red} for $\SL_n(\C)$ and $\GL_n(\C)$. Tensoring by $\mathcal O_X(kx)$ identifies the Hitchin fibrations in degrees $d$ and $d+kn$ compatibly with $\Psi$ (\Cref{sec:nah}), so we may assume $0\leq d<n$.

For $0<d<n$, the twist corresponds to $M_1=\zeta^{-1}\id$ at $x$ in \cite[Definitions~2.1 and~2.2]{Red}. The determinant of $M_1$ on an $r$-dimensional subspace is one precisely when $n/\gcd(n,d)$ divides $r$. Thus the intrinsic genericity assumption \textup{(H2)} for marked curves holds if and only if $\gcd(n,d)=1$. \Cref{thm:main} also covers the nongeneric twists, the first of which is $n=4$, $d=2$.


Both proofs use an ordered cover and compare a regular Hitchin fiber with a meridian torus. In \cite[Theorem~B(1)]{Red} we first recovered the normalized Hitchin coefficients on the entire logarithmic boundary. We then used the local comparison over a small ball of Hitchin directions to compute the degree of the resulting map \cite[Section 3.4]{Red}.

\smallskip

\noindent\textbf{Question:} \emph{Can one compare $\ev\circ\Psi$ with $\chi$ on a whole neighborhood of infinity by studying $\Psi$ near a single direction in the Hitchin base?}

\smallskip


\Cref{thm:criterion,thm:degree} give an affirmative answer to this question. We use the growth of $N$ traces in the standard representation over an arbitrarily small ball about any prescribed smooth cyclic direction (\Cref{prop:tests}). For the model $(Y_0,D_0)$ in \Cref{thm:pl}, collapsing the complement of a suitable ball in $\Delta(D_0)$ gives a map $\beta: \Delta(D_0)\to S(\cA_G)$. The reverse inclusion in the proof of \Cref{thm:criterion} ensures that $\beta\circ\mathrm{ev}_0\circ\Psi\simeq\chi$ on a whole neighborhood of infinity. Since the general Hitchin fiber is connected, we have $|\deg\beta|=1$. By \Cref{thm:pl} we may take a homotopy inverse of $\beta$ for $\Phi$ on this model.

The maximum moduli of regular functions on these fibers embed a smaller concentric closed ball into $\Delta(D_0)$. This embedding extends to a homeomorphism, and every such extension makes \eqref{eq:square} homotopy commutative (\Cref{thm:open} and \Cref{cor:extension}).

\subsection{The dual boundary complex}\label{sec:intro-boundary}

The homotopy equivalence in \eqref{eq:square} implies that $\Delta(D)$ has the homotopy type of $S^{N-1}$. For log Calabi--Yau compactifications, we prove the following stronger result, which in degree zero answers \cite[Conjecture~1.3.1]{MMS22} for the groups considered here.

\begin{thm}\label[thm]{thm:pl}
The character variety $M_\B^d(X,G)$ admits a projective $\Q$-factorial dlt compactification $(Y_0,D_0)$ with $K_{Y_0}+D_0\sim0$ and $Y_0$ of Fano type. For every projective dlt compactification $(Y,D)$ with $K_Y+D\equiv 0$, the dual complex $\Delta(D)$ is piecewise linearly homeomorphic to $S^{N-1}$.
\end{thm}

To prove \Cref{thm:pl}, we cut $X$ into pairs of pants and order the eigenvalues of the monodromy along each cutting circle. Let $\omega$ be the Goldman symplectic form for the trace pairing on the irreducible locus of $M$ \cite{Gol84,GHJW} and let $\Omega=\omega^b/b!$. For $\SL_n(\C)$, the pullback of $\Omega$ to the ordered cover is a constant multiple of a product of logarithmic differentials of torus coordinates (\Cref{prop:ordered}). After a piecewise linear change of coordinates on the cone of valuations, the symmetric group at each cutting circle acts by simultaneous permutations on two copies of the space of real traceless diagonal matrices, one coming from the eigenvalues and the other from the gluings, while all remaining directions are fixed. By a theorem of Lange \cite{Lan16}, the quotient is piecewise linearly homeomorphic to $\R^N$. For $\GL_n(\C)$, the determinant contributes $2g$ further fixed directions. For general reductive groups, see \cite[Appendix~C]{Red}.

\subsection{Trace coordinates at infinity}\label{sec:intro-traces}

To see how the comparison map arises, consider first the case $G=\GL_1(\C)$ and $d=0$. Then $M=(\C^\times)^{2g}$ with coordinates $y_i=\rho(c_i)$ for a symplectic basis $c_1,\ldots,c_{2g}$ of $H_1(X,\Z)$. On the Dolbeault side, $M_\Dol=\mathrm{Pic}^0(X)\times H^0(X,K_X)$. Identifying the Hitchin base with $H^0(X,K_X)$ by $a_1\mapsto-a_1$, we have $h(\mathcal P,\theta)=\theta$. The flat connection corresponding to $(\mathcal P,\theta)$ is $\nabla+\theta+\bar\theta$, where $\nabla$ is the unitary flat connection on $\mathcal P$. Hence
\begin{equation}\label{ex:rankone}
 \log|y_i|=-2\Re\int_{c_i}\theta,\qquad 1\leq i\leq 2g,
\end{equation}
while the arguments of the $y_i$ are the holonomies of $\nabla$. Thus $\Psi(h^{-1}(\theta))$ is the real torus $\{\log|y|=L(\theta)\}$, where $L(\theta)=(-2\Re\int_{c_i}\theta)_i$ and $L:H^0(X,K_X)\to\R^{2g}$ is an $\R$-linear isomorphism by Hodge theory.

Compactify $M$ by $(\mathbb P^1)^{2g}$. The boundary components are $\{y_i=0\}$ and $\{y_i=\infty\}$, and the dual complex is the boundary of the cross-polytope with vertices $\pm e_i$. Truncating the positive and negative parts of the logarithms at a fixed threshold shows that the boundary evaluation is homotopic near infinity to $y\mapsto\log|y|/\|\log|y|\|_1$. Hence \eqref{eq:square} commutes up to homotopy with the homeomorphism $\Phi(\theta)=L(\theta)/\|L(\theta)\|_1$. This is the rank-one case of \cite[Theorem~4.4.1]{MMS22}.

In higher rank, traces of holonomies along suitable loops play the role of the coordinates $y_i$. Along each loop chosen in \Cref{sec:traces}, one eigenvalue of the holonomy dominates the others exponentially, which gives an analogue of \eqref{ex:rankone} up to an exponentially small error.

To state the local result, we use the weighted $\R_{>0}$-action on $\cA_G$ and the corresponding fibers in $M$,
$$
 t\cdot a=(t^ja_j)_j,\qquad F_{t,a}=\Psi\bigl(h^{-1}(t\cdot a)\bigr),\qquad t>0,\ a\in\cA_G.
$$
For $a\ne0$, the function $t\mapsto\|t\cdot a\|$ increases strictly from zero to infinity. Thus every nonzero $a\in\cA_G$ can be written uniquely as $a=t\cdot q$ with $t>0$ and $q\in S(\cA_G)$. For $z\in M$, we accordingly write $h(\Psi^{-1}(z))=t(z)\cdot q(z)$ whenever the left-hand side is nonzero, and set $t(z)=0$ otherwise. The \emph{weighted radial map} $q\circ\Psi$ is homotopic to $\chi$ near infinity (\Cref{sec:polar}).

\begin{samepage}
A point $q\in S(\cA_G)$ is a \emph{cyclic direction} if the spectral curve of $q$ has equation
$$
 (\lambda-\omega_0)^n=Q,\qquad \omega_0\in H^0(X,K_X),\quad Q\in H^0(X,K_X^{\otimes n}),
$$
where $Q$ has only simple zeros and $\omega_0=0$ in the special linear case. The spectral curve of a cyclic direction is a smooth connected cyclic cover of $X$, and the cyclic directions form a nonempty connected subset of $S(\cA_G)$ (\Cref{sec:directed}).
\end{samepage}

A \emph{sector} in $(\C^\times)^N$ is the inverse image of a truncated open cone in $\R^N_{>0}$ under the map $y\mapsto\log|y|=(\log|y_i|)_i$ (\Cref{sec:sector}).

\begin{thm}\label[thm]{thm:app}
Let $q_*$ be a cyclic direction. There are closed curves $\alpha_1,\ldots,\alpha_N$ in $X\setminus\{x\}$ and an open neighborhood $U$ of $q_*$ in $S(\cA_G)$ with the following properties.
\begin{enumerate}[label=\textup{(\roman*)}]
\item The traces $f_i([\rho])=\tr\rho(\alpha_i)$ in the standard representation map an open subset $V\subset M$ biholomorphically onto a sector.
\item For every $q\in U$ and every sufficiently large $t$, the fiber $F_{t,q}$ lies in $V$ and the inclusion $F_{t,q}\hookrightarrow V$ is a homotopy equivalence.
\item There are $c>0$ and smooth positive functions $L_1,\ldots,L_N$ on $U$ such that, uniformly on $F_{t,q}$ for $q\in U$ and $t\to\infty$,
\begin{equation}\label{eq:introasymptotics}
 \log|f_i|=tL_i(q)+O(e^{-ct}),\qquad L_i(q)=-2\Re\int_{\gamma_{i,q}}\lambda_q .
\end{equation}
Here $\lambda_q$ is the tautological one-form on the spectral curve $\Sigma_q$ and $\gamma_{i,q}$ is a suitable lift of $\alpha_i$ to $\Sigma_q$.
\end{enumerate}
\end{thm}

In \cite[Proposition~11.1]{Red} we obtained a finite covering over a suitable sector, computed its degree as the index of the winding lattice and described a local inverse of the limiting Hitchin map. In \Cref{thm:app} we prescribe the cyclic direction $q_*$ and choose traces in the standard representation for which this index is one.

We represent an integral basis of the character lattice of the Hitchin fiber by directed curves on the cyclic cover (\Cref{lem:directed}). In the special linear case, we take homology classes modulo transfers of cycles on $X$. Along each curve, one branch gives strictly larger exponential growth than the others. Mochizuki's asymptotic decoupling estimates, in the local form due to Sagman and Smillie \cite{Moc16,SS26}, then give \eqref{eq:introasymptotics} (\Cref{prop:tests}). The real periods give local coordinates on the Hitchin base (\Cref{sec:periods}), and the arguments of the traces induce an integral basis of the first cohomology of the fiber (\Cref{prop:tracebasis}). Hence the traces map $V$ biholomorphically onto the sector (\Cref{prop:sector}).

\subsection{The comparison map}\label{sec:intro-comparison}

For the homotopy comparison, a uniform error of $o(t)$ in \eqref{eq:introasymptotics} suffices. After passing to a smaller ball, possibly with a different center, the fibers converge in a suitable compactification to a point where $N$ boundary components meet. The relative rates of approach to the components determine the direction in this ball. Conversely, every point sufficiently near the crossing whose rates correspond to a smaller ball lies over the original ball. This lets us collapse the complements of two balls, one on each side (\Cref{thm:criterion}). For $(Y_0,D_0)$ as in \Cref{thm:pl} we obtain a map $\beta:\Delta(D_0)\to S(\cA_G)$ with
$$
 \beta\circ\ev_0\circ\Psi\simeq\chi .
$$
The absolute degree of $\beta$ is the number of connected components of a general fiber (\Cref{thm:degree}). Here the Hitchin fibers with smooth spectral curve are connected in every degree. Thus $|\deg\beta|=1$, and \Cref{thm:pl} implies that $\beta$ is a homotopy equivalence.

We now describe a homotopy inverse of $\beta$ near the prescribed directions. Let $\cU\subset S(\cA_G)$ be the union of the admissible balls about cyclic directions, allowing all choices of the curves (\Cref{sec:periods}). For $q\in\cU$ and $0\neq p\in\C[M]$ consider
$$
 v_q(p)=-\lim_{t\to\infty}\frac1t\log\max_{z\in F_{t,q}}|p(z)|.
$$

\begin{thm}\label[thm]{thm:open}
For every $q\in\cU$ and $0\neq p\in\C[M]$ the limit $v_q(p)$ exists, and $v_q$ extends to a valuation of $\C(M)$ in the skeleton $\cS(\C(M),\Omega)\cong\mathrm{Cone}(\Delta(D_0))$ of \eqref{eq:sk}. The map
$$
 j:\cU\longrightarrow\Delta(D_0),\qquad q\longmapsto[v_q],
$$
is an open embedding. In rank two, $\cU$ is precisely the set of directions with smooth spectral curve.
\end{thm}

Explicitly, $v_q(p)$ is minus the largest weight $\langle m,L(q)\rangle$ of a monomial $y^m$ occurring in the Laurent expansion of $p$ in the trace coordinates (\Cref{prop:cone}).

\begin{cor}\label[cor]{cor:extension}
Let $B\subset\cU$ be a nonempty finite union of pairwise disjoint closed round balls of positive radius. Then $j|_B$ extends to a homeomorphism $\Phi:S(\cA_G)\to\Delta(D_0)$, and every such extension makes \eqref{eq:square} homotopy commutative for $(Y_0,D_0)$.
\end{cor}

\subsection{Logarithmic limits and further applications}\label{sec:intro-applications}

Fix $q\in\cU$. A transverse common zero on $(S^1)^N$ of the initial forms of finitely many regular functions gives a common zero on $F_{t,q}$ for all sufficiently large $t$ (\Cref{prop:intersection}). We also compute the leading term of the normalized Goldman brackets $\{f_i,f_j\}/(f_if_j)$ in terms of the intersection pairings on the spectral curve and on $X$ (\Cref{prop:goldmantrace}). For every Hitchin fiber $F$ with smooth spectral curve, \Cref{cor:period} gives
$$
 \left|\int_{\Psi(F)}\Omega\right|=(2\pi)^Nn^{g\delta_G},
 \qquad \delta_{\SL_n}=1,\quad \delta_{\GL_n}=0.
$$

Our last application concerns the \emph{logarithmic limits} of Hitchin fibers. Let $\cL_q^0$ be the space of pointwise cluster limits of $p\mapsto |p(z_t)|^{1/t}$ on $\C[M]$ as $t\to\infty$ with $z_t\in F_{t,q}$. Allowing $z_t\in F_{t,a_t}$ with $a_t\to q$ gives a space $\cL_q$ containing $\cL_q^0$. Let $r(q)$ be the rank of the lattice of integral relations among the real periods $L_i(q)$. By \Cref{thm:retraction}, the two spaces have the same covering dimension
$$
 \dim\cL_q^0=\dim\cL_q=r(q).
$$
If the $L_i(q)$ are linearly independent over $\Q$, both spaces consist of the single point $e^{-v_q}$. If $r(q)>0$, then $\cL_q^0\subsetneq\cL_q$. Every integer from $0$ to $N-1$ occurs as $r(q)$ in every nonempty open subset of $\cU$ (\Cref{rem:allranks}).

The exponentially small error in \eqref{eq:introasymptotics} allows us to compute $\dim\cL_q^0$ for a fixed ray. For a nonzero integral relation $m$ among the $L_i(q)$, an estimate of the form \cite[(11.1)]{Red} gives $\log |f^m|=O(1)$. By \eqref{eq:introasymptotics} we have $\log|f^m|=O(e^{-ct})$ on $F_{t,q}$. By \Cref{prop:tracebasis} we may vary the argument of $f^m$ on the scale $e^{-\epsilon t}$, $0<\epsilon<c$, to prescribe the rate at which $f^m$ approaches one. Applying this to a basis of the lattice of relations gives a cube of the required dimension in $\cL_q^0$ (\Cref{prop:periodcriterion}).

As $a$ varies in a small neighborhood of $q$ in $\cA_G$, the spaces $\cL_a$ are pairwise disjoint and their union is open in the space of logarithmic limits. In trace coordinates, the projection $\xi\mapsto a$ is given by tropicalization followed by the inverse of the real period map (\Cref{sec:limitdimension}). We construct a strong deformation retraction of each $\cL_a$ onto its unique point on the skeleton. In \Cref{sec:global} we apply \cite[Theorem~B(1)]{Red} to a finite quotient of $M$ to extend this projection to the whole space of logarithmic limits.

\subsection{Related work}\label{sec:intro-related}

Mauri, Mazzon and Stevenson proved the geometric $P=W$ conjecture for compact curves in rank one and for $\SL_n(\C)$ and $\GL_n(\C)$ in genus one \cite[Theorems~4.4.1 and~5.4.1]{MMS22}. For their results on the topology of the dual complex, see \cite[Section~7]{MMS22} and the erratum \cite{MMS23}. In rank two and degree zero we proved the conjecture in \cite[Theorem~1.1]{HS26} using the limiting quadratic differential of Daskalopoulos, Dostoglou and Wentworth \cite[Main Theorem and Section~4]{DDW00} and, for $\GL_2(\C)$, the determinant character. For the ordinary $\mathrm{SL}_2(\mathbb C)$-character variety, Ayilliath-Kutteri, Farajzadeh-Tehrani and Frohman \cite[Theorem~1.5]{AFT25} used multicurves to construct a compactification for which the intersection complex of the boundary is a sphere. Arg\"uz and Bousseau \cite[Theorem~3.8(i)]{AB26} proved that the resulting pair is log canonical and log Calabi--Yau. For punctured curves, Simpson \cite[Theorem~1.1]{Sim16} computed the homotopy type of the dual complex for $\mathrm{SL}_2(\mathbb C)$ on a punctured sphere under a genericity assumption. For nonempty $\GL_n(\C)$-character varieties with generic semisimple conjugacy classes, at least one of which is regular semisimple, see the second author \cite[Theorem~3.10]{Su26}.

Szab\'o proved the comparison for Painlev\'e VI with nilpotent Higgs residues \cite[Theorem~1]{Sza19}. For smooth Painlev\'e surfaces, N\'emethi and Szab\'o gave a proof by plumbing under their assumption on the comparison diffeomorphism \cite[Theorem~1]{NS22}. In rank three, Eper and Szab\'o proved the comparison for the $\widetilde E_6$ case on the three-punctured sphere \cite[Theorem~1.1]{ES26}. The comparison of a Hitchin fiber with a torus near a boundary crossing appears in Szab\'o's work on the five-punctured sphere \cite[Section~6.2]{Sza23} and in \cite[Proposition~6.3]{ES26}. For the relation with the weight filtration, see \cite{Har24,Sza23}.

The cohomological $P=W$ conjecture of de Cataldo, Hausel and Migliorini \cite{dCHM12} relates the perverse filtration of the Hitchin map to the weight filtration of the character variety. For $\GL_n(\C)$ in coprime rank and degree it was proved in \cite{MS24,HMMS26}; see also \cite{MSY25}. Szab\'o proved it for the Painlev\'e spaces \cite{Sza21}, and in genus two and rank two Felisetti and Mauri \cite{FM22} proved both $P=W$ and $\mathrm{PI}=\mathrm{WI}$ for ordinary character varieties. For the intersection cohomology of character varieties of reductive groups, see the second author \cite{SuPW26} for intrinsically generic data at the punctures and the preprint of Fu \cite{Fu26} for compact curves.

\medskip
\noindent\textit{Organization and conventions.} \Cref{sec:local} proves the local criterion and the degree formula. In \Cref{sec:traces} we recall the spectral description of the Hitchin fibers and construct the trace coordinates of \Cref{thm:app}. In \Cref{sec:dualcomplexproof} we prove \Cref{thm:pl,thm:main}, using \cite[Lemmas~3.3 and~C.1]{Red} on the Goldman form and on valuations under finite extensions. \Cref{sec:application} proves \Cref{thm:open} and \Cref{cor:extension} and contains the applications to equations and to the Goldman form. We study the logarithmic limits of Hitchin fibers in \Cref{sec:limits}.

Varieties are defined over $\C$, and dimensions are complex unless stated otherwise. For $y\in(\C^\times)^N$ we write $\log|y|=(\log|y_i|)_i\in\R^N$ and $\arg y=(y_i/|y_i|)_i\in(S^1)^N$, and for $m\in\Z^N$ and $v\in\R^N$ we write $y^m=\prod_iy_i^{m_i}$ and $\langle m,v\rangle=\sum_im_iv_i$. A \emph{neighborhood of infinity} in a variety is the complement of a compact subset, and a homotopy holds \emph{near infinity} if it holds on some neighborhood of infinity. Shrinking a ball means passing to a nonempty open subball, not necessarily concentric unless the center is specified. Paths are composed from right to left, so that parallel transport along loops defines representations of fundamental groups (\Cref{sec:nah}).

\section{A local comparison and the degree of the boundary map}\label{sec:local}

Let $M$ be an irreducible normal quasi-projective variety of dimension $N\geq2$, which we assume to be $\Q$-factorial with Kawamata log terminal singularities. We show that $N$ regular functions with prescribed logarithmic growth on the fibers over a ball of directions suffice to compare the boundary evaluation with the direction map near infinity (\Cref{thm:criterion}). For a projective morphism on a variety homeomorphic to $M$, we relate the degree of the resulting map to the number of connected components of a general fiber (\Cref{thm:degree}).

\subsection{The dual complex and the boundary evaluation}\label{sec:evaluation}

We recall some facts about dlt pairs \cite[Definitions~2.34 and~2.37]{KM98}, \cite[Section~2]{dFKX17}. For a normal variety $Y$ and a boundary $\Q$-divisor $D$ with $\Q$-Cartier $K_Y+D$, write $K_{Y'}+D'=\pi^*(K_Y+D)$ on a proper birational model $\pi:Y'\to Y$ with $Y'$ normal. The \emph{log discrepancy} of a prime divisor $E$ on $Y'$ is $A_{Y,D}(E)=1-\mathrm{coeff}_E(D')$. The pair is \emph{log canonical} if all log discrepancies are nonnegative and \emph{Kawamata log terminal} (klt) if they are positive. The variety $Y$ has \emph{canonical singularities} if $K_Y$ is $\Q$-Cartier and $A_{Y,0}(E)\geq1$ for every exceptional prime divisor $E$ over $Y$. For a log canonical pair, the images of the divisors of log discrepancy zero are the \emph{log canonical centers}. The pair is \emph{divisorial log terminal} (dlt) if it is log canonical and has simple normal crossings at the generic point of each log canonical center. A projective variety $Y$ is of \emph{Fano type} if $(Y,B)$ is klt and $-(K_Y+B)$ is ample for some effective $\Q$-divisor $B$.

Let $(Y,D)$ be a projective dlt compactification of $M$ with reduced boundary $D=\sum_iD_i$. A \emph{stratum} is a connected component $Z$ of a nonempty intersection $D_I=\bigcap_{i\in I}D_i$. Each such $Z$ is irreducible of codimension $|I|$, and the strata are precisely the log canonical centers of $(Y,D)$ \cite[Definition~8 and the discussion following it]{dFKX17}. In particular, a point through which $N$ components pass is a simple normal crossing. We call it a \emph{full crossing} and call the real torus $\{|z_j|=\epsilon_j,\ 1\leq j\leq N\}$ a \emph{meridian}, where the $z_j$ are local equations of the components and the $\epsilon_j$ are sufficiently small positive numbers. Up to sign, the homology class of a meridian is independent of the choices.

The \emph{dual complex} $\Delta(D)$ is the regular $\Delta$-complex with one $(|I|-1)$-simplex $\sigma_Z$, with vertices indexed by $I$, for each connected component $Z$ of $D_I$. For $\varnothing\neq J\subseteq I$ the face spanned by $J$ corresponds to the component of $D_J$ containing $Z$. Thus the face poset consists of the strata ordered by reverse inclusion. The complex is simplicial when all nonempty intersections are irreducible.

\begin{constr}\label[constr]{constr:evaluation}
Choose open neighborhoods $N_Z\subset Y$ of the strata such that $N_Z\subseteq N_{Z'}$ if $Z\subseteq Z'$ and $N_Z\cap N_{Z'}=\varnothing$ if $Z\cap Z'=\varnothing$. Take open neighborhoods $U_i$ of $D_i$ so small that
\begin{equation}\label{eq:nbhds}
\bigcap_{i\in I}U_i\subseteq\bigcup_{Z\in\pi_0(D_I)} N_Z
\end{equation}
for every nonempty $I$. These choices are possible by compactness and may be made semialgebraic. Let $(\rho_i)$ be a partition of unity on $U_\B=(\bigcup_iU_i)\setminus D$ subordinate to $(U_i\setminus D)_i$. For $y\in U_\B$ let $I(y)=\{i:\rho_i(y)>0\}$. By \eqref{eq:nbhds} and disjointness, there is a unique component $Z(y)$ of $D_{I(y)}$ with $y\in N_{Z(y)}$. The \emph{boundary evaluation} $\ev(y)$ is the point of $\sigma_{Z(y)}$ with barycentric coordinates $(\rho_i(y))_{i\in I(y)}$.
\end{constr}

For $y'$ close to $y$ we have $I(y')\supseteq I(y)$. If $Z''$ is the component of $D_{I(y)}$ containing $Z(y')$, then $y'\in N_{Z''}\cap N_{Z(y)}$, so $Z''=Z(y)$. Thus $\sigma_{Z(y)}$ is a face of $\sigma_{Z(y')}$, proving continuity. When all nonempty intersections are irreducible, this is the construction of \cite[Section~4.2]{MMS22}, except that any subordinate partition of unity suffices here (cf.\ \cite[Lemma~4.3.4]{MMS22}).

\begin{lem}\label[lem]{lem:evindependent}
Any two boundary evaluations of $(Y,D)$ obtained from \Cref{constr:evaluation} are homotopic on a deleted neighborhood of $D$.
\end{lem}

\begin{proof}
Compare both choices with a third one satisfying $N''_Z\subseteq N_Z\cap N'_Z$ and $U''_i\subseteq U_i\cap U'_i$. For the first choice let $J(y)=\{i:y\in U_i\}$ and let $C(y)$ be the component of $D_{J(y)}$ with $y\in N_{C(y)}$. Near infinity, both the first and the third evaluation lie in the closed simplex $\sigma_{C(y)}$. Indeed, the indices of the positive coordinates belong to $J(y)$, and nesting and disjointness select the component containing $C(y)$ in each case. For $y'$ near $y$, $\sigma_{C(y)}$ is a face of $\sigma_{C(y')}$ by the same argument as above. Hence linear interpolation in $\sigma_{C(y)}$ gives a continuous homotopy. The same argument applies to the second choice. See also \cite[Appendix~A]{MMS22}.
\end{proof}

Let $f:Y_1\to Y_2$ be a projective birational morphism between projective dlt compactifications inducing the identity on $M$. Then $D_1=(f^{-1}D_2)_{\mathrm{red}}$. For a stratum $Z$ of $D_1$, let $I=\{i:f(Z)\subseteq D_{2,i}\}$. By irreducibility, $f(Z)$ lies in a unique component $\Delta_f(Z)$ of $\bigcap_{i\in I}D_{2,i}$. This is the smallest stratum of $D_2$ containing $f(Z)$. The resulting order-preserving map induces a simplicial map on the barycentric subdivisions, denoted by $\Delta_f:\Delta(D_1)\to\Delta(D_2)$.

\begin{lem}\label[lem]{lem:functorial}
In this situation, $\Delta_f\circ\ev_1\simeq\ev_2$ near infinity, and $\Delta_f$ is a homotopy equivalence.
\end{lem}

\begin{proof}
Fix the data of \Cref{constr:evaluation} on $Y_2$. Choose the neighborhoods on $Y_1$ so that $f(N_Z)\subseteq N_{\Delta_f(Z)}$ and $f(N_Z)\subseteq U_{2,i}$ whenever $\Delta_f(Z)\subseteq D_{2,i}$. For $y\in M$ near infinity let $J_2(y)=\{i:y\in U_{2,i}\}$ and let $C(y)$ be the component of $\bigcap_{i\in J_2(y)}D_{2,i}$ with $y\in N_{C(y)}$. As in the proof of \Cref{lem:evindependent}, $\ev_2(y)\in\sigma_{C(y)}$. Let $Z_1=Z(y)$ be the stratum selected by the positive coordinates upstairs. Since $y\in N_{Z_1}$, every $i$ with $\Delta_f(Z_1)\subseteq D_{2,i}$ belongs to $J_2(y)$. As $y\in N_{\Delta_f(Z_1)}$, disjointness gives $C(y)\subseteq\Delta_f(Z_1)$. Thus every face of $\sigma_{Z_1}$ corresponds to a stratum whose image under $\Delta_f$ contains $C(y)$. It follows that $\Delta_f(\sigma_{Z_1})\subseteq\sigma_{C(y)}$, and we can interpolate linearly between $\Delta_f(\ev_1(y))$ and $\ev_2(y)$ in this simplex.

For a stratum $C$ of $D_2$ let $U_C$ be the complement in $Y_2$ of the union of all strata not containing $C$. The dual complex over $U_C$ is the closed simplex $\sigma_C$. A stratum $Z$ upstairs meets $f^{-1}(U_C)$ precisely when $\Delta_f(Z)\supseteq C$. Indeed, since $f(Z)$ is irreducible, it meets $U_C$ if and only if every stratum containing $f(Z)$ contains $C$. Thus the inverse image of the lower set of $C$ is the face poset of the boundary over $f^{-1}(U_C)$. The non-klt locus of $(U_C,D_2\cap U_C)$ is $D_2\cap U_C$, and its whole reduced inverse image is $D_1\cap f^{-1}(U_C)$. Applying \cite[Theorem~28(1)--(2)]{dFKX17} to the identity of $U_C$ and the restriction of $f$, we see that the dual complex upstairs over $U_C$ is homotopy equivalent to $\sigma_C$, hence contractible. Quillen's fiber lemma \cite[Proposition~1.6]{Qui78}, \cite{Bar11} now gives the assertion.
\end{proof}

\begin{cor}\label[cor]{cor:comparison}
For any two projective dlt compactifications $(Y,D)$ and $(Y',D')$ of $M$ there is a homotopy equivalence $\Delta(D)\to\Delta(D')$ which intertwines the boundary evaluations up to homotopy near infinity.
\end{cor}

\begin{proof}
Take the closure of the graph of the identity of $M$ in $Y\times Y'$, blow up the ideal of its reduced boundary and normalize, so that the boundary becomes divisorial. As in the proof of \cite[Lemma~4.3.1]{MMS22}, we obtain a projective $\Q$-factorial dlt compactification dominating this model, unchanged over $M$. Apply \Cref{lem:functorial} to the morphisms to $Y$ and $Y'$, taking a homotopy inverse for the first induced map.
\end{proof}

\begin{rem}\label[rem]{rem:subdivision}
Suppose that $Y$ is $\Q$-factorial. For a stratum $Z$ of codimension at least two, \cite[Lemma~4.3.3]{MMS22} gives a crepant dlt modification $f:Y'\to Y$ with a unique exceptional divisor. Over the simple normal crossing locus it is the blowup of $Z$. The dual complex changes by a stellar subdivision. Taking the strata in order of increasing dimension gives a barycentric subdivision and hence irreducible nonempty intersections. At each step the piecewise linear homeomorphism sending the new vertex to the barycenter of $\sigma_Z$ is homotopic to $\Delta_f$, since both maps carry each new simplex into the same closed old simplex.
\end{rem}

\subsection{Valuations and skeleta}\label{sec:skeleta}

Let $\mathbb K$ be a function field over $\C$ of transcendence degree $N$. A \emph{valuation} of $\mathbb K$ is a map $v:\mathbb K^\times\to\R$ with $v(fg)=v(f)+v(g)$, $v(f+g)\geq\min\{v(f),v(g)\}$ and $v|_{\C^\times}=0$, where $v(0)=+\infty$ by convention. We give the set of valuations the topology of pointwise convergence on $\mathbb K^\times$. A valuation is \emph{divisorial} if it equals $s\,\ord_E$ for some $s>0$ and some prime divisor $E$ on a normal variety with function field $\mathbb K$. For a nonzero rational $N$-form $\eta$ let
$$
 \cS(\mathbb K,\eta)=\overline{\{0\}\cup\{s\,\ord_E:\ s>0,\ \ord_E(\eta)=-1\}},
$$
the closure in the space of valuations, and let $\mathbb P\cS(\mathbb K,\eta)=(\cS(\mathbb K,\eta)\setminus\{0\})/\R_{>0}$ be its space of rays.

Let $(Y,D)$ be a projective dlt pair with function field $\mathbb K$ such that $\Div_Y(\eta)=-D$. Then $K_Y+D\sim0$, and for every prime divisor $E$ over $Y$
\begin{equation}\label{eq:order}
 A_{Y,D}(E)=1+\ord_E(\eta),
\end{equation}
by taking $K_Y=\Div_Y(\eta)$ and compatible canonical divisors on higher models. Thus $\cS(\mathbb K,\eta)$ is the essential skeleton of $(Y,D)$. By \cite[Lemma~3.0.4]{MMS22} we have homeomorphisms
\begin{equation}\label{eq:sk}
 \cS(\mathbb K,\eta)\cong\mathrm{Cone}(\Delta(D)),\qquad \mathbb P\cS(\mathbb K,\eta)\cong\Delta(D).
\end{equation}
Explicitly, let $Z$ be a stratum and let $z_1,\ldots,z_k$ be local equations at the generic point of $Z$ of the components containing $Z$. The completed local ring of $Y$ at the generic point of $Z$ is isomorphic to $\kappa(Z)[[z_1,\ldots,z_k]]$ for a coefficient field $\kappa(Z)$, and a weight vector $u\in\R^k_{\geq0}$ gives the \emph{monomial valuation}
$$
 \nu_u\Bigl(\sum_\alpha c_\alpha z^\alpha\Bigr)=\min\{\langle u,\alpha\rangle: c_\alpha\neq0\}.
$$
These valuations fill the cone over $\sigma_Z$ in \eqref{eq:sk}, and the rational rays are the divisorial rays of log discrepancy zero. The first identification in \eqref{eq:sk} gives the skeleton its piecewise linear structure. For the second we normalize the weights on the chosen model by $\sum_ju_j=1$. Under a subdivision as in \Cref{rem:subdivision}, the identification by rays and the piecewise linear subdivision map are homotopic by linear interpolation in each old simplex. One may also compute the skeleton on a log resolution using the components along which $\eta$ has order $-1$ \cite[Section~2.9 and Lemma~C.1]{Red}.

\subsection{Comparison over a ball of directions}\label{sec:oneball}

\begin{setting}\label[setting]{setting:local}
Let $t:M\to[0,\infty)$ be continuous and proper, and let $q:\{t>0\}\to S^{N-1}$ be continuous. Let $U\subset S^{N-1}$ be a nonempty open ball and $t_0>0$ such that $(t,q)$ restricts to a locally trivial fiber bundle over $(t_0,\infty)\times U$ whose fibers are compact with $e\geq1$ connected components. Using a trivialization over this contractible base, we denote the components of the fiber over $(t,q)$ by $F^k_{t,q}$, $1\leq k\leq e$, and call the union of the components with a fixed index $k$ the \emph{$k$-th sheet}. Suppose that for each $k$ there are regular functions $f_1^k,\ldots,f_N^k$ on $M$ and a smooth map $L^k=(L_1^k,\ldots,L_N^k):U\to\R^N_{>0}$ such that $(t,q)\mapsto tL^k(q)$ is a local diffeomorphism and
\begin{equation}\label{eq:growth}
 \log|f_i^k|=tL_i^k(q)+o(t)\qquad(t\to\infty)
\end{equation}
uniformly on $F^k_{t,q}$ and locally uniformly in $q\in U$. The functions may depend on $k$.
\end{setting}

Choose a projective $\Q$-factorial dlt compactification $(Y,D)$ of $M$ on which every $f_i^k$ extends to a morphism to $\mathbb P^1$. Such a compactification is obtained as in the proof of \Cref{cor:comparison}, starting with the closure of the graph of all the $f_i^k$ over a projective compactification. By \Cref{rem:subdivision} we may assume that all nonempty intersections of components of $D$ are irreducible.

\begin{thm}\label[thm]{thm:criterion}
In \Cref{setting:local}, after shrinking the ball $U$ the following hold.
\begin{enumerate}[label=\textup{(\roman*)}]
\item For each $k$ there is a full crossing $p_k$ of $(Y,D)$ such that $F^k_{t,q}$ converges to $p_k$ as $t\to\infty$, uniformly in $q\in U$.
\item If $z_1,\ldots,z_N$ are local equations at $p_k$ of the components through $p_k$, then for all sufficiently large $t$ the fiber $F^k_{t,q}$ lies in a product of punctured disks $0<|z_j|<\epsilon$ about $p_k$, and $\arg z:F^k_{t,q}\to(S^1)^N$ is a homotopy equivalence. Under this identification the inclusion of $F^k_{t,q}$ in $M$ is homotopic to that of a meridian at $p_k$.
\item There are pairwise disjoint open balls $B_1,\ldots,B_e$ in the interiors of maximal simplices of $\Delta(D)$ and a map $\beta:\Delta(D)\to S^{N-1}$ which is constant on $\Delta(D)\setminus\bigcup_kB_k$ and maps each $B_k$ homeomorphically onto the complement of this constant value, such that $\beta\circ\ev\simeq q$ near infinity.
\end{enumerate}
\end{thm}

\begin{example}
In the rank-one example \eqref{ex:rankone}, take a ball of unit differentials $\theta$ avoiding the hyperplanes $L_i(\theta)=0$. Then $e=1$ and the fiber over $t\theta$ is the torus $\{\log|y|=tL(\theta)\}$. Taking $y_i$ or $y_i^{-1}$ according to the sign of $L_i$ gives positive growth rates. The full crossing is a point of $\{0,\infty\}^{2g}\subset(\mathbb P^1)^{2g}$.
\end{example}

\begin{proof}[Proof of \Cref{thm:criterion}]
The key step is the reverse inclusion in Step~2, which distinguishes the sheets by their rates of approach to the boundary.

\emph{Step 1. Full crossings and their weights.} Fix $k$ and omit it from the notation. Let $b_{ij}\geq0$ be the coefficient of $D_j$ in the pole divisor $f_i^*(\infty)$ and let $b_j=(b_{ij})_{1\leq i\leq N}$. The inverse image under $L$ of the span of any set of columns of rank less than $N$ is closed with empty interior, since $(t,q)\mapsto tL(q)$ is a local diffeomorphism. The induced map $q\mapsto[L(q)]$ to the space of rays is also a local diffeomorphism. Choose a smaller ball with compact closure in $U$ such that this closure misses all these inverse images and the map of rays is injective on a neighborhood of the closure. We make this choice simultaneously for all sheets and denote the new ball by $U$.

Let $t_\nu\to\infty$, $q_\nu\to q_0\in\overline U$ and $y_\nu\in F_{t_\nu,q_\nu}$ with $y_\nu\to p\in Y$. Then $p\in D$ and $f_i(p)=\infty$ for all $i$ by \eqref{eq:growth} and the positivity of $L_i$. If $J$ indexes the components through $p$, then $\Div(f_i)=-\sum_{j\in J}b_{ij}D_j$ near $p$, since $f_i$ has no zeros there. Take $m\geq1$ such that the $mD_j$ are Cartier near $p$ with local equations $s_j$. Then $f_i^m\prod_{j\in J}s_j^{b_{ij}}$ is a unit near $p$, so
$$
 \log|f|=\sum_{j\in J}b_j\Bigl(-\frac1m\log|s_j|\Bigr)+O(1)\qquad\text{near }p,
$$
where logarithms and absolute values are taken componentwise. Projecting to the quotient by the span of the $b_j$, $j\in J$, evaluating at $y_\nu$ and dividing by $t_\nu$ shows that $L(q_0)$ belongs to this span. By the choice of $U$ this span has rank $N$. Hence $|J|=N$ by the dlt property, and $p$ is a full crossing.

Choose coordinate polydisks with disjoint closures about the finitely many full crossings. By compactness the fibers over $\overline U$ eventually lie in their union. The sheet over $(T_1,\infty)\times U$ is connected, so for $T_1$ large it lies in a single polydisk centered at $p=p_k$. Hence $p$ is the only limit point of this sheet as $t\to\infty$. Number the components through $p$ from $1$ to $N$, let $z_j$ be their local equations and let $\mathbf B=(b_{ij})_{1\leq i,j\leq N}$, which is invertible by the preceding argument. Near $p$ we have $f_i=u_i\prod_jz_j^{-b_{ij}}$ for holomorphic units $u_i$. Since $\log|u_i|$ is bounded on a smaller polydisk, uniformly on $F_{t,q}$ for $q\in U$ we obtain
\begin{equation}\label{eq:monomial}
 -\log|z|=t\,r(q)+o(t),\qquad r=\mathbf B^{-1}L .
\end{equation}
The entries of $r$ are nonnegative on $\overline U$ by passage to the limit. If $r_j(q)=0$, then $L(q)$ is in the span of $N-1$ columns, contrary to the choice of $U$. Thus each entry has a positive lower bound on $\overline U$, which proves (i). We write $r_k$ for the weights of the $k$-th sheet. In the remaining steps we use only \eqref{eq:monomial}, the positivity of the weights and the fact that $q\mapsto[r_k(q)]$ is a diffeomorphism onto its image.

\emph{Step 2. The boundary evaluation and the reverse inclusion.} Choose continuous functions $\delta_j\geq0$ on $Y$ with zero sets $\delta_j^{-1}(0)=D_j$ which are equal to $|z_j|$ near each chosen crossing for the incident components, using the same coordinates for all sheets arriving at the same crossing. Such functions are obtained from distances to the components by a cutoff. For $c_0$ sufficiently large define on $M$
$$
 v_j=\max\{-\log\delta_j-c_0,0\},\qquad R=\sum_jv_j,\qquad w=(v_j/R)_j\quad(\text{where }R>0).
$$
The function $R$ is proper, since $\{R\leq c\}$ is a compact subset of $M$. For $c_0$ large the support of each $v_j$ lies in the neighborhood $U_j$ of \Cref{constr:evaluation}, so $w$ and $\ev$ take values in a common simplex, and $w\simeq\ev$ near infinity by linear interpolation. Near the chosen crossings only the incident $v_j$ are nonzero. By \eqref{eq:monomial}, on the $k$-th sheet over $U$,
\begin{equation}\label{eq:wasymptotics}
 w=\mathcal G_k(q)+o(1),\qquad \mathcal G_k(q)=r_k(q)\Big/\sum_jr_{k,j}(q),
\end{equation}
a point in the interior of the maximal simplex $\sigma_{p_k}$, and $\mathcal G_k$ is a diffeomorphism onto its image.

By shrinking $U$ once for each pair of indices, we may assume that any two of the maps $\mathcal G_k$ either agree on $U$ or have disjoint images of $\overline U$: if two of them differ at some point, we pass to a small ball about it. Fix $q_*\in U$ and open balls $B'\Subset B\Subset U$ centered at $q_*$. For $c>0$ let
$$
 \mathcal V_k(B,c)=\{y\in M:\ w(y)\in\mathcal G_k(B),\ R(y)>c\}.
$$
For $c$ large, $\mathcal V_k(B,c)=\mathcal G_k(B)\times(c,\infty)\times(S^1)^N$ in the coordinates $(w,R,\arg z)$. Indeed, if $R\to\infty$ while $w$ stays in a compact subset of the open simplex $\sigma_{p_k}^\circ$, then all incident $v_j=Rw_j$ tend to infinity, so the points converge to the intersection of the incident components, which is $\{p_k\}$. In the polydisk, $|z_j|=\exp(-c_0-Rw_j)$ shows that each value of $(w,R,\arg z)$ is attained exactly once.

We claim that $\mathcal V_k(B',c')$ lies in the $k$-th sheet over $B$ for $c'$ large. First, $\mathcal V_k(B',c')\subseteq\{t>b_0\}$ for any prescribed $b_0>t_0$ if $c'$ is large, because $R$ is bounded on the compact set $\{t\leq b_0\}$. Moreover, $\overline{\mathcal G_k(B')}$ is disjoint from $\mathcal G_{k'}(\partial B)$ for every $k'$, by injectivity if $\mathcal G_k=\mathcal G_{k'}$ and by the choice of $U$ otherwise. By \eqref{eq:wasymptotics}, uniformly on the compact set $\partial B$, the set $\mathcal V_k(B',c')$ misses $q^{-1}(\partial B)$ for $c'$ large. Finally, $\mathcal V_k(B',c')$ is connected and contains $F^k_{t,q_*}$ for $t$ large. Since $\{t>b_0\}\cap q^{-1}(B)$ is the disjoint union of the open sheets over $B$, the claim follows. If $\mathcal G_k=\mathcal G_{k'}$ for some $k'\neq k$, then $\mathcal V_k(B',c')$ would also contain $F^{k'}_{t,q_*}$ for large $t$, which is impossible. Hence the images $\mathcal G_k(\overline U)$ are pairwise disjoint.

\emph{Step 3. Comparison with meridians.} Let $\mathcal U_k(B,b)$ be the $k$-th sheet over $B$ with $t>b$. By \eqref{eq:wasymptotics} and the properness of $R$ and $t$, we have $\mathcal U_k(B',b')\subseteq\mathcal V_k(B,c)$ for $b'$ sufficiently large. Using the reverse inclusion from Step~2, choose four nested concentric balls about $q_*$ and increasing thresholds so that the corresponding regions satisfy
$$
 \mathcal U_3\subseteq\mathcal V_2\subseteq\mathcal U_1\subseteq\mathcal V_0 .
$$
The inclusions $\mathcal U_3\subseteq\mathcal U_1$ and $\mathcal V_2\subseteq\mathcal V_0$ are homotopy equivalences, by triviality of the bundle over contractible bases and by the product structure, respectively. Hence the inclusion $\mathcal V_2\subseteq\mathcal U_1$ has a left and a right homotopy inverse, and all three inclusions are homotopy equivalences. Since $F^k_{t,q}\hookrightarrow\mathcal U_3$ and $\arg z:\mathcal V_2\to(S^1)^N$ are homotopy equivalences, so is $\arg z:F^k_{t,q}\to(S^1)^N$ for $q$ in the smallest ball and $t$ large. Radial projection in each punctured disk now gives the homotopy in (ii) on this smaller ball.

\emph{Step 4. Construction of $\beta$.} Choose a base point $*\in S^{N-1}\setminus\overline{B'}$ and a map $c_*:S^{N-1}\to S^{N-1}$ of degree one which maps $B'$ homeomorphically onto $S^{N-1}\setminus\{*\}$ and the complement of $B'$ to $*$. Define $\beta=c_*\circ\mathcal G_k^{-1}$ on $\mathcal G_k(B)$ for each $k$, and $\beta=*$ elsewhere. This gives a continuous map with $B_k=\mathcal G_k(B')$ as in (iii). For the homotopy choose $c'$ as in Step~2 and $T$ such that $R>c'$ on $\{t>T\}$. On the sheets over $\overline B$ with $t>T$, interpolate linearly from $w$ to $\mathcal G_k(q)$ in the simplex $\sigma_{p_k}$ and compose with $\beta$. For $T$ large these segments miss all $\mathcal G_{k'}(\overline{B'})$ when $q\in\partial B$, so the composite is constant equal to $*$ there. Off the sheets over $B$, the map $\beta\circ w$ is constant equal to $*$ by Step~2, and so is $c_*\circ q$. Gluing, we obtain a homotopy between $\beta\circ w$ and $c_*\circ q$ on $\{t>T\}$. Since $w\simeq\ev$ and $c_*\simeq\id$, this proves $\beta\circ\ev\simeq q$.
\end{proof}

\begin{rem}\label[rem]{rem:singlesheet}
For each $k$, the same construction gives a map $\beta_k:\Delta(D)\to S^{N-1}$ equal to $c_*\circ\mathcal G_k^{-1}$ on $\mathcal G_k(B)$ and to $*$ elsewhere. It satisfies $\beta_k\circ\ev\simeq\widetilde q_k$ near infinity, where $\widetilde q_k$ equals $c_*\circ q$ on the $k$-th sheet over $B$ and $*$ elsewhere. Collapsing the complement of the balls $\mathcal G_k(B')$ gives a wedge of $e$ spheres. Using $c_*\circ\mathcal G_k^{-1}$ to identify each sphere with $S^{N-1}$, we obtain $\beta_k$ by projection onto the $k$-th summand and $\beta$ by the fold map. Thus $\beta^*u=\sum_k\beta_k^*u$ for every $u\in H^{N-1}(S^{N-1})$.
\end{rem}

\subsection{A numerical condition and a logarithmic volume form}\label{sec:volume}

Suppose that $M$ admits a normal projective compactification $Z$ with reduced boundary divisor $D_Z=Z\setminus M$ such that
\begin{equation}\label{eq:numerical}
 (K_Z+D_Z)\cdot A^{N-1}\leq 0
\end{equation}
for some ample Cartier divisor $A$. Here the degree of a Weil divisor is defined by linearity from the degrees of its prime components. This holds in particular if $N=2b$ and $M$ carries a generically symplectic Poisson bivector $\Pi$ which extends to $Z$ with \emph{Poisson boundary}, that is, such that the ideal of $D_Z$ is preserved by all Hamiltonian derivations. Indeed, at the generic point of each component of $D_Z$ the bivector is then tangent to the component, so that the section $\Pi^{\wedge b}$ of the anticanonical sheaf vanishes along $D_Z$ \cite[proof of Theorem~11.1]{SuLCY26}, and $-K_Z-D_Z$ is linearly equivalent to an effective Weil divisor.

\begin{prop}\label[prop]{prop:volume}
Assume \eqref{eq:numerical}, and suppose that a meridian $T$ at a full crossing of some projective dlt compactification of $M$ is nonzero in $H_N(M,\Q)$. Then $(Z,D_Z)$ is log canonical, $M$ has canonical singularities, and there is a nonzero rational $N$-form $\eta$ on $M$, unique up to a constant factor, with $\Div_Z(\eta)=-D_Z$. Moreover, $\int_T\eta\neq0$. In the Poisson case one can take $\eta=\omega^b/b!$, where $\omega$ is the symplectic form inverse to $\Pi$ on the symplectic locus.
\end{prop}

\begin{proof}
Let $\widetilde Y$ be a projective log resolution of the given dlt compactification which is an isomorphism near the crossing. Let $\widetilde M$ be the inverse image of $M$ and $\widetilde E=\widetilde Y\setminus\widetilde M$ with its reduced structure. Thus no exceptional divisor on $\widetilde Y$ whose center meets $M$ is a component of $\widetilde E$. A class in $H^N(M,\Q)$ with nonzero period on $T$ pulls back to such a class on $\widetilde M$. By the restriction formula for the full collection of boundary tori \cite[Theorem~2.11]{Har24}, $W_{2N-1}H^N(\widetilde M,\Q)$ restricts to zero on $T$. Indeed, in the logarithmic de Rham complex the corresponding weight subcomplex has at most $N-1$ logarithmic factors, so the iterated residue at the crossing vanishes. Since $\mathrm{Gr}^W_{2N}H^N(\widetilde M)$ has type $(N,N)$, strictness for the Hodge filtration gives a class in $F^NH^N(\widetilde M,\C)$ with the same image in $\mathrm{Gr}^W_{2N}$ and hence the same period. By degeneration of the logarithmic Hodge--de Rham spectral sequence \cite[Section~3.2]{Del71}, this class is represented by a form
$$
 \eta\in H^0\bigl(\widetilde Y,K_{\widetilde Y}+\widetilde E\bigr),\qquad \int_T\eta\neq0.
$$
The form has at most simple poles at all divisorial valuations. Indeed, at the generic point of a divisor on a higher model, each logarithmic differential is a regular form plus a multiple of the logarithmic differential of the same uniformizer. At valuations centered in $M$ the form is regular, since their centers on $\widetilde Y$ lie in $\widetilde M$.

Consequently $\Div_Z(\eta)+D_Z$ is effective. It is linearly equivalent to $K_Z+D_Z$, so \eqref{eq:numerical} forces it to be zero. Since $K_Z+D_Z\sim\Div_Z(\eta)+D_Z=0$ and $A_{Z,D_Z}(E)=1+\ord_E(\eta)$ as in \eqref{eq:order}, the pole bound shows that $(Z,D_Z)$ is log canonical and that $M$ has canonical singularities. The ratio of two such forms is a rational function without zeros or poles on the normal projective variety $Z$, hence constant. In the Poisson case, the contraction of $\eta$ with $\Pi^{\wedge b}$ is a nonzero rational function which is regular in codimension one, because $\Pi^{\wedge b}$ vanishes along $D_Z$. It is therefore constant, and $\eta$ is a constant multiple of $\omega^b/b!$.
\end{proof}

\subsection{Weighted polar coordinates and the degree}\label{sec:polar}

Let $N=2b$ and retain \eqref{eq:numerical}. Let $\Psi:M'\to M$ be a homeomorphism from an equidimensional quasi-projective variety $M'$ and $h:M'\to\C^b$ a projective morphism. For positive integers $d_1,\ldots,d_b$ define $s\cdot v=(s^{d_j}v_j)_j$ for $s>0$. For $v\neq0$ the Euclidean norm $\|s\cdot v\|$ increases strictly from $0$ to $\infty$ as $s$ increases. Hence there are unique \emph{weighted polar coordinates}
$$
 h(\Psi^{-1}(z))=t(z)\cdot q(z),\qquad t(z)>0,\quad q(z)\in S^{N-1},
$$
whenever $h(\Psi^{-1}(z))\neq0$. The function $t$, extended by zero, is continuous and proper on $M$. On $M'$ near infinity, $q\circ\Psi$ is homotopic to $h/\|h\|$ by radially projecting $(t^{ud_j}q_j)_j\circ\Psi$ for $0\leq u\leq1$.

Assume that $h$ is smooth with nonempty fibers over a truncated cone $\{s\cdot u:\ s>t_0,\ u\in U\}$ and that the hypotheses of \Cref{setting:local} on the functions $f_i^k$ and $L^k$ hold over $(t_0,\infty)\times U$. Local triviality follows from Ehresmann's theorem.

\begin{thm}\label[thm]{thm:degree}
The form $\eta$ of \Cref{prop:volume} exists, and there is a projective $\Q$-factorial dlt compactification $(Y_0,D_0)$ of $M$ with $\Div_{Y_0}(\eta)=-D_0$ and a full crossing. On any such compactification there is a map $\beta:\Delta(D_0)\to S^{N-1}$ such that
$$
 \beta\circ\ev_0\simeq q\ \text{ near infinity},\qquad |\deg\beta|=e .
$$
If $\Delta(D_0)$ is homotopy equivalent to $S^{N-1}$, then a homotopy equivalence $\Phi:S^{N-1}\to\Delta(D_0)$ with $\Phi\circ q\simeq\ev_0$ exists if and only if $e=1$, and then it is unique up to homotopy.
\end{thm}

\begin{proof}
An ample class is used twice: first to detect the crossings on the crepant model, and then to show that the local degrees have the same sign.

Let $\mathcal A$ be an ample line bundle on $M'$. The class $c_1(\mathcal A)^b$ integrates positively over each component of a smooth fiber of $h$ in the given cone. By \Cref{thm:criterion}(ii) each corresponding meridian represents a nonzero class in $H_N(M,\Q)$. Thus \Cref{prop:volume} gives $\eta$ and shows that $(Z,D_Z)$ is log canonical and $M$ has canonical singularities. Take a projective $\Q$-factorial crepant dlt modification of $(Z,D_Z)$ whose reduced boundary is the whole inverse image of the non-klt locus $D_Z$ \cite[Lemma~29 and proof of Theorem~28]{dFKX17}. Over $M$, this morphism is small, since it extracts only divisors of log discrepancy zero, and hence it is an isomorphism by $\Q$-factoriality (cf.\ \cite[Corollary~3.14]{SuLCY26}). This gives a compactification $(Y_0,D_0)$ with $\Div_{Y_0}(\eta)=-D_0$.

Let $(Y_0,D_0)$ be any projective $\Q$-factorial dlt compactification with $\Div_{Y_0}(\eta)=-D_0$. By \Cref{rem:subdivision} we may pass to a crepant subdivision with irreducible nonempty intersections. The piecewise linear subdivision homeomorphism intertwines the evaluations up to homotopy and preserves the absolute degree. Include the map to $Y_0$ in the graph construction preceding \Cref{thm:criterion}, and let $f:Y\to Y_0$ be the resulting morphism. At the crossing $p_k\in Y$ given by \Cref{thm:criterion}, we have
$$
 \eta=g\,\frac{dz_1}{z_1}\wedge\cdots\wedge\frac{dz_N}{z_N},\qquad
 \int_{T_k}\eta=\pm(2\pi\mathrm i)^Ng(0),
$$
where $g$ is holomorphic and $T_k$ is a meridian. Since the class of $T_k$ is nonzero, applying \Cref{prop:volume} to $T_k$ and using uniqueness up to a constant factor, we obtain $\int_{T_k}\eta\neq0$, hence $g(0)\neq0$. Thus $\eta$ has order $-1$ along the exceptional divisor of the blowup of $p_k$. By \eqref{eq:order} its center on $Y_0$, the point $f(p_k)$, is a log canonical center and hence a full crossing. Local equations $x_1,\ldots,x_N$ of the components of $D_0$ through $f(p_k)$ pull back to monomials in the $z_j$ times units, with a nonnegative integral exponent matrix $\mathbf P_k$. In logarithmic frames the pullback of one-forms at $p_k$ has matrix $\mathbf P_k$, since the logarithmic differential of a unit has zero coefficients there in this frame. As $\eta$ is a unit multiple of $\bigwedge_j d\log x_j$ near $f(p_k)$ and $g(0)\neq0$, we have $\det\mathbf P_k\neq0$.

On the $k$-th sheet the negative logarithms of the absolute values of the coordinates $x_j$ are $t\,\mathbf P_kr_k(q)+o(t)$ by \eqref{eq:monomial}, and $\mathbf P_kr_k$ is strictly positive since $\mathbf P_k$ is nonnegative and invertible. The weights induce a local diffeomorphism on rays, so Steps~2--4 of the proof of \Cref{thm:criterion} apply on $Y_0$. We obtain $\beta$ with $\beta\circ\ev_0\simeq q$, and the individual collapses $\beta_k$ of \Cref{rem:singlesheet}.

We now compute the degree of $\beta$. Let $K=\Delta(D_0)$ and $m=N-1$. Since $(Y_0,D_0)$ has a full crossing and $K_{Y_0}+D_0\sim0$ integrally, $K$ is an orientable closed pseudomanifold of dimension $m$ \cite[Definition~5.1 and Proposition~5.5]{FMM25}. Its maximal simplices are connected across facets, so $H_m(K,\Z)\cong\Z$ and a generator has coefficients $\pm1$ on all maximal simplices. Since $\beta_k$ restricts to a homeomorphism from $\mathcal G_k(B')$ onto $S^m\setminus\{*\}$ and is constant elsewhere, $\deg\beta_k=\epsilon_k\in\{\pm1\}$.

We claim that the signs $\epsilon_k$ agree. Let $H^m_\infty(M',\Q)$ be the direct limit of the cohomology groups of the neighborhoods of infinity of $M'$, and let $\partial:H^m_\infty(M',\Q)\to H^{m+1}_c(M',\Q)$ be the connecting homomorphism. Consider the linear functional
$$
 \Lambda:H^m(K,\Q)\longrightarrow\Q,\qquad u\longmapsto\int_{M'}\partial\bigl(\Psi^*\ev_0^*u\bigr)\smile c_1(\mathcal A)^b,
$$
defined with the complex orientation and the Borel--Moore fundamental class of $M'$. Let $u_0\in H^m(S^m,\Q)$ be the positive generator. We show that $\Lambda(\beta_k^*u_0)$ equals $\int_{F^k}c_1(\mathcal A)^b$ for the $k$-th component $F^k$ of a fiber of $h$ over the cone on $B$, up to a sign independent of $k$. Represent $u_0$ by a class supported in a closed ball in $S^m\setminus\{*\}$. Its pullback by $c_*$ is the positive generator of $H^m_c(B',\Q)$, since $c_*$ has degree one. By \Cref{rem:singlesheet}, $\Psi^*\ev_0^*\beta_k^*u_0$ is represented by the pullback of this generator by $q\circ\Psi$ on the inverse image under $\Psi$ of the $k$-th sheet over $B$, extended by zero. Choose $T_2>T_1$ large. The connecting homomorphism for the radial interval takes the constant function $1$ at infinity to a compactly supported generator in $(T_1,T_2)$, up to a fixed sign. On relative cochains for the angular ball and its boundary, it is given by the coboundary of a radial cutoff which vanishes below $T_1$ and equals one above $T_2$. By excision and the product trivialization of the sheet, $\partial(\Psi^*\ev_0^*\beta_k^*u_0)$ is the exterior product of this radial generator, the angular generator and the class $1$ on the fiber component, extended by zero. The support lies in the smooth locus of $M'$. Since the weighted polar coordinates give the same orientation of the base on every sheet, this is the Thom class of $F^k$ up to a sign independent of $k$. Pairing with $c_1(\mathcal A)^b$ proves the claim.

By \Cref{rem:singlesheet}, $\beta^*u_0=\sum_k\beta_k^*u_0$. The values $\Lambda(\beta_k^*u_0)$ are nonzero and have the same sign for all $k$. On the other hand, $\beta_k^*u_0=\epsilon_k[K]^*$, where $[K]^*$ generates the one-dimensional space $H^m(K,\Q)$. Hence all $\epsilon_k$ agree, and $|\deg\beta|=|\sum_k\epsilon_k|=e$. Moreover, $\Lambda(\beta^*u_0)\neq0$, so $(q\circ\Psi)^*u_0=\Psi^*\ev_0^*\beta^*u_0$ is nonzero in $H^m_\infty(M',\Q)$.

Finally, suppose that $K\simeq S^m$ and choose a homotopy equivalence $\iota:S^m\to K$. Self-maps of $S^m$ are classified up to homotopy by their degree \cite[Corollary~4.25]{Hat02}. If $e=1$, then $\beta\circ\iota$ has degree $\pm1$ and is therefore a homotopy equivalence, hence so is $\beta$. A homotopy inverse $\Phi$ of $\beta$ satisfies $\Phi\circ q\simeq\Phi\circ\beta\circ\ev_0\simeq\ev_0$. Conversely, let $\Phi$ be a homotopy equivalence with $\Phi\circ q\simeq\ev_0$. Then $\beta\circ\Phi\circ q\circ\Psi\simeq q\circ\Psi$, and since $(q\circ\Psi)^*u_0\neq0$ we get $\deg(\beta\circ\Phi)=1$. Hence $|\deg\beta|=1$, that is, $e=1$, and $\beta\circ\Phi\simeq\id$, so that $\Phi$ is homotopic to a homotopy inverse of $\beta$.
\end{proof}

\begin{rem}\label[rem]{rem:degree}
We illustrate the degree formula on a smooth variety with spherical dual complex. In the rank-one example \eqref{ex:rankone} for a curve of genus $b$, compose the Hitchin map in linear coordinates with $(a_1,\ldots,a_b)\mapsto(a_1^d,a_2,\ldots,a_b)$ for $d>1$, and use weights $(d,1,\ldots,1)$. Over a ball avoiding the first coordinate hyperplane there are $e=d$ sheets. Each branch of the $d$-th root gives local coordinates in which the logarithms of the absolute values of the handle characters are real periods. On a smaller ball avoiding the zero sets of these periods on all sheets, we may invert individual characters on each sheet to obtain positive growth rates. Thus $|\deg\beta|=d$, although the dual complex of the toric compactification $(\mathbb P^1)^{2b}$ is a sphere.
\end{rem}

\section{Periods and trace coordinates}\label{sec:traces}

From now on, $M=M_\B^d(X,G)$. In this section we prove \Cref{thm:app}. We first describe the character lattice of a smooth Hitchin fiber and choose an integral basis represented by closed curves on the spectral curve. The real periods along these curves give local coordinates on the Hitchin base, whereas the arguments of the corresponding traces induce an integral basis of the first cohomology of the fiber.

\subsection{The two moduli spaces in degree \texorpdfstring{$d$}{d}}\label{sec:nah}

We compose paths from right to left, so that $\alpha\beta$ first traverses $\beta$ and then $\alpha$. For a flat connection $\mathbb D$ on $E$ over $X\setminus\{x\}$ and a loop $\alpha$ based at $p$, let $\rho_{\mathbb D}(\alpha)\in\GL(E_p)$ be the parallel transport along $\alpha$. With this convention, $\rho_{\mathbb D}(\alpha\beta)=\rho_{\mathbb D}(\alpha)\rho_{\mathbb D}(\beta)$. We also write $\rho(\alpha)$ for this endomorphism when the connection is understood.

We recall the nonabelian Hodge correspondence in degree $d$. For $\GL_n(\C)$ we endow $E$ with the trivial flag at $x$, of weight $\vartheta=-d/n$, and require the graded residue of $\varphi$ to vanish. Thus $\varphi$ is holomorphic at $x$, and the parabolic slope of a nonzero subbundle $F\subseteq E$ is $\mu(F)-d/n$. In particular, $E$ has parabolic degree zero, and parabolic polystability agrees with polystability. We allow arbitrary real weights in the sense of filtered bundles. Our weight $\vartheta$ corresponds to the parameter $-\vartheta$ in \cite[Table~1]{BGPM20}, cf.\ \cite[(2.5)]{SuPW26}. Tensoring by $\mathcal O_X(kx)$ with weight $-k$ replaces $d$ by $d+kn$ and $\vartheta$ by $\vartheta-k$.

In the notation of the first author, Kydonakis, Sun and Zhao \cite[Section~4.5]{HKSZ25}, we have $\alpha=\vartheta\,\id$ and $s_\alpha=Y_\alpha=0$. Thus the Betti weight is zero, and the monodromy around a positive meridian is $\exp(-2\pi\mathrm i\vartheta)\,\id=\zeta\,\id$, cf.\ \cite[Section~5]{Sim90}. At weight zero the character defining the GIT quotient of filtered local systems is trivial, as observed by the first author and H.~Sun \cite[Example~3.25]{HS25}, so we obtain the affine quotient parametrizing semisimple representations. Prescribing the scalar monodromy defines a closed invariant subvariety, and taking invariants is exact. The quotient of this subvariety is therefore $M_\B^d(X,\GL_n(\C))$. For the homeomorphism, including strictly polystable objects, see \cite[Sections~7.2 and~7.3]{BGPM20} and the work of the second author \cite[Theorem~2.8]{SuPW26}.

The metric giving this correspondence can be described explicitly. Fix a K\"ahler form $\omega_X$ on $X$. For a polystable Higgs bundle $(E,\varphi)$ of degree $d$, let $H_0$ be a Hermitian--Yang--Mills metric, that is, a Hermitian metric for which $F_{H_0}+[\varphi,\varphi^{*_{H_0}}]$ is a constant multiple of $\omega_X\otimes\id_E$ \cite{Hit87,Sim88}. Choose a metric of constant curvature on $\mathcal O_X(dx)$ and a meromorphic section $\sigma$ with divisor $dx$. The curvatures of this metric and of $\det H_0$ are constant multiples of $\omega_X$ with the same integral, hence coincide. It follows that the metric
$$
 H=\|\sigma\|^{-2/n}H_0
$$
satisfies Hitchin's equation $F_H+[\varphi,\varphi^{*_H}]=0$ on $X\setminus\{x\}$. In a local coordinate $z$ centered at $x$ write $\sigma=z^d\mathbf e$ with a local frame $\mathbf e$. Then $H=|z|^{-2d/n}\widehat H$, where $\widehat H=\|\mathbf e\|^{-2/n}H_0$ is smooth, and the flat connection $\mathbb D_H=\nabla_H+\varphi+\varphi^{*_H}$ equals $\mathbb D_{\widehat H}-\frac dn\frac{dz}{z}\id$ near $x$. Here $\mathbb D_{\widehat H}$ is smooth and flat on a disk about $x$, because $\frac dn\frac{dz}z\id$ is closed and central. The monodromy of $\mathbb D_H$ around $x$ is therefore $\exp(2\pi\mathrm i d/n)\,\id=\zeta\,\id$.

If $\det E\cong\mathcal O_X(dx)$ and $\tr\varphi=0$, then $\det H_0$ differs from the chosen metric on $\mathcal O_X(dx)$ by a constant. Thus $\sigma$ has constant norm for $\det H$ and is parallel for the determinant connection, which is the Chern connection of $\det H$, so the monodromy lies in $\SL_n(\C)$. Conversely, the trivial rank-one local system corresponds in weight $-d$ to $(\mathcal O_X(dx),0)$. Compatibility with determinants gives the correspondence for $\SL_n(\C)$.

Tensoring by $\mathcal O_X(kx)$ preserves the associated local system. To see this, let $\sigma_k$ be the meromorphic section of $\mathcal O_X(kx)$ with divisor $kx$ and let $h_k$ be a metric of constant curvature on $\mathcal O_X(kx)$. Replacing $H_0$ by $H_0\otimes h_k$ and $\sigma$ by $\sigma\otimes\sigma_k^{n}$ gives the same metric $H$ in the trivialization of $\mathcal O_X(kx)$ by $\sigma_k$ on $X\setminus\{x\}$. Thus the identification of the Higgs moduli spaces in degrees $d$ and $d+kn$ is compatible with $\Psi$ and $h$.

Most of the following properties are well known. For the convenience of the reader, we give the details of the descent argument for local factoriality when $G=\SL_n(\C)$ and $\zeta\ne 1$.

\begin{prop}\label[prop]{prop:moduli}
The variety $M=M_\B^d(X,G)$ is irreducible, normal and $\Q$-factorial, and has canonical singularities. The Hitchin map $h$ is projective and surjective, and it is smooth with connected fibers of dimension $b$ over the locus of smooth connected spectral curves. In particular, $\dim M=2b$.
\end{prop}

\begin{proof}
We first consider $G=\SL_n(\C)$. Let $R_\zeta\subset\SL_n(\C)^{2g}$ be the fiber of the product of commutators over $\zeta\,\id$ and let $p:R_\zeta\to M_\zeta$ be the quotient by simultaneous conjugation. The fiber $R_\zeta$ is irreducible by \cite[Section~4.1]{AA16}, and $M_\zeta$ is normal with symplectic singularities by \cite[Corollary~5.5 and Proposition~6.1]{Shu24}. In particular, its singularities are canonical, since the top exterior power of the symplectic form trivializes the canonical bundle on the smooth locus and extends without poles to a resolution. For $\zeta=1$ the $\Q$-factoriality follows from \cite[Theorem~1.3]{BS23}.

Suppose that $\zeta$ has order $s>1$. Then $R_\zeta$ is locally factorial by \cite[Corollary~5.4]{Shu24}. Given a Weil divisor $\mathfrak D$ on $M_\zeta$, pull back its restriction to the smooth locus by $p$ and take the closure of this divisor on $R_\zeta$. The resulting Cartier divisor is invariant under conjugation by $\GL_n(\C)$, which has the same orbits as $\SL_n(\C)$. Thus the associated line bundle $\mathcal L$ is naturally linearized, and the scalar matrices act trivially on $\mathcal L$ because they do so on the function field.

Let $\tau:\C^\times\to\GL_n(\C)$ be a one-parameter subgroup fixing a point of $R_\zeta$ and let $n_i$ be the dimensions of its distinct weight spaces $V_i$, $1\leq i\leq l$. The fixed tuple preserves each $V_i$, and taking the determinant of the relation on $V_i$ gives $\zeta^{n_i}=1$, so $s$ divides each $n_i$. We claim that $R_\zeta^\tau$ is connected. Let $a=\gcd_i n_i$. The homomorphism
$$
 \Bigl\{(c_i)\in(\C^\times)^{l}:\prod_i c_i^{n_i/a}=1\Bigr\}\longrightarrow
 \Bigl\{(b_i)\in(\C^\times)^{l}:\prod_i b_i=1\Bigr\},\qquad (c_i)\longmapsto(c_i^{n_i}),
$$
is an isogeny of tori, since the source and target have the same dimension and the kernel is finite. Thus for each of the $2g$ matrices we can prescribe the block determinants by multiplying the blocks by scalars in the first torus. These scalars cancel in commutators. Hence $R_\zeta^\tau$ is the image of the product of $2g$ copies of this torus and the fibers of the products of commutators over $\zeta\,\id$ for $\SL_{n_i}(\C)$, which are irreducible by \cite[Section~4.1]{AA16}.

Consequently, the weight of $\tau$ on $\mathcal L$ is constant on $R_\zeta^\tau$. To compute it, we use the diagonal embedding of $\SL_s(\C)$ in $\SL_n(\C)$ as in \cite[p.~4]{Shu26tw}. Choose a tuple in $\SL_s(\C)^{2g}$ with product of commutators $\zeta\,\id$. For instance, take $A e_j=\zeta^j e_j$ and $B e_j=e_{j+1}$ with indices modulo $s$, multiply $A,B$ by scalars to obtain determinant one, and use the identity on the other handles. In the $i$-th weight space take $n_i/s$ copies of this tuple. Then $\C^n=\C^s\otimes\C^{n/s}$ and $\tau$ acts on the multiplicity space $\C^{n/s}$. The group $\GL_{n/s}(\C)$ acting on this space fixes the tuple and acts on the fiber of $\mathcal L$ by a power of the determinant. Its scalar matrices act trivially, so this power is zero and the weight of $\tau$ vanishes.

The stabilizer in $\GL_n(\C)$ of a point with closed orbit is a product of general linear groups acting on multiplicity spaces, and its characters are determined by their restrictions to one-parameter subgroups. Thus this stabilizer, and hence the stabilizer in $\SL_n(\C)$, acts trivially on the fiber of $\mathcal L$. By Kempf's descent lemma \cite[Th\'eor\`eme~2.3]{DN89}, cf.\ \cite[(B.0.1)]{Shu24}, the line bundle $\mathcal L$ descends to $M_\zeta$. Over the smooth locus it descends to $\mathcal O(\mathfrak D)$ by construction. Since $M_\zeta$ is normal, the two sheaves agree everywhere by reflexivity, so $\mathfrak D$ is Cartier.

For $G=\GL_n(\C)$, multiplying the handle matrices by scalars realizes $M_\B^d(X,\GL_n(\C))$ as the quotient of $M_\zeta\times(\C^\times)^{2g}$ by the free action of $\mu_n^{2g}$ which changes the chosen $n$-th roots of the determinants. The quotient map is finite \'etale. The product is $\Q$-factorial by \cite[Theorem~6.5]{BGS}, and $\Q$-factoriality descends to the quotient by taking norms of local equations over finite fibers. Irreducibility, normality and canonical singularities are inherited from $M_\zeta$, the latter two being local in the \'etale topology.

We now turn to the Hitchin map. Its projectivity follows from \cite{Nit91}, by restriction to the closed locus of fixed determinant and trace zero in the special linear case. Over the locus of smooth connected spectral curves the spectral correspondence \cite{Hit87b}, \cite[Proposition~3.6]{BNR89} identifies the Hitchin fibration with the relative Picard variety of degree $d+n(n-1)(g-1)$ or with its locus of prescribed norm in the special linear case. Indeed, for a spectral cover $\pi:\Sigma\to X$ and a line bundle $\mathcal P$ on $\Sigma$ we have
$$
 \det\pi_*\mathcal P=\mathrm{Nm}_\pi(\mathcal P)\otimes\det\pi_*\mathcal O_\Sigma,\qquad
 \pi_*\mathcal O_\Sigma=\bigoplus_{j=0}^{n-1}K_X^{-j}.
$$
The norm on the Jacobians is smooth and surjective since its composition with pullback is multiplication by $n$. Its kernel is connected by duality \cite[Theorem~1.1]{HP12}, since pullback on the Jacobians is injective: for a nontrivial line bundle $L$ of degree zero on $X$ we have $H^0(\Sigma,\pi^*L)=\bigoplus_jH^0(X,L\otimes K_X^{-j})=0$. The same formula for $\pi_*\mathcal O_\Sigma$ gives $g(\Sigma)=1+n^2(g-1)$. By Riemann--Roch, $b=(n^2-1)(g-1)$ for $\SL_n(\C)$ and $b=n^2(g-1)+1$ for $\GL_n(\C)$, so the fibers have dimension $b$ in both cases. This open locus is nonempty, since it contains the spectral curves $\lambda^n=Q$ with $Q$ having only simple zeros (see \Cref{sec:directed}). Thus $h$ is surjective by projectivity. Over this locus the inverse image has dimension $2b$. Its image under $\Psi$ is open in $M$, so $\dim M=2b$ by irreducibility.
\end{proof}

\subsection{An integral basis on the spectral curve}\label{sec:directed}

For $a\in\cA_G$ let $\pi:\Sigma_a\to X$ be the spectral cover defined by $\lambda^n+\sum_ja_j\lambda^{n-j}=0$ in $\mathrm{Tot}(K_X)$. Here $\lambda$ denotes the tautological section and we write $\lambda_a$ for the induced one-form on $\Sigma_a$. For a smooth connected spectral cover $\pi:\Sigma\to X$, the \emph{transfer} $\pi^!:H_1(X,\Z)\to H_1(\Sigma,\Z)$ takes a cycle avoiding the branch values to the sum of its lifts. This is well defined since the transfer of a small circle around a branch value bounds the inverse image of a disk. Consider the group
$$
 \Lambda_\pi=
 \begin{cases}
 H_1(\Sigma,\Z) & \text{if }G=\GL_n(\C),\\
 H_1(\Sigma,\Z)/\pi^!H_1(X,\Z) & \text{if }G=\SL_n(\C).
 \end{cases}
$$

For $\GL_n(\C)$ the fiber is a torsor under $\mathrm{Pic}^0(\Sigma)=\mathrm{Hom}(H_1(\Sigma,\Z),S^1)$, the group of unitary flat line bundles. Under this unitary description of the Jacobians, the norm map sends a character $\theta$ to $\theta\circ\pi^!$. In the ratio of the two determinants defining the norm, the signs of the permutations of the sheets cancel, and flat frames over the inverse image of a small disk about a branch value induce a holomorphic frame of the norm across its center. Hence for $\SL_n(\C)$ the fiber is a torsor under the characters trivial on $\pi^!H_1(X,\Z)$. In both cases, choosing a spectral line bundle in the fiber identifies the fiber with $\mathrm{Hom}(\Lambda_\pi,S^1)$. Since the fiber is connected of real dimension $N$ by \Cref{prop:moduli}, the group $\Lambda_\pi$ is free of rank $N$.

In the special linear case, the first homology of the fiber is $\mathrm{Hom}(\Lambda_\pi,\Z)$, which the intersection pairing identifies with $\ker(\pi_*:H_1(\Sigma,\Z)\to H_1(X,\Z))$, the orthogonal complement of $\pi^!H_1(X,\Z)$.

Now fix a cyclic direction $q_*$, with spectral curve $\pi:\Sigma\to X$ given by $(\lambda-\pi^*\omega_0)^n=\pi^*Q$. The set of cyclic directions is nonempty and connected. Indeed, since $K_X^{\otimes n}$ is generated by its global sections, the $Q$ with only simple zeros form a nonempty Zariski open subset of $H^0(X,K_X^{\otimes n})$ by Bertini's theorem. The cyclic directions are obtained from the connected space of pairs $(\omega_0,Q)$, with $\omega_0=0$ in the special linear case, by taking the coefficients of $(\lambda-\omega_0)^n-Q$ and then the weighted radial projection.

Let $\mu=\lambda-\pi^*\omega_0$. Near a zero of $Q$ one may choose a coordinate $z$ on $X$ and a local frame of $K_X$ in which the equation is $w^n=z$ and $\mu$ has coefficient $w$. Away from the zeros of $Q$ the cover is unramified. Thus $\Sigma$ is smooth, and it is connected since the local monodromy around a zero is an $n$-cycle. As a section of $\pi^*K_X$, $\mu$ has simple zeros at the ramification points. As a one-form on $\Sigma$ it is $w\,dz=nw^n\,dw$ up to a unit and vanishes to order $n$ at each of these points. In what follows we use $\lambda$ and $\mu$ for the induced one-forms. The deck transformation $\tau$ given by multiplication by $\zeta_n=\exp(2\pi\mathrm i/n)$ in the translated fiber coordinate satisfies $\tau^*\mu=\zeta_n\mu$.

Let $\Sigma^\circ$ be the complement in $\Sigma$ of the zeros of $\mu$ and of $\pi^{-1}(x)$, where $x$ may itself be a branch value. On $\Sigma^\circ$ the form $\mu$ has no zeros, and local primitives of $\mu$ are \emph{translation coordinates}. Consider the open sector $C_n=\{-r e^{\mathrm i\theta}\mid r>0,\ |\theta|<3\pi/(4n)\}$. For $z\in\overline{C_n}\setminus\{0\}$ we have
\begin{equation}\label{eq:sector}
 -\Re z>0,\qquad -\Re z>-\Re(\zeta_n^jz)\quad(1\leq j<n).
\end{equation}
Indeed, write $-z=re^{\mathrm i\theta}$ with $|\theta|\leq3\pi/(4n)<\pi/2$. For $1\leq j<n$ the angle $\theta+2\pi j/n$ has distance at least $5\pi/(4n)>|\theta|$ from $2\pi\Z$, so $\cos(\theta+2\pi j/n)<\cos\theta$. We call a piecewise smooth regular path $\gamma$ in $\Sigma^\circ$ \emph{directed} if $\mu(\dot\gamma)\in C_n$ on each piece, including the one-sided derivatives at the endpoints. By \eqref{eq:sector}, along the projection of a directed path its chosen lift gives the largest value of $-\Re\lambda$ on the tangent vector, since the contribution of $\omega_0$ is common to all branches.

We use the first author's construction of directed curves on the cyclic cover. For other root systems, see \cite[Section~11.1]{Red}.

\begin{lem}\label[lem]{lem:directed}
There are directed closed curves $\gamma_1,\ldots,\gamma_N$ in $\Sigma^\circ$ whose classes form a basis of $\Lambda_\pi$ and such that
$$
 -2\Re\int_{\gamma_i}\lambda>0,\qquad 1\leq i\leq N.
$$
\end{lem}

\begin{proof}
We first show that any two points of $\Sigma^\circ$ can be joined in either order by directed paths. For a unit vector $v\in C_n$, the translation flow in direction $v$ is defined for all times off a set of area zero, since only finitely many separatrices issue from the omitted points in either time direction. It preserves the finite flat area, and the Poincar\'e recurrence theorem for its time-one map gives recurrent points in every open disk. Let $p\in\Sigma^\circ$ and work in a translation disk about $p$. Choose $\epsilon>0$ small and a recurrent point $p_0$ sufficiently close to $p$, with a sufficiently close return at some time $T>2\epsilon$. Join a point near $p$ to $p_0+\epsilon v$ by a segment, follow the orbit of $p_0$ from time $\epsilon$ to time $T-\epsilon$, and join the endpoint, which is close to $p_0-\epsilon v$, to any point near $p$ by a segment. Both segments have directions close to $v$, hence are directed. Thus any two points sufficiently close to $p$ can be joined by a directed path. The equivalence classes for mutual accessibility by directed paths are therefore open, and there is only one since $\Sigma^\circ$ is connected.

We next show that the classes of directed loops generate $H_1(\Sigma,\Z)$. Since loops can be moved off the finite set of omitted points, it suffices to consider a loop in $\Sigma^\circ$. Subdivide it into small arcs lying in translation disks, and replace each arc from $p$ to $p'$, relative to its endpoints, by the difference of the directed segments from $p$ and $p'$ to a common point just ahead of both in direction $v$. We obtain a homologous integral cycle $c=\sum_en_ee$ consisting of finitely many directed edges $e$ with coefficients $n_e\in\Z$. For each edge with $n_e<0$ choose a directed path $r_e$ from the endpoint of $e$ to its initial point, so that $e+r_e$ is a directed loop. Then $c+\sum_{n_e<0}|n_e|(e+r_e)$ has nonnegative coefficients and decomposes into directed closed curves by matching incoming and outgoing edges at every vertex. Hence $[c]$ lies in the subgroup generated by the classes of directed loops.

Next we find a directed loop of positive period for $-2\Re\lambda$. Let $r=\lfloor n/2\rfloor$. Since $-\zeta_n^r$ equals $1$ or $\exp(-\pi\mathrm i/n)$, the intersection $C_n\cap(-\zeta_n^r)^{-1}C_n$ contains an open sector $C'_n$. Applying the recurrence argument with $C'_n$ in place of $C_n$ gives a closed curve $\gamma$ with $\mu(\dot\gamma)\in C'_n$. Both $\gamma$ and $\tau^r\circ\gamma^{-1}$ are directed, where $\gamma^{-1}$ is the reversed path, since $-\zeta_n^r\mu(\dot\gamma)\in C_n$. Their projections to $X$ have opposite orientations, so the contributions of $\pi^*\omega_0$ to their periods cancel. Hence the sum of their periods for $-2\Re\lambda$ equals the sum of their periods for $-2\Re\mu$, which is positive by \eqref{eq:sector}. One of the two loops therefore has positive period.

Fix a point $p$ on a directed loop $\gamma_0$ of positive period. A directed loop $\ell$ based at $p'$ is homologous to the difference of two directed loops at $p$: if $a$ and $b$ are directed paths from $p$ to $p'$ and from $p'$ to $p$, then $[\ell]=[b\ell a]-[ba]$. Thus there are finitely many directed loops at $p$ whose classes generate $\Lambda_\pi$. Include $\gamma_0$ among them and concatenate each of the others at $p$ with sufficiently many copies of $\gamma_0$, so that all periods become positive. Their classes $v_1,\ldots,v_l$ still generate $\Lambda_\pi$. In the special linear case the period of $\lambda$ factors through $\Lambda_\pi$, because $\int_{\pi^!c}\lambda=\int_c\tr\lambda=0$ for $c\in H_1(X,\Z)$.

Since all periods are positive, $w=\sum_jv_j\neq0$. Let $e_1$ be the primitive vector on the ray of $w$ and complete it to a basis $e_1,\ldots,e_N$ of $\Lambda_\pi$. Thus $w$ is a positive multiple of $e_1$. For $u=\sum_jm_jv_j\in\Lambda_\pi$ we have $u+kw=\sum_j(m_j+k)v_j$ with all $m_j+k>0$ for $k$ large, so $u+kw$ is the class of a directed loop at $p$ of positive period, obtained by concatenation. Choose $k$ such that this applies to the classes
$$
 e_2+kw,\quad e_1+e_2+kw,\quad e_3+kw,\ \ldots,\ e_N+kw .
$$
Subtracting the first class from the second gives $e_1$, and since $w$ is a multiple of $e_1$ we recover $e_j$ for every $j\geq2$. Hence these $N$ classes form a basis of $\Lambda_\pi$.
\end{proof}

We may take the curves of \Cref{lem:directed} smooth and their projections to $X$ in general position, with only transverse double points. Indeed, in a translation disk the two one-sided velocities at a corner lie in the open convex sector $C_n$, so rounding the corner preserves directedness. A sufficiently small $C^1$ perturbation of the projected curves lifts to a small perturbation of the curves, since the projections avoid the branch values, and it preserves the homology classes and the strict inequalities.

Let $\alpha_i=\pi\circ\gamma_i$. The images of the $\alpha_i$ avoid $x$ and the branch values of $\pi$. Every lift of $\alpha_i$ is closed, since the monodromy of $\pi$ along $\alpha_i$ fixes the sheet of $\gamma_i$ and the cyclic monodromy group acts freely on the set of sheets. The lifts of $\alpha_i$ are the curves $\tau^{j}\circ\gamma_i$, $0\leq j<n$.

\subsection{Real periods and the asymptotics of the traces}\label{sec:periods}

Let $U'\subset S(\cA_G)$ be an open ball about $q_*$ such that for every $q$ in a neighborhood of $\overline{U'}$ the spectral curve $\Sigma_q$ is smooth and connected and the curves $\alpha_i$ avoid its branch values. Over this neighborhood the spectral curves form a smooth proper family, and the permutations of the sheets along the $\alpha_i$ are locally constant, hence trivial. We denote by $\gamma_{i,q}$ the lift of $\alpha_i$ continuing $\gamma_i$. The classes of the $\gamma_{i,q}$ form a basis of $\Lambda_{\pi_q}$, because the transfer is locally constant, which follows by lifting representatives of a basis of $H_1(X,\Z)$ avoiding the branch values. For $t>0$, fiberwise multiplication $m_t$ by $t$ on $\mathrm{Tot}(K_X)$ maps $\Sigma_q$ onto $\Sigma_{t\cdot q}$ and satisfies $m_t^*\lambda=t\lambda$. Write $\gamma_{i,t\cdot q}=m_t\circ\gamma_{i,q}$. On the cone $\{t\cdot q:t>0,\ q\in U'\}$ we define the \emph{real periods}
$$
 L_i(a)=-2\Re\int_{\gamma_{i,a}}\lambda_a,\qquad\text{so that}\qquad L(t\cdot q)=tL(q),
$$
where $L=(L_1,\ldots,L_N)$.

For any smooth connected spectral curve and any basis of $\Lambda_\pi$, the differentials of the real periods along the corresponding continued cycles are linearly independent. In particular, $L$ is a local diffeomorphism on the cone over $U^\prime$.

Write $\lambda=w\,dz$ in a local coordinate $z$ on $X$, and let $\mathrm{ch}_a(w,z)=w^n+\sum_ja_j(z)w^{n-j}=0$ be the spectral equation, where the $a_j$ are expressed in the trivializations $dz^{\otimes j}$. For a tangent vector $\dot a\in\cA_G$, differentiating along fixed projections of the cycles away from the branch values gives
$$
 dL_i(\dot a)=-2\Re\int_{\gamma_{i,a}}\dot\lambda,\qquad \dot\lambda=-\frac{\dot{\mathrm{ch}}_a}{\partial\mathrm{ch}_a/\partial w}\,dz,\qquad\dot{\mathrm{ch}}_a=\sum_j\dot a_jw^{n-j}.
$$
At a ramification point we have $\partial\mathrm{ch}_a/\partial z\neq0$ by smoothness, and there
$$
 \dot\lambda=\frac{\dot{\mathrm{ch}}_a}{\partial\mathrm{ch}_a/\partial z}\,dw .
$$
Thus $\dot\lambda$ is a holomorphic one-form on $\Sigma_a$. Summing the variations of the roots shows that its trace is $-\dot a_1$. In the special linear case its periods therefore vanish on transfers. If all $dL_i(\dot a)$ vanish, then all periods of $\Re\dot\lambda$ vanish, so $\Re\dot\lambda=dF$ with $F$ harmonic on the compact curve $\Sigma_a$. Hence $F$ is constant and $\dot\lambda=0$. Over a general point of $X$, the polynomial $\dot{\mathrm{ch}}_a$ of degree at most $n-1$ in $w$ then vanishes at all $n$ roots of $\mathrm{ch}_a$, so $\dot a=0$. Since $\dim_\R\cA_G=N$, the differential of $L$ is invertible. In weighted polar coordinates $L$ is given by $(t,q)\mapsto tL(q)$, so $q\mapsto [L(q)]$ is also a local diffeomorphism near $q_*$.

For $q$ near $q_*$ and each $i$, parametrize $\alpha_i$ by $[0,1]$, let $\lambda_{i,1},\ldots,\lambda_{i,n}$ be the branches of $\lambda_q$ along $\alpha_i$, with $\lambda_{i,1}$ the branch along $\gamma_{i,q}$, and write $b_{i,j}=-2\Re\lambda_{i,j}(\dot\alpha_i)$, a function on $[0,1]$. Then $\int_0^1b_{i,1}=L_i(q)$. At $q_*$ we may order the branches so that $\lambda_{i,j}=\omega_0+\zeta_n^{j-1}(\lambda_{i,1}-\omega_0)$. The common summand $\omega_0$ cancels from the differences, and \eqref{eq:sector} and compactness give a uniform $\delta>0$ such that, for all $q$ near $q_*$,
\begin{equation}\label{eq:gap}
 b_{i,1}-b_{i,j}>\delta\qquad(j\neq1)\quad\text{on }[0,1].
\end{equation}

We call an open ball $U$ centered at $q_*$ with $\overline U\subset U'$ \emph{admissible} for the chosen curves if, on a neighborhood of $\overline U$, the $L_i$ are positive, the map $q\mapsto[L(q)]$ is injective and \eqref{eq:gap} holds for some $\delta>0$. By \Cref{lem:directed} and the above argument, every sufficiently small ball centered at $q_*$ is admissible. Denote by $\cU$ the union of all admissible balls, allowing all cyclic directions and all choices of curves.

Fix an admissible ball $U$ and let $f_i([\rho])=\tr\rho(\alpha_i)$. Since each $\alpha_i$ determines a conjugacy class in $\pi_1(X\setminus\{x\})$, the $f_i$ are regular functions on $M$.

\begin{prop}\label[prop]{prop:tests}
Over $(0,\infty)\times U$ the map $(t,q)$ is a locally trivial fiber bundle with compact connected fibers. There are $c,C,T>0$ such that for all $q\in U$, $t\geq T$, $z\in F_{t,q}$ and $1\leq i\leq N$,
\begin{equation}\label{eq:tr}
 \bigl|\log|f_i(z)|-tL_i(q)\bigr|\leq Ce^{-ct}.
\end{equation}
Moreover, let $p$ be a point on $\alpha_i$, let $\alpha_i^p$ be the loop $\alpha_i$ starting at $p$ (at a double point we specify the occurrence of $p$ on the loop), and let $P_{i,p}$ be the projection onto the eigenline of the Higgs field at $p$ specified by the lift $\gamma_{i,q}$, along the other eigenlines. Then, in the harmonic metric and uniformly in $p$, $q$ and the point of $F_{t,q}$,
\begin{equation}\label{eq:projector}
 \frac{\rho(\alpha_i^p)}{f_i([\rho])}=P_{i,p}+O(e^{-ct}).
\end{equation}
\end{prop}

\begin{proof}
The first assertion follows from \Cref{prop:moduli} and Ehresmann's theorem, since dilation preserves smoothness and connectedness of spectral curves.

Fix $i$, write $\alpha=\alpha_i$ and $b_j=b_{i,j}$, and let $\lambda_j$ be the branches as above. For the asymptotic decoupling of generically regular semisimple Higgs bundles and the Hitchin WKB problem along noncritical paths, we refer to Mochizuki \cite[Section~2]{Moc16}. The gap \eqref{eq:gap} singles out the first branch, and the estimates below are uniform as the spectral line bundle varies.

Let $H$ be the harmonic metric (\Cref{sec:nah}) of a Higgs bundle $(E,\varphi)$ in $h^{-1}(t\cdot q)$, and let $\mathbb D=\nabla_H+\varphi+\varphi^{*_H}$ be the associated flat connection on $X\setminus\{x\}$. On a disk avoiding $x$ and the branch values, $E$ splits into the eigenlines of $\varphi$, with eigenvalues $t\lambda_j$. Let $\nabla^\oplus$ be the direct sum of the Chern connections of the eigenlines with the restricted metrics. Cover the loops by finitely many disks, each contained in a larger such disk, which work for all $q\in\overline U$. On the larger disks the eigenvalues $t\lambda_j$ are bounded by $C_0t$ and pairwise separated by $c_0t$ in local coordinates, for constants $C_0,c_0>0$ independent of $q\in\overline U$ and of the point in the fiber. Thus the local estimates of Sagman and Smillie \cite[Theorem~1.4 and Corollary~C]{SS26}, which give Mochizuki's estimates in local form, yield on the smaller disks
\begin{equation}\label{eq:estimates}
 \mathbb D=\nabla^\oplus+2t\,\mathrm{diag}(\Re\lambda_j)+\mathcal E,\qquad \|\mathcal E\|_H\leq C_1e^{-c_1t},
\end{equation}
where $2t\,\mathrm{diag}(\Re\lambda_j)$ acts by the real one-form $2t\Re\lambda_j$ on the $j$-th eigenline. Indeed, on rescaling the disks to the unit disk, the ratio of the upper bound to the gap stays bounded, and the nilpotent part vanishes. By the same estimates $H$ is uniformly comparable with the orthogonal sum of its restrictions to the eigenlines, and all constants are independent of the point in the Hitchin fiber.

Along $\alpha$ choose a $\nabla^\oplus$-parallel frame of eigenvectors which is orthonormal for the direct sum metric. Let $\mathbf V(s)$ be the matrix of parallel transport of $\mathbb D$ from $\alpha(0)$ to $\alpha(s)$ in this frame, divided by $\exp(t\int_0^sb_1)$. Since $2t\Re\lambda_j(\dot\alpha)=-tb_j$, variation of constants gives
$$
 \mathbf V(s)=\mathbf V_0(s,0)-\int_0^s\mathbf V_0(s,r)\,\mathcal E(\dot\alpha(r))\,\mathbf V(r)\,dr,\quad \mathbf V_0(s,r)=\mathrm{diag}\Bigl(\exp\Bigl(t\int_r^s(b_j-b_1)\Bigr)\Bigr)_j .
$$
Since $\|\mathbf V_0(s,r)\|\leq1$ for $r\leq s$ by \eqref{eq:gap}, it follows from \eqref{eq:estimates} and Gronwall's inequality that $\mathbf V(1)=\mathbf V_0(1,0)+O(e^{-c_1t})$. All lifts of $\alpha$ close up, so the terminal frame differs from the initial one by a diagonal unitary matrix $\mathbf U_0$, the holonomy of $\nabla^\oplus$, and $\rho(\alpha)=\exp(tL_i(q))\,\mathbf U_0\mathbf V(1)$ in the initial frame. As all but the first diagonal entries of $\mathbf V_0(1,0)$ are bounded by $e^{-\delta t}$, we obtain
\begin{equation}\label{eq:holonomyentry}
 e^{-tL_i(q)}f_i=(\mathbf U_0)_{11}+O(e^{-ct}),
\end{equation}
which proves \eqref{eq:tr} since $|(\mathbf U_0)_{11}|=1$. Starting the same calculation at $p$ gives $\rho(\alpha_i^p)=\exp(tL_i(q))\bigl((\mathbf U_0)_{11}P_{i,p}+O(e^{-ct})\bigr)$, and dividing by \eqref{eq:holonomyentry} gives \eqref{eq:projector}.
\end{proof}

\begin{prop}\label[prop]{prop:tracebasis}
For every $q\in U$ and all sufficiently large $t$, the map
$$
 F_{t,q}\longrightarrow(S^1)^N,\qquad [\rho]\longmapsto\bigl(f_i([\rho])/|f_i([\rho])|\bigr)_{i=1}^N
$$
is homotopic, under the identification in \Cref{sec:directed}, to the evaluation $\theta\mapsto(\theta([\gamma_{i,t\cdot q}]))_i$ on an integral basis of $\Lambda_{\pi_{t\cdot q}}$. In particular, it is a homotopy equivalence of degree $\pm1$ and is surjective.
\end{prop}

\begin{proof}
Fix $t$ and $q$. Dilation identifies $\Sigma_q$ with $\Sigma_{t\cdot q}$ and takes the chosen basis to the corresponding basis on the latter curve. Choose a spectral line bundle $\mathcal P$ in the fiber and let $\mathcal P_\theta=\mathcal P\otimes L_\theta$, where $L_\theta$ is the unitary flat line bundle with holonomy $\theta\in\mathrm{Hom}(\Lambda_{\pi_{t\cdot q}},S^1)$. Over the unramified locus, the direct image description of the Higgs bundle shows that the eigenline along the lift $\gamma_{i,t\cdot q}$ of $\alpha_i$ is canonically the restriction of $\mathcal P_\theta$. Hence the entry $(\mathbf U_0)_{11}$ in the proof of \Cref{prop:tests} is the holonomy along $\gamma_{i,t\cdot q}$ of the Chern connection of $\mathcal P_\theta$ with the metric induced by the harmonic metric $H_\theta$.

A Poincar\'e bundle gives a holomorphic family over the corresponding Picard or Prym variety. Since the spectral curve is integral, the corresponding Higgs bundles are stable. Their Hermitian--Yang--Mills metrics are unique up to a positive constant and may be chosen locally to depend smoothly on the parameter \cite[Theorem~1]{Sim88}, \cite[pp.~768--769 and~774]{BS06}, and the factor $\|\sigma\|^{-2/n}$ is independent of $\theta$. Thus the above holonomies depend continuously on $\theta$.

On the unramified locus of $\Sigma_{t\cdot q}$ away from the inverse image of $x$, interpolate between the metric on $\mathcal P_\theta$ induced by $H_\theta$ and the product of a fixed metric on $\mathcal P$ with the unitary flat metric on $L_\theta$, by taking geometric means with exponents $1-u$ and $u$, $0\leq u\leq1$. On overlaps the metrics differ by factors depending only on $\theta$ and $u$, so that the Chern connections along the curves agree. This gives a continuous homotopy of holonomies. The holonomy at $u=1$ is $c_i\,\theta([\gamma_{i,t\cdot q}])$ for some $c_i\in S^1$ independent of $\theta$. Finally, for $t$ large, \eqref{eq:holonomyentry} gives a straight-line homotopy in $\C^\times$ from $e^{-tL_i(q)}f_i$ to $(\mathbf U_0)_{11}$. Radial projection to $S^1$ and removal of the constants $c_i$ give the assertion. Evaluation on a basis is an isomorphism of tori, so the map has degree $\pm1$ and is surjective.
\end{proof}

\subsection{Holomorphic coordinates on sectors}\label{sec:sector}

For an open ball $B$ whose closure lies in the open simplex $\{u\in\R^N_{>0}:\sum_iu_i=1\}$ and for $R>0$, the \emph{sector} $\cT(B,R)$ is
$$
 \cT(B,R)=\{y\in(\C^\times)^N:\ \log|y|=su,\ u\in B,\ s>R\}.
$$
We say that $\cT(B,R)$ is a sector \emph{about the ray} of $v\in\R^N_{>0}$ if $v/\|v\|_1\in B$.

The logarithmic image $\{v:\ v/\|v\|_1\in B,\ \|v\|_1>R\}$ of a sector is convex, and $\cT(B,R)$ is the product of this image with $(S^1)^N$ in the coordinates $(\log|y|,\arg y)$. In particular, $\arg:\cT(B,R)\to(S^1)^N$ is a homotopy equivalence.

We return to \Cref{setting:local}, fix one sheet and omit the superscript $k$.

\begin{prop}\label[prop]{prop:sector}
Suppose that $M$ is affine, that the fibers $F_{t,q}$ on this sheet are homeomorphic to $(S^1)^N$, and that $\arg f:F_{t,q}\to(S^1)^N$ has degree $\pm1$ for all large $t$. For every $q_0\in U$ there is a sector $\cT$ about the ray of $L(q_0)$ such that $f=(f_1,\ldots,f_N)$ maps a connected component of $f^{-1}(\cT)$ biholomorphically onto $\cT$. This component contains $F_{t,q}$ for all $q$ near $q_0$ and all sufficiently large $t$. Moreover, given a neighborhood $U_0\subseteq U$ of $q_0$ and $T_0>t_0$, the sector can be chosen so that the component lies in the sheet over $(T_0,\infty)\times U_0$.
\end{prop}

\begin{proof}
Take a ball $U_1$ about $q_0$ with closure in $U_0$ such that $q\mapsto[L(q)]$ is one-to-one on a neighborhood of $\overline{U_1}$. Let $\mathcal D=(t_1,\infty)\times U_1$ with $t_1>T_0$ so large that the $f_i$ have no zeros on the sheet over $\overline{\mathcal D}$. Use the trivialization of \Cref{setting:local} to identify this sheet over $\overline{\mathcal D}$ with $\overline{\mathcal D}\times(S^1)^N$. In logarithmic polar coordinates $(\log|y|,\arg y)$ on $(\C^\times)^N$, the map $f$ on this product is homotopic to
$$
 (t,q,\theta)\longmapsto\bigl(tL(q),\arg f(t,q,\theta)\bigr)
$$
by linear interpolation in the first factor. Choose a ball of normalized directions, with closure in the image of $U_1$, containing $L(q_0)/\|L(q_0)\|_1$. If $t_1$ is large, the interpolation misses these directions over $\partial U_1$ by the uniform error in \eqref{eq:growth}, and its radial size is bounded above and below by positive multiples of $t$. Take $R$ so large that the interpolation misses the resulting sector $\cT$ at $t=t_1$ as well. The inverse image of each compact subset of $\cT$ under the entire homotopy stays away from the boundary of $\mathcal D$ and has bounded $t$, hence is compact in $[0,1]\times\mathcal D\times(S^1)^N$.

Increasing $R$ if necessary, we have $\log|\cT|\subseteq\{tL(q):(t,q)\in\mathcal D\}$. The degree over any point of $\cT$ is therefore $\pm1$. Indeed, for the displayed map we may deform the angular factor to its value at a fixed $(t,q)$, by contractibility of $\mathcal D$, and the first factor is a diffeomorphism onto its image. Here the degree is computed on the oriented topological manifold $\mathcal D\times(S^1)^N$, oriented so as to agree with the complex orientation at a smooth point. Since the smooth locus of this connected normal analytic open set is connected, the orientations agree on the whole smooth locus.

Let $\mathcal W$ be the intersection of $f^{-1}(\cT)$ with the sheet over $\mathcal D$. By the boundary avoidance above, $\mathcal W$ is open and closed in $f^{-1}(\cT)$, and $f:\mathcal W\to\cT$ is proper. Since $M$ is affine, its coordinate functions are constant on every irreducible component of a compact analytic subset. Hence each fiber, and therefore $f:\mathcal W\to\cT$, is finite. Every irreducible component of $\mathcal W$ maps onto $\cT$, since it has dimension $N$. Outside the images of the singular locus and the critical locus, each preimage point contributes $+1$ to the degree by the complex orientation. Hence $\mathcal W$ is connected and $f|_{\mathcal W}$ has degree one. Since $\mathcal W$ is normal and irreducible and $\cT$ is smooth, the finite map $f|_{\mathcal W}$ of degree one is biholomorphic by the uniqueness of normalization \cite[Chapter~8]{GR84}. The assertion about the fibers follows from \eqref{eq:growth}, and $\mathcal W$ lies over $\mathcal D$ by construction. If we decrease $U_0$ or increase $T_0$, we may take the new sector inside the old one, and the two inverse branches agree on the smaller sector since their images meet along $F_{t,q_0}$ for all large $t$.
\end{proof}

\begin{proof}[Proof of \Cref{thm:app}]
Let $U$ be an admissible ball centered at $q_*$. By \Cref{prop:tests}, \Cref{setting:local} holds on $U$ with $e=1$ and the trace functions $f_i$. For every $q_0\in U$, the fibers near $q_0$ are real tori of dimension $N$, and $\arg f$ has degree $\pm1$ on them for all sufficiently large $t$ by \Cref{prop:tracebasis}. By affineness of $M$, \Cref{prop:sector} gives a biholomorphism from an open set $V\subset M$ onto a sector, with $F_{t,q}\subset V$ for $q$ near $q_0$ and $t$ large. Both $\arg f:V\to(S^1)^N$ and its restriction to $F_{t,q}$ are homotopy equivalences, so the inclusion $F_{t,q}\hookrightarrow V$ is a homotopy equivalence. Taking $q_0=q_*$ and shrinking $U$ about $q_*$ gives the theorem, with \eqref{eq:introasymptotics} following from \eqref{eq:tr}.
\end{proof}

\section{The dual boundary complex and the geometric \texorpdfstring{$P=W$}{P=W} conjecture}\label{sec:dualcomplexproof}

We now prove \Cref{thm:pl,thm:main}. Let $\omega$ be the Goldman symplectic form on the irreducible locus of $M=M_\B^d(X,G)$ for the trace pairing \cite{Gol84,GHJW}, and let $\Omega=\omega^b/b!$. Write $J=\mathrm{Hom}(\pi_1(X),\C^\times)$ and $\Gamma=J[n]$. Tensoring by a character in $\Gamma$ preserves $\omega$ since it leaves the adjoint local system unchanged.

To compute the skeleton $\cS_G=\cS(\C(M),\Omega)$ of \Cref{sec:skeleta}, we cut $X$ into pairs of pants and order the eigenvalues of the monodromy along each cutting circle. For $\SL_n(\C)$ we use the construction of the first author. On the resulting cover $\widehat M$, the ordered eigenvalues, the remaining coordinates on the Fock--Goncharov tori and the characters of the gluing torus give birational coordinates in which $\Omega$ is a constant multiple of a product of logarithmic differentials. By \Cref{prop:ordered}, after a piecewise linear change of coordinates on the space of monomial valuations, the Galois group acts linearly and is generated by rotations fixing subspaces of codimension two. Lange's theorem then identifies the quotient with $\R^N$. In \cite[Appendix~C]{Red} we carried out the construction for reductive groups using maximal tori and the Weyl group.

\subsection{Fock--Goncharov coordinates on a pair of pants}\label{sec:pants}

In \Cref{sec:pants,sec:sewing} we take $G=\SL_n(\C)$. Let $H\subset G$ be the diagonal torus, $H_{\mathrm{ad}}$ its image in $\PGL_n(\C)$, and $w_0$ the permutation reversing the order of $1,\ldots,n$. We identify the center of $G$ with $\mu_n$ and the real cocharacter space of $H$ with $\mathfrak h_\R=\{u\in\R^n:\sum_iu_i=0\}$.

Choose a pants decomposition of $X$ whose dual graph $(V,E)$ is connected and has no loop edges, and denote the pairs of pants and the cutting circles by $P_v$ and $C_e$, respectively. Thus $|V|=2g-2$ and $|E|=3g-3$. For instance, one may start with two vertices joined by three edges and increase the genus by replacing an edge by two end edges joined by a double edge. We may assume that $x$ lies in the interior of $P_{v_0}$. Orient the edges of the graph and take the peripheral loops of $P_v$ with the pair of pants on their right. For $e:v\to v'$ we orient $C_e$ by the peripheral loop of $P_v$.

With the usual choice of based loops on $P_v$, the product of the three boundary monodromies is $\epsilon_v\,\id$, where $\epsilon_v=1$ for $v\neq v_0$ and $\epsilon_{v_0}=\zeta^{-1}$, because the fourth loop on $P_{v_0}\setminus\{x\}$ is a positive meridian about $x$. The boundary word of the excised disk in \cite[Appendix~C.3]{Red} has the opposite orientation. The associated projective local system extends over $x$.

A \emph{framing} of a local system on a pair of pants is a flat full flag at each boundary circle, invariant under the boundary monodromy. Regard the pair of pants as a sphere with three punctures and triangulate it by two ideal triangles. By Fock and Goncharov \cite[Theorem~9.2 and Corollary~9.1]{FG06}, the framed projective local systems are birationally parametrized by a torus $Q_v$ of dimension $n^2-1$, and the reconstruction of the local system is regular on $Q_v$. We recall the coordinates to describe the effect of changing one flag.

In the following formulas $F,G',H',E'$ denote full flags. For the flags $F,G',H'$ at the vertices of a lifted triangle, in cyclic order, let $\Delta_{abc}=[F_a,G'_b,H'_c]$ be the determinant of the first $a$, $b$ and $c$ vectors of bases adapted to the three flags, where $a+b+c=n$. At an interior vertex $(a,b,c)$ of the $n$-triangulation of the triangle, the coordinate is the triple ratio
\begin{equation}\label{eq:face}
 X_{abc}=\frac{\Delta_{a-1,b+1,c}\,\Delta_{a,b-1,c+1}\,\Delta_{a+1,b,c-1}}
 {\Delta_{a+1,b-1,c}\,\Delta_{a,b+1,c-1}\,\Delta_{a-1,b,c+1}} .
\end{equation}
If the two triangles adjacent to the edge $FH'$ are $(F,G',H')$ and $(F,H',E')$, the coordinate at the point $(i,b)$ of this edge, where $i+b=n$ and $i,b>0$, is the cross ratio
\begin{equation}\label{eq:edge}
 X_{ib}=-\frac{[F_i,H'_{b-1},E'_1]\,[F_{i-1},H'_b,G'_1]}
 {[F_i,H'_{b-1},G'_1]\,[F_{i-1},H'_b,E'_1]} .
\end{equation}

Fix a puncture with flag $F$ and an index $1\leq i<n$, with $F_0=0$. In the two triangles, the segments of the $n$-triangulation with first index $i$ form a cycle of length $\ell=2(n-i)$ around the puncture. Follow its lift from the edge $FH'$ to the edge $FG'$ in the triangle $(F,G',H')$ and continue around the puncture. At each vertex $(i,b,c)$ of the cycle let $z_j$ be the image of $(G'_b+H'_c)\cap F_{i+1}$ in $\mathbb P(F_{i+1}/F_{i-1})$, in an affine coordinate with $F_i/F_{i-1}$ at infinity. Common endpoints of successive segments are counted once. Denote the corresponding coordinates of $Q_v$ by $X_j$, with $X_{j+\ell}=X_j$. Writing $d_j=z_{j+1}-z_j$, we have
\begin{equation}\label{eq:cycle}
 X_j=d_j/d_{j-1},\qquad h=\prod_{j=1}^\ell X_j ,
\end{equation}
where $z\mapsto hz+u$ is the monodromy along the cycle. Indeed, at an edge, projection modulo $F_{i-1}+H'_{b-1}$ gives the four points $\infty,z_{j-1},z_j,z_{j+1}$ in \eqref{eq:edge}. At an interior vertex, the quotient by $F_{i-1}+G'_{b-1}+H'_{c-1}$ reduces \eqref{eq:face} to the case $(a,b,c)=(1,1,1)$, cf.\ \cite[Section~8]{GS18}. Take $F_1=\langle e_1\rangle$, $F_2=\langle e_1,e_2\rangle$ and normalize $g_1,h_1$ to have last coordinate one. Then $g_1-h_1=r(z_j,1,0)$ for some $r\neq0$, and we can take $g_2=(z_{j+1},1,0)$ and $h_2=(z_{j-1},1,0)$, so that the triple ratio reduces to $\Delta_{021}/\Delta_{012}=(z_j-z_{j+1})/(z_{j-1}-z_j)$. The second equality in \eqref{eq:cycle} follows from $d_{j+\ell}=hd_j$.

For a Hitchin representation of the double of a pair of pants, choose the Frenet flags determined by an ideal triangulation subordinate to the two pairs of pants. Up to the orientation conventions, the logarithms of \eqref{eq:face} and \eqref{eq:edge} give the triangle and isolated edge invariants of Sun, Wienhard and Zhang \cite[Sections~2.3 and~5]{SWZ20}. Taking logarithms in \eqref{eq:cycle} gives the length formula of Bonahon and Dreyer \cite{BD14}, with the sign and the index $i$ or $n-i$ as in \cite[(5.3)]{SWZ20}. Together with the symplectic closed edge invariants for a compatible bridge system, these invariants on the two pairs of pants give the parametrization of \cite[Theorem~5.20]{SWZ20} in which the Goldman form is constant by the symplectic trivialization of Sun and Zhang \cite{SZ25}.

The multiplier $h$ is the ratio of two consecutive eigenvalues of the boundary monodromy or its inverse. Thus the map $q_v:Q_v\to H_{\mathrm{ad}}^3$ given by the three ordered spectra is a homomorphism of tori. On
$$
 \widetilde Q_v=Q_v\times_{H_{\mathrm{ad}}^3}H^3
$$
the three boundary monodromies lift uniquely to $\SL_n(\C)$ with the given ordered spectra: normalizing each matrix representative by the prescribed eigenvalue on the first line of the flag gives a regular lift independent of the representative. The product of the three lifts is $\delta_v\,\id$ with $\delta_v\in\mu_n$.

\begin{lem}\label[lem]{lem:lattice}
The homomorphism $q_v$ is surjective and each of its fibers has $n$ connected components. The connected components of $\widetilde Q_v$ are the loci $\{\delta_v=\epsilon\}$, $\epsilon\in\mu_n$, and each of them maps onto $H^3$ with connected fibers.
\end{lem}

\begin{proof}
On each copy of $H_{\mathrm{ad}}$ use the simple roots or their inverses as coordinates, so that the coordinates of $q_v$ are the products \eqref{eq:cycle}. In the cokernel of the induced map of cocharacter lattices, let $e_{p,i}$ be the class of the basis vector corresponding to the puncture $p$ and the index $i$. Each edge coordinate occurs in two cycles and each interior coordinate in three cycles, always with exponent one. Hence, for the three punctures $p_1,p_2,p_3$, the cokernel is generated by the $e_{p,i}$ subject to the relations
$$
 e_{p_k,i}+e_{p_l,n-i}=0,\qquad e_{p_1,a}+e_{p_2,b}+e_{p_3,c}=0\quad(a+b+c=n,\ a,b,c>0),
$$
the first for every edge, joining $p_k$ and $p_l$, and every $0<i<n$. The first relations show that $e_{p,i}=e_i$ does not depend on $p$ and that $e_{n-i}=-e_i$. The second ones then give $e_{a+b}=e_a+e_b$ for $a+b<n$. Hence $e_i=ie_1$ and $ne_1=0$. On the other hand, $e_{p,i}\mapsto i\bmod n$ is well defined and surjective, so the cokernel is $\Z/n\Z$. The first assertion follows from the Smith normal form.

The projection $\widetilde Q_v\to H^3$ is a surjective homomorphism with kernel isomorphic to $\ker q_v$. The identity component of $\widetilde Q_v$ still maps onto $H^3$, since its image is a closed connected subgroup of finite index. Consequently $\widetilde Q_v$ has at most $n$ components. Changing a single lift by an element $\xi\in\mu_n$ multiplies $\delta_v$ by $\xi$, so the locally constant function $\delta_v$ takes all $n$ values, and $\widetilde Q_v$ has exactly $n$ components, the loci $\{\delta_v=\epsilon\}$. Each fiber of $\widetilde Q_v\to H^3$ has $n$ connected components and meets each of the $n$ components of $\widetilde Q_v$, hence meets each of them in exactly one connected component.
\end{proof}

\begin{example}
For $n=2$ there are no interior vertices, $Q_v=(\C^\times)^3$ has one coordinate $X_e$ for each of the three edges, and each cycle consists of the two edges at a puncture. In the coordinates used in the proof we have $q_v(X)=(X_2X_3,X_3X_1,X_1X_2)$, where $X_j$ corresponds to the edge opposite $p_j$. The exponent matrix has determinant $2$, in accordance with \Cref{lem:lattice}.
\end{example}

Each locus $\{\delta_v=\epsilon\}$ is a translate of a torus, and its projection to $H^3$ splits after choosing an origin above the identity, since the corresponding exact sequence of free cocharacter lattices splits. The projection of this locus to $Q_v$ is finite \'etale and surjective, being the restriction to one component of the pullback of the isogeny $H^3\to H_{\mathrm{ad}}^3$.

For a puncture $p$ and $1\leq i<n$, let $\sigma_{p,i}$ be the change of framing which interchanges the $i$-th and $(i+1)$-st eigenlines of the boundary monodromy at $p$, defined on the regular semisimple locus.

\begin{lem}\label[lem]{lem:wall}
The map $\sigma_{p,i}$ is a birational involution of $Q_v$. Let $\nu$ be a monomial valuation in the coordinates of $Q_v$ with $\nu(h)=0$, where $h$ is the multiplier of the $(p,i)$-cycle. Then $\nu(\sigma_{p,i}^*X)=\nu(X)$ for every coordinate $X$ of $Q_v$.
\end{lem}

\begin{proof}
Replace the point $\infty$ in the affine coordinate above by the second fixed point $c=u/(1-h)$ of $z\mapsto hz+u$, and write
$$
 S_j=z_{j+\ell}-z_j=(h-1)(z_j-c)=\sum_{a=0}^{\ell-1}d_{j+a}.
$$
In a determinant involving $F_i$, the last vector of the block $F_i$ enters through a linear form on $F_{i+1}/F_{i-1}$ with kernel $z_j$. The change of flag therefore multiplies the determinant by $c-z_j$ up to a common scalar, while the exterior products in all other dimensions can be kept fixed. By \eqref{eq:face} and \eqref{eq:edge}, each coordinate is multiplied by a product of ratios $S_j/S_k$. The common scalars cancel separately at each lift of $p$, including the two lifts occurring at the edge opposite $p$.

By \eqref{eq:cycle}, $S_j/d_0$ is a Laurent polynomial with positive coefficients in the cycle coordinates. Hence the new determinants are generically nonzero, and changing the flag twice gives the identity. Since $\nu$ is monomial, $\nu(S_j/d_0)$ is the minimum of the values of the summands $d_{j+a}/d_0$. Passing from $j$ to $j+1$ replaces $d_j/d_0$ by $d_{j+\ell}/d_0=hd_j/d_0$, which has the same value when $\nu(h)=0$. Thus $\nu(S_j/S_k)=0$ for all $j,k$, including the case of a cycle of length two.
\end{proof}

\subsection{Sewing along the cutting circles}\label{sec:sewing}

On the open subset of $M$ where the monodromies along all the $C_e$ are regular semisimple, let $\widehat M$ be the finite \'etale cover obtained by ordering their eigenvalues. An ordering along $C_e$ gives the two ordered spectra
\begin{equation}\label{eq:orders}
 \lambda_e\qquad\text{and}\qquad w_0(\lambda_e^{-1}),\qquad \lambda_e\in H,
\end{equation}
at the initial and the terminal vertex of $e$, respectively, so that the corresponding flags are opposite under the gluing. Let $B$ be the fiber product over $H^E$ of the loci $\{\delta_v=\epsilon_v\}\subset\widetilde Q_v$, where $H^E\to H^3$ is given at each vertex by the prescriptions \eqref{eq:orders} for the three incident edges. In particular, the central product $\epsilon_v$ is imposed at each vertex, and the two values in \eqref{eq:orders} are matched without any further central factor.

Let $m=(3g-3)(n-1)$ and $\kappa=(n-1)(n-2)$. Choosing a splitting as above at each vertex, we see from \Cref{lem:lattice} that $B$ is a translate of a torus with coordinates $u_{e,j}=\lambda_{e,j}$, $e\in E$, $1\leq j<n$, which we enumerate as $u_1,\ldots,u_m$, and character coordinates $z_{v,1},\ldots,z_{v,\kappa}$ on the residual tori at the vertices. Thus
$$
 \dim B=m+(2g-2)\kappa=N-m .
$$
The projections of $B$ to the individual tori $Q_v$ are dominant, because the three edges incident to each vertex are distinct. The map $B\to\prod_vQ_v$ has finite fibers, since only the lifts of the ordered spectra have to be chosen. As this map is a homomorphism up to translation, the characters coming from the $Q_v$ span the rational character space of $B$, up to constant factors.

At a general point of $B$ all boundary monodromies are regular semisimple and the lifted local systems on the individual pairs of pants are irreducible. Indeed, a common invariant subspace of dimension $0<j<n$ would give three sets of $j$ eigenvalues, one at each boundary circle, whose total product is $\epsilon_v^j$, and this imposes one of finitely many proper equations on the three independent spectra at $v$.

Over $\C(B)$ choose representatives of the projective local systems by normalizing two flags of a triangle to the standard opposite flags and the first line of the third flag to $\langle(1,\ldots,1)\rangle$. This normalization is unique, since this line has nonzero projection to every summand of the decomposition given by the first two flags. The lifted monodromies are therefore rational over $\C(B)$, and so are their eigenlines. Choose rational eigenbases of determinant one. Along each $C_e$, an intertwiner identifying the monodromy on one side with the inverse of the monodromy on the other side is given in these bases by $\dot w_0h_e$, with $h_e\in H$ and a fixed representative $\dot w_0\in\SL_n(\C)$ of $w_0$. The only automorphisms of the local systems on the pieces are central, so the gluings are parametrized by the torus
\begin{equation}\label{eq:torus}
 T=H^E/\delta(\mu_n^V),\qquad \delta\bigl((c_v)_v\bigr)_e=c_{v'}c_v^{-1}\,\id\quad(e:v\to v').
\end{equation}
Let $y_1,\ldots,y_m$ be a basis of the character lattice of $T$. Write $W=(\mathfrak S_n)^E$ and $\mathfrak a=\mathfrak h_\R^E$. We denote the pullback of $\Omega$ to $\widehat M$ by the same letter.

\begin{prop}\label[prop]{prop:ordered}
The ordered cover $\widehat M$ is irreducible, with function field $\C(B\times T)$ and Galois group $W$ over $\C(M)$. In the coordinates $(u,z,y)$ the pullback of $\Omega$ is a constant multiple of the product of the logarithmic differentials. There is a $W$-equivariant homogeneous piecewise linear homeomorphism
$$
 \cS(\C(\widehat M),\Omega)\longrightarrow\R^{(2g-2)\kappa}\oplus\mathfrak a\oplus\mathfrak a,
$$
where $W$ acts trivially on the first summand and by simultaneous permutations on the last two.
\end{prop}

\begin{proof}
By van Kampen's theorem for the fundamental groupoid of $X\setminus\{x\}$, the lifted local systems on the pieces together with the identifications along their boundaries determine a global local system with the prescribed monodromy around $x$. The identifications along a spanning tree transport the local systems at the vertices to a common base point, and the remaining identifications give the generators corresponding to the cycles of the graph. Irreducibility on a single piece implies irreducibility on the surface. The resulting rational map from $B\times H^E$ to the ordered cover is invariant under $\delta(\mu_n^V)$ and hence descends to $B\times T$. Conversely, restricting the ordered global local system recovers the point of $B$ and the identifications up to the automorphisms of the pieces, which act as in \eqref{eq:torus}. Thus $B\times T\dashrightarrow\widehat M$ is generically injective, and the open set defining the cover is nonempty. Since $\dim T=m$ and $\dim(B\times T)=N$, the map is birational onto a component of $\widehat M$.

The simple transposition $(i,i+1)$ at $e$ changes the framings at the two incident vertices by $\sigma_{p,i}$ and $\sigma_{p',n-i}$, respectively. By dominance of the vertex projections and \Cref{lem:wall}, these changes are defined at a general point, and they preserve the central products since the lifted monodromies are unchanged. They therefore give a birational transformation of $B$. Reordering a glued local system yields data in the same charts, so the above component is preserved by every simple transposition. The base of the cover is normal and irreducible by \Cref{prop:moduli}, so every component of the finite \'etale cover dominates it. Since $W$ acts simply transitively on each geometric fiber, there is only one component.

We compute the Goldman form on a pair of pants relative to the field $K_v=\C(H^3)$ of the three ordered spectra. At $v_0$ we first multiply the third boundary monodromy by $\epsilon_{v_0}^{-1}$, which leaves the adjoint local system unchanged. Over $K_v$ the boundary conjugacy classes are fixed and the ordered eigenlines determine the flags. In the coordinates $z_{v,j}$ write the relative form as
$$
 \sum_{i<j}c_{ij}\,d\log z_{v,i}\wedge d\log z_{v,j}.
$$
All word traces are regular on this torus by the reconstruction and the normalization of the lifts. By \cite[Lemma~3.3]{Red}, applied over $K_v$, the relative form is regular on the torus and logarithmic along the coordinate boundary of $(\mathbb P^1)^\kappa$. The logarithmic differentials above form a global frame of the logarithmic cotangent bundle, so $c_{ij}\in K_v$. Taking the double residue along $z_{v,i}=z_{v,j}=0$ gives $c_{ij}\in\Q$ by the same lemma. The relative form is nondegenerate at the generic point by surface duality \cite[Section~3]{GHJW}. For $n=2$ there are no such coordinates.

Along a cutting circle, an infinitesimal twist by a traceless diagonal element $\xi$ is represented on a collar by $\xi\,df$ for a cutoff function $f$ increasing from zero to one across the collar. Integrating across the collar and then along the circle, we obtain the pairing with a tangent cocycle, namely $\pm\tr(\xi\,d\log\lambda_e)$ \cite{Gol84}, \cite[Theorems~4.5 and~4.7]{Gol86}. In the first $n-1$ diagonal coordinates the matrix of the trace pairing is $I_{n-1}+\mathbf 1\mathbf 1^{\mathrm t}$, where $\mathbf 1=(1,\ldots,1)^{\mathrm t}$. Its determinant is $n$. The pullback of the character lattice of $T$ has index $n^{|V|-1}$ in that of $H^E$, since the kernel of $\delta$ in \eqref{eq:torus} is the diagonal $\mu_n$, so the change of basis on the logarithmic twist vectors has determinant $\pm n^{1-|V|}$. Hence the matrix pairing the logarithmic $y$-directions with the logarithmic $u$-directions is constant with determinant $\pm n^{|E|-|V|+1}=\pm n^g$. The $y$-directions pair trivially with the $z$-directions and with one another.

A deformation fixing the spectra restricts to a coboundary on each collar. Subtracting the covariant derivative of a cutoff times a primitive, we can take representatives vanishing near the cutting circles. Thus, on the kernel of $d\log u$, the pairing modulo twists is the direct sum of the relative pairings on the pieces. The adjoint local system extends over $x$. In the top exterior power all the twists must pair with the eigenvalue directions, and we obtain
$$
 \Omega=c\bigwedge_{i=1}^m d\log u_i\wedge\bigwedge_{v\in V}\bigwedge_{j=1}^\kappa d\log z_{v,j}\wedge\bigwedge_{i=1}^m d\log y_i,\qquad c\in\C^\times.
$$

It remains to describe the action of $W$ on the skeleton. On the product of projective lines compactifying $B\times T$ in the coordinates $(u,z,y)$, the divisor of $\Omega$ is minus the boundary. By \eqref{eq:sk}, $\cS(\C(\widehat M),\Omega)$ is the space of monomial valuations in these coordinates, which we identify with $\mathfrak b\oplus\mathfrak a$, where $\mathfrak b$ is the real cocharacter space of $B$ after choosing an origin and we have used \eqref{eq:torus} for the second summand. Let $\mathrm{pr}:\mathfrak b\to\mathfrak a$ be the projection to the eigenvalue directions, $\nu\mapsto (\nu(\lambda_{e,j}))_{e\in E,1\le j\le n}$. Reordering preserves $\Omega$ and hence $\cS(\C(\widehat M),\Omega)$. It preserves the subfield $\C(B)$, acting there independently of the gluings, so $W$ acts on $\mathfrak b$ by restriction of valuations, and $\mathrm{pr}$ is equivariant for the permutation action on $\mathfrak a$. This action is homogeneous and piecewise linear, since the value of a rational function at a monomial valuation is the difference of the minimal weights in its numerator and its denominator.

Let $\nu\in\mathfrak b$ and suppose that a simple transposition $s\in W$ fixes $\mathrm{pr}(\nu)$. We claim that $s\nu=\nu$. The projection $B\to Q_v$ is a dominant homomorphism up to translation, so distinct characters of $Q_v$ have distinct pullbacks up to constants, and a monomial valuation on $B$ restricts to a monomial valuation in the coordinates of $Q_v$. The hypothesis says that the restricted valuations satisfy $\nu(h)=0$ on both sides of the cutting circle, with $h$ as in \eqref{eq:cycle}. By \Cref{lem:wall}, applied to the indices $i$ and $n-i$ on the two sides, the values of all coordinates of the $Q_v$ are unchanged. As these coordinates determine a point of $\mathfrak b$, the claim follows.

Let $\varsigma:\mathfrak a\to\mathfrak b$ be a linear section of $\mathrm{pr}$. For $\nu\in\mathfrak b$ let $\nu^+$ be an element of its $W$-orbit with $\mathrm{pr}(\nu^+)$ in the closed dominant chamber. Then $\nu^+$ is unique, since the stabilizer of $\mathrm{pr}(\nu^+)$ is generated by the simple transpositions in the walls containing this point, each of which fixes $\nu^+$ by the claim. Consequently the map
$$
 \mathfrak b\longrightarrow\ker\mathrm{pr}\oplus\mathfrak a,\qquad \nu\longmapsto\bigl(\nu^+-\varsigma(\mathrm{pr}(\nu^+)),\ \mathrm{pr}(\nu)\bigr)
$$
is a $W$-equivariant piecewise linear homeomorphism, with $W$ acting trivially on $\ker\mathrm{pr}\cong\R^{(2g-2)\kappa}$. For $(\xi,a')$ in the target choose $w\in W$ with $wa'$ dominant. The inverse is $(\xi,a')\mapsto w^{-1}(\xi+\varsigma(wa'))$, which is independent of the choice of $w$ even on the walls, by the claim.

Changing the ordering conjugates a diagonal twist by the corresponding permutation. In our rational trivialization, the new gluing parameter divided by the permuted one is therefore invariant under translation by $T$, hence is a rational function on $B$ with values in $T$. Passing to valuations, we obtain for $w\in W$
$$
 w(\nu,x)=(w\nu,\ wx+b_w(\nu)),\qquad(\nu,x)\in\mathfrak b\oplus\mathfrak a,
$$
where the entries of $b_w$ are values of rational functions on $B$, hence homogeneous piecewise linear functions of $\nu$. The group law gives $b_{ww'}(\nu)=w\,b_{w'}(\nu)+b_w(w'\nu)$. Hence
$$
 \bar b(\nu)=\frac1{|W|}\sum_{w'\in W}b_{w'}(w'^{-1}\nu)\qquad\text{satisfies}\qquad \bar b(w\nu)=w\,\bar b(\nu)+b_w(\nu).
$$
Replacing $x$ by $x-\bar b(\nu)$ makes the action on the second summand linear. Together with the change of coordinates on $\mathfrak b$ this proves the assertion.
\end{proof}

\subsection{The dual complex and the comparison at infinity}\label{sec:proofpl}\label{sec:proofmain}

We now consider both $\SL_n(\C)$ and $\GL_n(\C)$.

\begin{proof}[Proof of \Cref{thm:pl}]
The prescribed scalar conjugacy class gives a reduced closed Poisson subvariety of the character variety of $X\setminus\{x\}$ \cite[Lemma~11.6]{SuLCY26}. As $M$ is normal and irreducible by \Cref{prop:moduli}, the construction of the second author \cite[Propositions~11.4 and~11.5]{SuLCY26} gives a normal projective Poisson compactification $Z$ with Poisson boundary $D_Z$ supporting an ample Cartier divisor $A$. One can take for $A$ the divisor of a sufficiently divisible power of the homogenizing variable in the normalized Rees algebra. Here the peripheral word in \cite[Section~4.1]{SuLCY26} equals $\zeta^{-1}\id$. In particular, \eqref{eq:numerical} holds (\Cref{sec:volume}).

We apply \Cref{thm:degree} with $M'=M_\Dol^d(X,G)$, the Hitchin map and the weight $j$ on $H^0(X,K_X^{\otimes j})$. The local real dimension of $M'$ is $2N$ at every point by the homeomorphism $\Psi$ and the irreducibility of $M$, so $M'$ is equidimensional. Over an admissible ball the Hitchin fibers are smooth and connected by \Cref{prop:moduli}. The real periods are positive and $(t,q)\mapsto tL(q)$ is a local diffeomorphism by \Cref{sec:periods}. Hence \Cref{prop:tests} gives the required estimates with $e=1$. In particular, a meridian at the crossing of \Cref{thm:criterion} is nonzero in homology, because the $b$-th power of an ample class on $M'$ has positive integral on the corresponding Hitchin fiber.

By \Cref{prop:volume} we may take $\eta=\Omega$. The proof of \Cref{thm:degree} gives a projective $\Q$-factorial crepant dlt modification $f:(Y_0,D_0)\to(Z,D_Z)$, isomorphic over $M$, with $\Div_{Y_0}(\Omega)=-D_0$. In particular, $K_{Y_0}+D_0\sim0$. By \Cref{rem:subdivision}, we may choose $f$ so that all nonempty intersections of components of $D_0$ are irreducible. We fix this model throughout. Its dual complex is an orientable closed pseudomanifold of dimension $N-1$ whose maximal simplices are connected through faces of codimension one.

To see that $Y_0$ is of Fano type, we argue as in \cite[Proposition~11.2]{SuLCY26}. Since $\mathrm{Supp}(f^*A)=D_0$, the divisor $\Delta_\epsilon=D_0-\epsilon f^*A$ is effective with coefficients less than one for rational $0<\epsilon\ll1$, and $(Y_0,\Delta_\epsilon)$ is klt because $Y_0$ is $\Q$-factorial and $(Y_0,D_0)$ is dlt. By Kodaira's lemma, $\epsilon f^*A\sim_\Q H'+E$ with $H'$ ample and $E$ effective. For rational $0<\delta\ll1$ the pair $(Y_0,\Delta_\epsilon+\delta E)$ is klt and
$$
 -(K_{Y_0}+\Delta_\epsilon+\delta E)\sim_\Q(1-\delta)\epsilon f^*A+\delta H'
$$
is ample.

We next show that $\Gamma$ acts trivially on $\cS_G$. Tensoring by a unitary flat line bundle of order dividing $n$ preserves Hitchin's equations, the characteristic coefficients and the determinant. Thus each $F_{t,q}$ is $\Gamma$-invariant. Inside any nonempty open subset of an admissible ball, the proof of \Cref{thm:degree} gives a smaller open ball and a full crossing of $(Y_0,D_0)$. In local coordinates $z_j$ at this crossing, uniformly on the fibers over the smaller ball,
\begin{equation}\label{eq:down}
 -\log|z|=t\,u(q)+o(t)\quad\text{on }F_{t,q},\qquad u(q)=\mathbf P_1 r_1(q).
\end{equation}
Since $\mathbf P_1$ is invertible and $(s,q)\mapsto s r_1(q)$ is a local diffeomorphism, the vectors $s\,u(q)$, $s>0$, fill an open subset of a maximal cone of $\cS_G$. In particular, the entries of $u(q)$ are linearly independent over $\Q$ for a dense set of $q$. For each such $q$ and every $0\neq p\in\C[M]$ we have
\begin{equation}\label{eq:generic}
 -\lim_{t\to\infty}\frac1t\log\max_{F_{t,q}}|p|=\nu_{u(q)}(p).
\end{equation}
Indeed, after multiplication by a monomial $z^{m'}$ clearing the poles, the Taylor expansion of $pz^{m'}$ at the crossing has a unique term of least weight $\langle u(q),\alpha\rangle$. Truncate the series at a degree $l$ such that $l\min_ju_j(q)$ exceeds this least weight, and bound the remainder by $O(\|z\|^{l+1})$ using convergence. By \eqref{eq:down} the term of least weight then dominates uniformly on the fiber, which gives \eqref{eq:generic}. Since $\C[M]$ generates the function field and the maxima are $\Gamma$-invariant, $\Gamma$ fixes the valuations $\nu_{u(q)}$ on a dense set of rays in this open subset. By continuity, $\Gamma$ fixes the whole open subset.

The action of $\Gamma$ on $\cS_G$ is homogeneous and piecewise linear. To see this, use the values $\nu(D_i)$ on the boundary components as coordinates. Take $m_i>0$ with $m_iD_i$ Cartier, and choose bases $(g_j)$ and $(g'_k)$ of the spaces of sections of very ample divisors $A'$ and $A'+m_iD_i$, respectively. For the canonical section $s_i$ of $m_iD_i$ we have
\begin{equation}\label{eq:component}
 m_i\,\nu(D_i)=\min_j\nu(g_js_i/g'_1)-\min_k\nu(g'_k/g'_1),
\end{equation}
since in local frames at the center of $\nu$ each basis has minimum value zero. The value at a point of a cone of any rational function is piecewise linear, because in the expansions of its numerator and denominator only finitely many coordinatewise minimal exponents enter. Applying this to the $\Gamma$-translates of the functions in \eqref{eq:component} proves the assertion.

Subdivide the cones $\Gamma$-equivariantly so that the action becomes simplicial. Take a common polyhedral refinement of the translates of a subdivision into cones of linearity, followed by a subdivision by interior rays chosen equivariantly on all faces in decreasing order of dimension. For each orbit of faces such a ray is obtained by averaging an interior vector over the stabilizer. By linearity, every maximal cone whose interior meets the above open set is fixed pointwise. Across each face of codimension one the other incident cone must then be preserved, and its remaining ray is fixed pointwise because $\Gamma$ is finite. Continuing across faces, we see that $\Gamma$ fixes the whole cone.

Suppose first that $G=\SL_n(\C)$. By \cite[Lemma~C.1]{Red}, restriction of valuations identifies $\cS_G$ with the quotient of $\cS(\C(\widehat M),\Omega)$ by $W$ as homogeneous piecewise linear spaces. In \Cref{prop:ordered} each simple transposition acts orthogonally with fixed subspace of real codimension two. By Lange's theorem \cite[Sections~1 and~3.1]{Lan16}, the quotient is piecewise linearly homeomorphic to $\R^N$. The link of its origin is therefore a piecewise linear sphere. To compare links, one matches the vertices of corresponding simplicial subdivisions and extends linearly over each simplex, as in \Cref{rem:subdivision}. Thus $\Delta(D_0)$ is piecewise linearly homeomorphic to $S^{N-1}$.

For $G=\GL_n(\C)$, denote by $M_0$ the special linear character variety of degree $d$. The determinant cover
$$
 M_0\times J\longrightarrow M,\qquad(\rho,\psi)\longmapsto\rho\otimes\psi,
$$
of \Cref{prop:moduli} has group $\Gamma$, acting by $(\rho,\psi)\mapsto(\rho\otimes\gamma,\psi\gamma^{-1})$. Along $C_e$ the ordered eigenvalues of $\rho\otimes\psi$ are $\psi(C_e)\lambda_{e,j}$. These are unchanged under $\Gamma$, so the ordered cover descends to the corresponding open subset of the general linear character variety. The trace pairing splits orthogonally into the traceless pairing and $n$ times the ordinary product on the scalar part. Thus the pulled-back volume form is a constant multiple of the product of the special linear volume form with the logarithmic volume form on $J$. The product of the special linear dlt model with the toric pair of $(\mathbb P^1)^{2g}$ gives the cone $\cS_{\SL_n}\times\R^{2g}$: in character coordinates $\mathbf Y$ on $J$, the valuation associated to $(\nu,w)$ sends $\sum_{m'}p_{m'}\mathbf Y^{m'}$ to $\min_{m'}\{\nu(p_{m'})+\langle m',w\rangle\}$. The action of $\Gamma$ on the first factor is trivial by the preceding argument, and translations of $J$ fix the second factor. Applying \cite[Lemma~C.1]{Red} to the determinant cover, we obtain $\cS_{\GL_n}\cong\cS_{\SL_n}\times\R^{2g}$, and the assertion follows as in the special linear case.

Finally, let $(Y,D)$ be a projective dlt compactification with $K_Y+D\equiv0$. By log canonicity of $(Y_0,D_0)$ and \eqref{eq:order}, the divisor $\Div_Y(\Omega)+D$ is effective. Since it is numerically trivial, intersecting with a power of an ample class gives $\Div_Y(\Omega)=-D$. Thus $(Y,D)$ and $(Y_0,D_0)$ are crepant birational, and their dual complexes are piecewise linearly homeomorphic by \cite[Proposition~11]{dFKX17}.
\end{proof}

\begin{proof}[Proof of \Cref{thm:main}]
Applying \Cref{thm:degree} with $e=1$ as in the proof of \Cref{thm:pl}, we obtain a map $\beta:\Delta(D_0)\to S(\cA_G)$ of degree $\pm1$. As $\Delta(D_0)$ is a sphere, $\beta$ is a homotopy equivalence. By \Cref{thm:degree} and the homotopy of the two radial maps in \Cref{sec:polar}, near infinity we have
$$
 \beta\circ\ev_0\simeq q,\qquad
 \beta\circ\ev_0\circ\Psi\simeq q\circ\Psi\simeq\chi .
$$
For any projective dlt compactification $(Y,D)$ of $M$, \Cref{cor:comparison} gives a homotopy equivalence $\lambda:\Delta(D_0)\to\Delta(D)$ with $\lambda\circ\ev_0\simeq\ev$ near infinity. Write $\beta^{-1}$ and $\lambda^{-1}$ for homotopy inverses and let $\Phi=\lambda\circ\beta^{-1}$. Then
$$
 \ev\circ\Psi\simeq\lambda\circ\ev_0\circ\Psi\simeq\lambda\circ\beta^{-1}\circ\beta\circ\ev_0\circ\Psi\simeq\Phi\circ\chi .
$$
If $\Phi'$ is another homotopy equivalence with $\ev\circ\Psi\simeq\Phi'\circ\chi$, then $\lambda^{-1}\circ\Phi'\circ q\simeq\ev_0$ near infinity. Uniqueness in \Cref{thm:degree} gives $\lambda^{-1}\circ\Phi'\simeq\beta^{-1}$, hence $\Phi'\simeq\Phi$.

It remains to choose the neighborhoods in \eqref{eq:square}. Let $A_R=\Psi(\{\|h\|>R\})$ and $B_\epsilon=\{0<\delta<\epsilon\}$, where $\delta$ is a continuous nonnegative semialgebraic function on $Y$ with zero set $D$. By Hardt's triviality theorem \cite{Har80}, applied to $\|h\|$ on the Dolbeault side and to $\delta$, the inclusions within either family are homotopy equivalences for $R$ sufficiently large and $\epsilon$ sufficiently small. By properness we can arrange
$$
 A_{R'}\subseteq B_{\epsilon'}\subseteq A_R\subseteq B_\epsilon
$$
within the domain of the homotopies. As in Step~3 of the proof of \Cref{thm:criterion}, all three inclusions are then homotopy equivalences. Taking $U_\Dol=\{\|h\|>R\}$ and $U_\B=B_\epsilon$ gives \eqref{eq:square}.
\end{proof}

\section{The comparison map and trace coordinates}\label{sec:application}

We now describe the comparison map on $\cU$ in terms of the maximum moduli of regular functions on the Hitchin fibers. We work throughout with the model $(Y_0,D_0)$ of the proof of \Cref{thm:pl}, on which every nonempty intersection of boundary components is irreducible. We identify the rays of $\cS_G$ with $\Delta(D_0)$ by dividing the weights on each cone by their sum.

\subsection{The maximum modulus on a Hitchin fiber}\label{sec:maxmodulus}

Fix $q_0\in\cU$ and choose an admissible ball containing $q_0$ with traces $f=(f_1,\ldots,f_N)$. By \Cref{prop:sector}, $f$ maps a component $V$ of $f^{-1}(\cT)$ biholomorphically onto a sector $\cT$ about the ray of $L(q_0)$. Let $\iota=(f|_V)^{-1}$. We may restrict $\iota$ to a smaller sector about this ray so that its image lies over any prescribed neighborhood of $q_0$. As in the proof of \Cref{prop:sector}, the new inverse branch agrees with the original one since their images meet along $F_{t,q_0}$ for large $t$. Choose an open ball $B$ about $q_0$ with closure in the admissible ball such that $F_{t,q}\subset V$ for all $q\in\overline B$ and all large $t$.

For $0\neq p\in\C[M]$ we expand
$$
 p\circ\iota(y)=\sum_{m\in\Z^N}c_m(p)\,y^m .
$$
This Laurent expansion converges normally on the whole sector by the Cauchy formula on products of circles, since the logarithmic image of $\cT$ is convex. We first estimate the coefficients on a smaller ball about $q_0$, with $\delta$ independent of $p$.

\begin{lem}\label[lem]{lem:laurent}
After shrinking $B$ about $q_0$, there exist $\delta>0$ and, for each $0\neq p\in\C[M]$, a constant $C_p>0$ such that
\begin{equation}\label{eq:coeff}
 |c_m(p)|\,e^{t\langle m,L(q)\rangle}\leq C_p\exp\bigl(C_pt-\delta t\|m\|_1\bigr)
\end{equation}
for all $m\in\Z^N$, $q\in\overline B$ and all sufficiently large $t$.
\end{lem}

\begin{proof}
We first show that $p\circ\iota$ has polynomial growth on a smaller sector about the ray of $L(q_0)$. Choose two full-dimensional closed rational polyhedral cones $\mathcal C_1,\mathcal C_2$ about this ray, such that $\mathcal C_1\setminus\{0\}$ lies in the interior of $\mathcal C_2$ and all nonzero rays of $\mathcal C_2$ lie in the open cone defining the sector. Let $\mathrm{ht}(y)=\prod_i|y_i|$ and take $R_1>R_2$ sufficiently large. The sets
$$
 \mathcal K=\{y:\log|y|\in\mathcal C_1,\ \mathrm{ht}(y)\geq R_1\},\qquad \cT'=\{y:\log|y|\in\mathrm{Int}(\mathcal C_2),\ \mathrm{ht}(y)>R_2\}
$$
are semialgebraic, since the defining inequalities become monomial inequalities in the $|y_i|^2$. Moreover, $\iota(\cT')$ is a connected component of the semialgebraic set $f^{-1}(\cT')$, hence semialgebraic \cite[Theorem~2.4.5]{BCR98}. Thus $\iota|_{\cT'}$ is semialgebraic. Since $\mathcal K$ is closed in $\C^N$ and $|y_i|\geq1$ there, the continuous semialgebraic function $p\circ\iota$ satisfies $|p\circ\iota(y)|\leq C_p\,\mathrm{ht}(y)^{C_p}$ on $\mathcal K$ \cite[Proposition~2.6.2]{BCR98}.

Shrinking $B$ about $q_0$, we have $tL(q)+[-\delta t,\delta t]^N\subseteq\log|\mathcal K|$ for some $\delta>0$, all $q\in\overline B$ and all large $t$. Apply the Cauchy estimate on the torus $\{|y_i|=\exp(tL_i(q)+\delta t\,\mathrm{sign}(m_i))\}\subseteq\mathcal K$ and increase $C_p$ if necessary.
\end{proof}

For this smaller ball let $\mathcal C=\{sL(q):s>0,\ q\in B\}$. The coordinates $(s,q)$ on $\mathcal C$ are unique by admissibility. The integral structure on each cone of $\cS_G$ is given by integral weights in local equations of the boundary components.

\begin{prop}\label[prop]{prop:cone}
For $v=sL(q)\in\mathcal C$ and $0\neq p\in\C[M]$ the limit
$$
 \nu_v(p)=-s\lim_{t\to\infty}\frac1t\log\max_{F_{t,q}}|p|
$$
exists, and
\begin{equation}\label{eq:initial}
 \nu_v(p)=-\max\{\langle m,v\rangle:\ c_m(p)\neq0\}.
\end{equation}
Locally uniformly in $q$ we have $\log\max_{F_{t,q}}|p|=-t\nu_{L(q)}(p)+O_p(1)$. The function $\nu_v$ extends to a valuation of $\C(M)$ in $\cS_G$, and $v\mapsto\nu_v$ identifies $\mathcal C$ with an open subcone of $\cS_G$ by an integral piecewise linear homeomorphism whose inverse is $\nu\mapsto(-\nu(f_i))_{i=1}^N$.
\end{prop}

\begin{proof}
Letting $t\to\infty$ in \eqref{eq:coeff} gives $\langle m,L(q)\rangle\leq C_p-\delta\|m\|_1$ whenever $c_m(p)\neq0$. Since $M$ is irreducible and $\iota(\cT)$ is open, some $c_{m_0}(p)$ is nonzero. The weight $\langle m_0,L(q)\rangle$ has a uniform lower bound on $\overline B$. Consequently the maximum
$$
 b_q(p)=\max\{\langle m,L(q)\rangle:\ c_m(p)\neq0\}
$$
is attained among a fixed finite set $E$ of exponents with $c_m(p)\ne0$. Write $\theta_t=\arg f:F_{t,q}\to(S^1)^N$ and
$$
 P_{t,q}(y)=\sum_{m\in E}c_m(p)e^{t(\langle m,L(q)\rangle-b_q(p))}y^m .
$$
Enlarging $E$ if necessary, we have, uniformly in $q$ and $z\in F_{t,q}$,
$$
 e^{-tb_q(p)}p(z)=P_{t,q}(\theta_t(z))+O(e^{-ct}).
$$
Indeed, for $\|\log|y|-tL(q)\|_\infty\leq1$ the absolute value of the rescaled $m$-th term is at most
$$
 C_p\exp\bigl(t(C_p-b_q(p))-(\delta t-1)\|m\|_1\bigr)
$$
by \eqref{eq:coeff}. The sum over $\|m\|_1$ sufficiently large is exponentially small, and for the remaining terms we apply \eqref{eq:tr}.

Since $\theta_t$ is surjective by \Cref{prop:tracebasis}, we may take the maximum over the whole torus. A Fourier coefficient of $P_{t,q}$ at an exponent of highest weight gives the lower bound in
$$
 0<\min_{m\in E}|c_m(p)|\leq\max_{(S^1)^N}|P_{t,q}|\leq\sum_{m\in E}|c_m(p)|.
$$
This proves \eqref{eq:initial} and the uniform estimate, even when the set of highest weights changes. For fixed $q$ there is a positive gap to all smaller weights in $E$, if any. Thus for some $c_q>0$ we have on $F_{t,q}$
\begin{equation}\label{eq:leading}
 e^{-tb_q(p)}p(z)=I_q(p)(\theta_t(z))+O(e^{-c_qt}),\qquad
 I_q(p)(y)=\sum_{\langle m,L(q)\rangle=b_q(p)}c_m(p)y^m .
\end{equation}

Only finitely many terms occur above any given weight in either of two Laurent expansions. Hence each coefficient of their product is a finite sum, and its initial form is the product of the two initial forms, which is nonzero. This gives multiplicativity. The valuation inequality follows by addition. Thus $\nu_v$ extends to $\C(M)$, with $\nu_v(f_i)=-v_i$.

By \eqref{eq:initial} and the finiteness just proved, $\nu_v(p)$ is continuous and piecewise linear in $v$, also for any $p\in\C(M)^\times$ by taking quotients. In any nonempty open subball of $B$ we can repeat the construction of \eqref{eq:down} on $Y_0$. On a further subball, \eqref{eq:generic} identifies $\nu_{L(q)}$ with the monomial valuation of weights $u(q)$, first for rationally independent weights and then throughout this subball by continuity. As $\cS_G$ is a closed cone, it contains every $\nu_v$.

The inverse formula gives injectivity. Openness follows from invariance of domain \cite[Theorem~2B.3]{Hat02}, since $\cS_G$ minus its vertex is a manifold of dimension $N$ by \Cref{thm:pl}. By \eqref{eq:component} the weights of $\nu_v$ on the components of $D_0$ are piecewise linear on the restriction to $\mathcal C$ of a finite rational subdivision. Their supports determine the cones since the intersections are irreducible.

On each full-dimensional piece choose a smaller open cone on which \eqref{eq:down} holds. For $v=sL(q)$ in this cone, the weights of $\nu_v$ at the crossing on $Y_0$ are
$$
 s\,u(q)=\mathbf P_1\mathbf B^{-1}v
$$
with $\mathbf B$ as in the proof of \Cref{thm:criterion}. The arguments of the boundary coordinates at either crossing induce integral bases of $H^1(F_{t,q},\Z)$ by Step~3 of that proof, applied on both models after shrinking the ball. The arguments of the traces do so by \Cref{prop:tracebasis}. Since the units in the monomial expressions admit logarithms on a polydisk, the two changes of basis are given by $\mathbf P_1$ and $-\mathbf B$. Thus both matrices belong to $\GL_N(\Z)$. The same matrix gives the weights on the whole piece by linearity, and the formulas agree on its faces by continuity.
\end{proof}

\subsection{The open embedding and its extensions}\label{sec:proofopen}

\begin{proof}[Proof of \Cref{thm:open}]
For $q\in\cU$ the valuation $v_q$ is $\nu_{L(q)}$ in the notation of \Cref{prop:cone}. On overlapping balls the valuations agree, since they are given by maxima over the same fibers. Passing to rays in \Cref{prop:cone}, we see that $j$ is a local homeomorphism. To prove injectivity, suppose that two disjoint open balls $B_1,B_2\subset\cU$ have intersecting images. After shrinking, we may assume that each lies in an admissible ball and that $j(B_1)\subseteq j(B_2)$.

In any nonempty open subball of $B_1$ or $B_2$ the construction of \eqref{eq:down} gives a smaller ball of directions and a full crossing on our fixed model $Y_0$. By \eqref{eq:generic} and continuity as in \Cref{prop:cone}, on this smaller ball we have
\begin{equation}\label{eq:raymap}
 j(q)=u(q)\Big/\sum_i u_i(q).
\end{equation}
Choose the functions $w,R$ in the proof of \Cref{thm:criterion} simultaneously at all full crossings of $Y_0$. Inside a ball in $B_1$ where \eqref{eq:raymap} holds, choose concentric balls $B'_3\Subset B_3$ with $\overline{B_3}$ still in this ball and $j$ injective on a neighborhood of $\overline{B_3}$. The reverse inclusion in Step~2 of the proof of \Cref{thm:criterion}, applied to \eqref{eq:down} as in the proof of \Cref{thm:degree}, gives
$$
 \{R>c,\ w\in j(B'_3)\}\subseteq q^{-1}(B_3)
$$
for $c$ sufficiently large. The open set $B_2\cap j^{-1}(j(B'_3))$ is nonempty. Choose a ball in this set on which \eqref{eq:down} and \eqref{eq:raymap} hold and take $q_2$ in this ball. On $F_{t,q_2}$ we have $R\to\infty$ and $w\to j(q_2)\in j(B'_3)$. Hence $q_2\in B_3\subset B_1$, a contradiction.

Finally, for $n=2$ the spectral equation is $(\lambda+a_1/2)^2=a_1^2/4-a_2$, and the spectral curve is smooth precisely when the right-hand side has only simple zeros. Thus every direction with smooth spectral curve is cyclic and lies in $\cU$.
\end{proof}

\begin{proof}[Proof of \Cref{cor:extension}]
Write $S=S(\cA_G)$ and $K_0=\Delta(D_0)$. First let $B$ be a single ball. By \Cref{thm:pl,thm:open}, $K_0$ is a sphere and $j$ is an open embedding on a neighborhood of $B$. Thus $j$ takes a bicollar of $\partial B$ to a bicollar of $j(\partial B)$, and by the generalized Schoenflies theorem \cite[Theorem~5]{Bro60}, $K_0\setminus j(\mathrm{Int}\,B)$ is a closed ball. Identify the two complementary closed balls with standard balls and extend the boundary homeomorphism radially.

The cyclic directions form a connected set by \Cref{sec:directed}. Since each admissible ball meets this set, $\cU$ is connected. For a finite union $B$ as in the statement, choose a closed round ball $B_0\subset\cU$ with nonempty interior and a homeomorphism $\Phi_0$ extending $j|_{B_0}$. There is a homeomorphism $\Xi$ of $S$ with compact support in $\cU$ taking $B$ into $\mathrm{Int}\,B_0$. Indeed, since $\dim S\geq2$, we can move the centers one at a time into $\mathrm{Int}\,B_0$ along paths in $\cU$ avoiding the other centers. For this we use homeomorphisms supported in small coordinate balls along the paths. The resulting homeomorphism takes a neighborhood of each center into $\mathrm{Int}\,B_0$. Precompose it with radial homeomorphisms supported in pairwise disjoint slightly larger balls in $\cU$ which shrink each original ball into this neighborhood. Extending $j\circ\Xi\circ j^{-1}$ by the identity outside $j(\cU)$ gives a homeomorphism $\widehat\Xi$ of $K_0$. Then $\widehat\Xi^{-1}\circ\Phi_0\circ\Xi$ extends $j|_B$.

To compare the maps, choose a ball $B_3$ in the interior of $B$ as in \eqref{eq:raymap} and a degree-one collapse $c_*:S\to S$ supported on a smaller concentric ball with closure in $B_3$. By the construction in the proofs of \Cref{thm:criterion,thm:degree}, the map $\beta:K_0\to S$ equal to $c_*\circ j^{-1}$ on $j(B_3)$ and to the base point elsewhere satisfies $\beta\circ\ev_0\circ\Psi\simeq\chi$. For any homeomorphism $\Phi$ extending $j|_B$ we have $\Phi^{-1}(j(B_3))=B_3$. Hence $\beta\circ\Phi=c_*\simeq\id$. Since $\Phi$ is a homeomorphism, it is a homotopy inverse of $\beta$. It follows that
$$
 \ev_0\circ\Psi\simeq\Phi\circ\beta\circ\ev_0\circ\Psi\simeq\Phi\circ\chi .
$$
When $B$ is a single ball, any two such extensions $\Phi_1,\Phi_2$ are isotopic relative to $B$, since $\Phi_1^{-1}\circ\Phi_2$ restricts to a homeomorphism of the complementary ball fixing its boundary. In the unit ball conjugate this homeomorphism by dilation of ratio $s$, extend it by the identity outside the ball of radius $s$ and let $s$ decrease from one to zero.
\end{proof}

\smallskip
\noindent\emph{Change of trace coordinates.}
On the intersection of two admissible balls with trace coordinates $f$ and $f'$, the change of basis of $\Lambda_{\pi_q}$ is given by a locally constant matrix $\mathbf A\in\GL_N(\Z)$. Thus $L'=\mathbf AL$, since in the special linear case the periods of $\lambda_q$ vanish on transfers. We use the following estimate in \Cref{sec:deformation}.

\begin{lem}\label[lem]{lem:change}
On a smaller sector about the ray of $L(q)$ for any common direction $q$, writing $\ell(y)=\|\log|y|\|$, we have
\begin{equation}\label{eq:change}
 f'_j\circ\iota(y)=c_j\prod_iy_i^{\mathbf A_{ji}}\bigl(1+O(e^{-\epsilon\ell(y)})\bigr),\qquad |c_j|=1 .
\end{equation}
\end{lem}

\begin{proof}
Let $V'$ be the chart for $f'$ at $q$. By \Cref{prop:sector}, $V'$ contains every $F_{t,a}$ for $a$ near $q$ and $t$ sufficiently large. Applying the same proposition to $f$, we may therefore restrict $\iota$ to a smaller sector with image in $V'$. Let $g$ be the quotient of $f'_j\circ\iota$ by the monomial $y^{\mathbf A_j}$, where $\mathbf A_j$ is the $j$-th row of $\mathbf A$. By \eqref{eq:tr} and $L'=\mathbf AL$ we have $|g|=1+O(e^{-ct})$ on this sector, with $t$ comparable to $\ell(y)$. On a smaller sector, the box $\log|y|+[-\delta\ell(y),\delta\ell(y)]^N$ lies in the logarithmic image of the original sector for some $\delta>0$. Since $g$ is bounded, the Cauchy estimate used in \Cref{lem:laurent} bounds the $m$-th term of its Laurent expansion by $C\exp(-\delta\ell(y)\|m\|_1)$. Summing over $m\neq0$ proves \eqref{eq:change}, and the estimate for $|g|$ gives $|c_j|=1$.
\end{proof}

\subsection{Equations on the Hitchin fibers}\label{sec:equations}

Fix $q\in\cU$ and a system of traces about $q$ as in \Cref{sec:maxmodulus}. Write $\mathbb T=(S^1)^N$, and let $I_q(p)$ be the initial form in the proof of \Cref{prop:cone}.

\begin{prop}\label[prop]{prop:intersection}
For $0\neq p_j\in\C[M]$, $1\leq j\leq r$, let $I=(I_q(p_j))_{j=1}^r$. The compact sets
$$
 \Bigl\{\bigl(e^{tv_q(p_j)}p_j(z)\bigr)_{j=1}^r:\ z\in F_{t,q}\Bigr\}\subset\C^r
$$
converge to $I(\mathbb T)$ in the Hausdorff distance, with error $O(e^{-ct})$ for some $c>0$. If $I|_{\mathbb T}$ has a zero at which its real differential is surjective, then these sets contain a fixed neighborhood of $0\in\C^r$ for all large $t$.
\end{prop}

\begin{proof}
Denote the displayed tuple by $P_t(z)$. By \eqref{eq:leading}, $P_t(z)=I(\theta_t(z))+O(e^{-ct})$ uniformly on the fiber, and $\theta_t$ is onto by \Cref{prop:tracebasis}. This proves the Hausdorff estimate.

Let $\theta_*$ be a zero as in the statement. Complete $I$ by real local coordinates $b$ with $b(\theta_*)=0$, so that $(I,b)$ is a diffeomorphism on a neighborhood of a small closed ball $B$ centered at $\theta_*$. On $\theta_t^{-1}(\mathrm{Int}\,B)$ the map $(I,b)\circ\theta_t$ has degree $\pm1$ at zero, by excision and since $\theta_t$ has degree $\pm1$ on the whole torus. The image of the boundary stays at a fixed positive distance from zero. Thus for large $t$ the straight-line homotopy to $(P_t,b\circ\theta_t)$ preserves this degree throughout a fixed smaller neighborhood of zero, and projecting to the first factor gives the assertion.
\end{proof}

In particular, if the initial forms have no common zero on $\mathbb T$, the fibers $F_{t,q}$ avoid the common zero locus for all large $t$, and a transverse common zero gives an intersection with every sufficiently distant fiber.

\begin{example}
Suppose that $m_1,m_2,m_3\in\Z_{\geq0}^N$ have the same weight for $L(q)$ and that $m_2-m_1$ and $m_3-m_1$ are linearly independent. Then the equation
$$
 f^{m_1}+f^{m_2}+f^{m_3}=0
$$
has a solution on $F_{t,q}$ for every sufficiently large $t$. The initial form of the left-hand side is $y^{m_1}(1+y^{m_2-m_1}+y^{m_3-m_1})$. The two difference characters give a submersion of $\mathbb T$ onto $(S^1)^2$, so we may take their values to be the two primitive cube roots of unity. At such a point the two angular derivatives of the sum in parentheses are linearly independent over $\R$. Such examples occur in every chart: the open cone of vectors $sL(q)$ contains a rational vector. Take two linearly independent integral vectors orthogonal to it and add the same sufficiently large nonnegative integral vector to them and to zero.
\end{example}

\subsection{The Goldman form in trace coordinates}\label{sec:goldman}

Fix trace coordinates $f:V\to\cT$ over a ball about $q$ as in \Cref{sec:maxmodulus}. Write $\ell(y)=\|\log|y|\|$ and $\iota=(f|_V)^{-1}$. Let $\delta_G=0$ for $\GL_n(\C)$ and $\delta_G=1$ for $\SL_n(\C)$. With the intersection products on $\Sigma_q$ and $X$, respectively, write
$$
 P_{ij}=\gamma_{i,q}\cdot\gamma_{j,q}-\frac{\delta_G}{n}\,\alpha_i\cdot\alpha_j .
$$
The matrix $P$ is constant on the ball by parallel transport. We use the sign conventions $\iota_{X_f}\omega=df$ and $\{f,g\}=\omega(X_f,X_g)$, with the cup product taken in the order of the arguments of $\omega$.

\begin{prop}\label[prop]{prop:goldmantrace}
On a smaller sector about the same ray we have
$$
 \frac{\{f_i,f_j\}}{f_if_j}\circ\iota(y)=P_{ij}+O(e^{-\epsilon\ell(y)}).
$$
The matrix $P$ is invertible, and $\mathbf C=-P^{-1}$ is integral with $|\mathrm{Pf}(\mathbf C)|=n^{g\delta_G}$.
\end{prop}

\begin{proof}
Take the curves in general position as in \Cref{sec:directed}. For $i\neq j$ and a crossing $p\in\alpha_i\cap\alpha_j$, counted with its parametrizations, let $\epsilon_p$ be the sign of the ordered pair of tangent vectors. By Goldman's product formula \cite[Theorem~3.5 and Proposition~3.7]{Gol86},
$$
 \frac{\{f_i,f_j\}}{f_if_j}=\sum_{p\in\alpha_i\cap\alpha_j}\epsilon_p\left(\frac{\tr\bigl(\rho(\alpha_i^p)\rho(\alpha_j^p)\bigr)}{f_if_j}-\frac{\delta_G}n\right).
$$
Here the adjoint local system extends over $x$, and the tangent cocycles for the fixed central monodromy vanish on the meridian, so the pairing is the cup product on $X$. Differentiating the trace pairs such a cocycle with the cycle $\alpha_i$ carrying the parallel coefficient $\rho(\alpha_i^p)-\delta_Gf_i\,\id/n$. The intersection pairing of the two cycles gives the displayed formula.

By \eqref{eq:projector}, $\rho(\alpha_i^p)/f_i=P_{i,p}+O(e^{-ct})$ in the harmonic metric, uniformly on the fiber, since the gap \eqref{eq:gap} persists after cyclically changing the initial point. The projections $P_{i,p}$ and $P_{j,p}$ are uniformly bounded and refer to the same eigenspace decomposition of the Higgs field at $p$. Hence $\tr(P_{i,p}P_{j,p})$ is one if the lifts $\gamma_{i,q}$ and $\gamma_{j,q}$ meet over $p$ and zero otherwise. The covering preserves local orientations, so the signed sum of these traces is $\gamma_{i,q}\cdot\gamma_{j,q}$. This proves the bracket formula on the fibers, and hence on a smaller sector by the choice of the inverse branch in \Cref{prop:sector}, where $t$ is comparable to $\ell(y)$.

Fix $q$ and omit it from the notation. Let $H_\Sigma=H_1(\Sigma,\Z)$, $A_\Sigma=\delta_G\,\pi^!H_1(X,\Z)$ and $K_\Sigma=A_\Sigma^\perp$. The transfer is adjoint to $\pi_*$ for the intersection pairings, and $\pi_*\pi^!=n\,\id$. Thus the orthogonal projections $r_i=\gamma_i-\delta_G\pi^!\pi_*\gamma_i/n$ form a basis of $K_\Sigma\otimes\Q$ with intersection matrix $P$. In particular, $P$ is invertible. Here $H_\Sigma/A_\Sigma=\Lambda_\pi$ is torsion free by \Cref{sec:directed}, so by unimodularity $K_\Sigma$ identifies with $\mathrm{Hom}(\Lambda_\pi,\Z)$. For the basis $k_i$ of $K_\Sigma$ with $k_i\cdot\gamma_j=\delta_{ij}$ we have $k_i=\sum_a(P^{-1})_{ia}r_a$, whence $k_i\cdot k_j=-(P^{-1})_{ij}$. This gives integrality of $\mathbf C$. Since $A_\Sigma$ and $K_\Sigma$ are primitive in $H_\Sigma$ and orthogonal to each other, restriction of the intersection pairing gives
$$
 K_\Sigma^\vee/K_\Sigma\cong H_\Sigma/(A_\Sigma+K_\Sigma)\cong A_\Sigma^\vee/A_\Sigma .
$$
The pairing on $\pi^!H_1(X,\Z)$ is $n$ times the intersection pairing on $X$. Thus the last group is trivial in the general linear case and is $(\Z/n\Z)^{2g}$ in the special linear case, so $|\det\mathbf C|=n^{2g\delta_G}$, which proves the assertion on the Pfaffian.
\end{proof}

In the logarithmic frame $d\log y_1,\ldots,d\log y_N$, the matrix of $\iota^*\omega$ is the negative inverse of the matrix of normalized brackets, by our sign conventions. It therefore equals $\mathbf C+O(e^{-\epsilon\ell(y)})$.

\begin{cor}\label[cor]{cor:period}
Let $F$ be a Hitchin fiber with smooth spectral curve. Then $\Psi(F)$ lies in the irreducible locus of $M$, and
$$
 \bigl|\langle[\Omega],\Psi_*[F]\rangle\bigr|=(2\pi)^Nn^{g\delta_G},\qquad \Omega=\omega^b/b!.
$$
\end{cor}

\begin{proof}
A smooth spectral curve is connected by the formula for $\pi_*\mathcal O_\Sigma$ in the proof of \Cref{prop:moduli}. The corresponding Higgs bundles are stable, so their images lie in the irreducible locus. The smooth spectral locus of the Hitchin base is connected, and parallel transport along a path in it gives homologous fibers. Thus it suffices to take $F=h^{-1}(t\cdot q_*)$ as in \Cref{thm:app} with $t$ sufficiently large. We choose $V$ lying over the smooth spectral locus by \Cref{prop:sector}. The argument map on the sector is a homotopy equivalence, and its restriction to $f(\Psi(F))$ has degree $\pm1$ by \Cref{prop:tracebasis}. Thus $\Psi_*[F]$ is represented up to sign by the image under $\iota$ of the torus $T_s=\{\log|y|=sL(q_*)\}$ for all sufficiently large $s$. By \Cref{prop:goldmantrace},
$$
 \int_{T_s}\iota^*\Omega=(2\pi\mathrm i)^N\mathrm{Pf}(\mathbf C)+O(e^{-cs})
$$
for the standard orientation of the torus of arguments. The left-hand side does not depend on $s$, since the tori are homologous in the sector, and letting $s\to\infty$ gives the assertion.
\end{proof}

We conclude with the relation between the Goldman bracket and the valuation $v_q$. Choose trace coordinates at $q\in\cU$ and filter $A=\C[M][(f_1\cdots f_N)^{-1}]$ by $F^sA=\{p\in A:v_q(p)\geq s\}$ for $s\in\R$. Taking initial forms gives an isomorphism of graded Poisson algebras
$$
 \mathrm{gr}_{v_q}A\cong\C[y_1^{\pm1},\ldots,y_N^{\pm1}],\qquad
 \deg y_i=-L_i(q),\qquad \{y_i,y_j\}=P_{ij}y_i y_j .
$$
Indeed, the initial form of a fraction with monomial denominator is obtained by dividing the initial form of the numerator by this monomial. By \Cref{prop:cone} the resulting graded homomorphism is injective, and its image contains the $y_i^{\pm1}$. For $0\ne p\in\C[M]$ the estimate in the proof of \Cref{prop:cone} gives
$$
 y_i\partial_{y_i}(p\circ\iota)=O(e^{-tv_q(p)})\quad\text{on } f(F_{t,q}),
$$
since the operator $y_i\partial_{y_i}$ multiplies the term indexed by $m$ by $m_i$. The chain rule and \Cref{prop:goldmantrace} give $v_q(\{p,p'\})\geq v_q(p)+v_q(p')$ by taking maxima on the fibers. This extends to $A$ by the Leibniz rule. Finally, \Cref{prop:goldmantrace} gives $v_q(\{f_i,f_j\}/(f_if_j)-P_{ij})>0$, proving the bracket formula. The degree-zero part is the group algebra of the lattice of relations among the real periods. The rank of this lattice determines the dimensions in \Cref{thm:retraction}.

\section{Logarithmic limits of Hitchin fibers}\label{sec:limits}

We compare the logarithmic limits along a fixed ray with those obtained by varying the direction. We use the topology of pointwise convergence on $\C[M]$ and identify a valuation $\nu\in\cS_G$ with the seminorm $e^{-\nu}$, with $e^{-\nu(0)}=0$.

Let $\cL_G$ be the space of \emph{logarithmic limits} $\xi:\C[M]\to[0,\infty)$ of the form
\begin{equation}\label{eq:logpoint}
 \xi(p)=\lim_{\tau\to\infty}|p(z_\tau)|^{1/\tau},\qquad p\in\C[M],
\end{equation}
where $(\tau,z_\tau)$ is a net in $\R_{>0}\times M$ with $\tau\to\infty$ and $\xi(p)>1$ for some $p$. Each $\xi$ is multiplicative and trivial on $\C^\times$. Taking $\tau$-th roots in $|p+p'|\leq2\max\{|p|,|p'|\}$ gives the strong triangle inequality. We take cluster limits in $[0,\infty]^{\C[M]}$.

Fix $a=s\cdot q$ with $s>0$ and $q\in\cU$, and write $v_a=sv_q$. Let $\cL_a$ consist of the limits \eqref{eq:logpoint} for which one may choose the net so that
$$
 \tau^{-1}\cdot h(\Psi^{-1}(z_\tau))\longrightarrow a .
$$
Denote by $\cL_a^0$ the subspace obtained by requiring $z_\tau\in F_{\tau,a}=F_{\tau s,q}$ for every $\tau$. Let $r(q)$ be the rank of the kernel of the real period homomorphism
$$
 \Lambda_{\pi_q}\longrightarrow\R,\qquad\gamma\longmapsto\Re\int_\gamma\lambda_q .
$$

\begin{thm}\label[thm]{thm:retraction}
For $\xi\in\cL_a$, every net realizing $\xi$ in \eqref{eq:logpoint} satisfies $\tau^{-1}\cdot h(\Psi^{-1}(z_\tau))\to a$. The $\cL_a$ are pairwise disjoint and their union is open in $\cL_G$. In local trace coordinates, $\xi\mapsto a$ is tropicalization followed by the inverse of the real period map.

The space $\cL_a$ admits a strong deformation retraction onto $e^{-v_a}$, its unique point on the skeleton. The covering dimensions of $\cL_a^0$ and $\cL_a$ are given by
$$
 \dim\cL_a^0=\dim\cL_a=r(q).
$$
If $r(q)=0$, both spaces consist of a single point. If $r(q)>0$, then $\cL_a^0\subsetneq\cL_a$.
\end{thm}

\subsection{Trace coordinates and tropicalization}\label{sec:limitdimension}

Fix trace coordinates at $q$ as in \Cref{sec:maxmodulus} and let $w=sL(q)$. If $\tau^{-1}\cdot h(\Psi^{-1}(z_\tau))\to a$, then $t(z_\tau)/\tau\to s$ and $q(z_\tau)\to q$. Thus eventually $z_\tau\in V$ and $\tau^{-1}\log|f(z_\tau)|\to w$ by \eqref{eq:tr}. Conversely, suppose that $\tau^{-1}\log|y_\tau|\to w$ and let $z_\tau=\iota(y_\tau)$. By \Cref{prop:sector}, we may restrict $\iota$ to a smaller sector over a ball on whose closure $[L]$ is injective. Properness gives $t(z_\tau)\to\infty$, so $(t(z_\tau)/\tau)L(q(z_\tau))\to w$ by \eqref{eq:tr}. Hence $\tau^{-1}\cdot h(\Psi^{-1}(z_\tau))\to a$. In both cases $|p(z_\tau)|^{1/\tau}$ is bounded for each $p\in\C[M]$ by \eqref{eq:coeff}, and $|f_i(z_\tau)|^{1/\tau}\to e^{w_i}>1$. Thus every cluster limit belongs to $\cL_a$.

Both $\cL_a$ and $\cL_a^0$ are compact. Indeed, in $[0,\infty]^{\C[M]}$ take the closure of the set of evaluations $p\mapsto|p(z)|^{1/\tau}$ with $\tau>k$ and $\|\tau^{-1}\cdot h(\Psi^{-1}(z))-a\|<1/k$, and intersect over all positive integers $k$. By the preceding estimates this intersection is $\cL_a$. Replacing the inequality by the condition $\tau^{-1}\cdot h(\Psi^{-1}(z))=a$ gives $\cL_a^0$.

For $p\in\C[M]$ and $A>0$ there are $\epsilon>0$ and a Laurent polynomial $\tilde p$ such that, for all large $\tau$,
\begin{equation}\label{eq:approximation}
 |p(\iota(y))-\tilde p(y)|\leq e^{-A\tau}\qquad\text{if}\quad\|\tau^{-1}\log|y|-w\|_\infty<\epsilon .
\end{equation}
Indeed, take $t=\tau s$ in \eqref{eq:coeff} and $\epsilon<\delta s/2$. Summing the bound for $\|m\|_1$ sufficiently large gives \eqref{eq:approximation} with $\tilde p$ a truncation of the Laurent expansion of $p\circ\iota$. For $\xi\in\cL_a$ we have $\xi(f_i)=e^{w_i}$, so $\xi$ extends to the localization at the $f_i$. Taking $\tau$-th roots along a net realizing $\xi$ gives $|\xi(p)-\xi(\tilde p(f))|\leq e^{-A}$. Thus the values of $\xi$ on polynomials in the $f_i$ determine $\xi$ on $\C[M]$. The truncation can be chosen uniformly for weights $w^\prime=s^\prime L(q^\prime)$ in a fixed small neighborhood of $w$, since there $s^\prime$ is bounded above and away from zero.

Let $(\mathbb G_m^N)^{\mathrm{an}}$ be the space of multiplicative non-Archimedean seminorms on $\C[y_1^{\pm1},\ldots,y_N^{\pm1}]$ trivial on $\C^\times$, with the topology of pointwise convergence. Write $\mathrm{trop}(\xi)=(\log\xi(y_i))_i$ and $\mathbb T_w=\mathrm{trop}^{-1}(w)$. The continuous map
\begin{equation}\label{eq:torusfiber}
 \cL_a\longrightarrow\mathbb T_w,\qquad \xi\longmapsto\bigl(Q\mapsto\xi(Q(f))\bigr),
\end{equation}
is injective by \eqref{eq:approximation}. By Jonsson's openness theorem for the hybrid analytification of the torus \cite[Theorem~C]{Jon16}, every neighborhood in the hybrid space of a point of $\mathbb T_w$ meets the fibers over all sufficiently small positive parameters. Taking the parameter to be $1/\tau$, we obtain a net of seminorms $Q\mapsto|Q(y_\tau)|^{1/\tau}$ with $y_\tau\in(\C^\times)^N$ and $\tau\to\infty$ converging to the given point. In particular, $\tau^{-1}\log|y_\tau|\to w$, so $y_\tau$ eventually lies in the sector, and every cluster limit obtained from $\iota(y_\tau)$ maps to the given point. Thus \eqref{eq:torusfiber} is a continuous bijection, hence a homeomorphism by compactness.

We show that \eqref{eq:torusfiber} gives a chart on an open subset of $\cL_G$. Take a small open neighborhood $W$ of $w$ with compact closure in $\mathrm{Int}(\mathcal C_1)\cap\mathcal C$, in the notation of \Cref{sec:maxmodulus}. Write $L^{-1}(s'L(q'))=s'\cdot q'$ on $W$. It remains to distinguish the inverse branch $\iota$ from the others.

Embed $M$ in $\C^k$ by affine generators $p_1,\ldots,p_k$ and use the maximum norm. With $\mathcal K$ and $\cT'$ as in the proof of \Cref{lem:laurent}, let
$$
 E=f^{-1}(\mathcal K)\setminus\iota(\cT').
$$
Since $\iota(\cT')$ is open and semialgebraic in $M$, the set $E$ is closed and semialgebraic in $\C^k$. If $E$ is nonempty, the reciprocal of the distance from $\iota(y)$ to $E$ is a continuous semialgebraic function on $\mathcal K$, hence bounded by $C\,\mathrm{ht}(y)^C$ by \cite[Proposition~2.6.2]{BCR98}. For $\tau^{-1}\log|y|\in W$ and $\tau$ large we have $y\in\mathcal K$ and $\log\mathrm{ht}(y)\leq\tau\sup_{w^\prime\in W}\|w^\prime\|_1$. Thus, for a fixed $D>0$, any $z\ne\iota(y)$ with $f(z)=y$ satisfies
$$
 \|z-\iota(y)\|_\infty\geq e^{-D\tau}.
$$

Choose $A>D+2$ and Laurent polynomials $Q_j$ as in \eqref{eq:approximation} for $p_j$, uniformly over $W$. We claim that
$$
 \bigcup_{w'\in W}\cL_{L^{-1}(w')}=
 \left\{\xi\in\cL_G:\ \log\xi(f)\in W,\quad
 \xi(p_j-Q_j(f))<e^{1-A}\ \ (1\leq j\leq k)\right\}.
$$
The inclusion from left to right follows from \eqref{eq:approximation}. Conversely, for any net realizing a point on the right, write $y_\tau=f(z_\tau)$. Then $\tau^{-1}\log|y_\tau|\to w'=\log\xi(f)$ and
$$
 \|z_\tau-\iota(y_\tau)\|_\infty\leq e^{(1-A)\tau}+e^{-A\tau}<e^{-D\tau}
$$
eventually. Thus $z_\tau=\iota(y_\tau)$ and the rescaled Hitchin base points tend to $L^{-1}(w')$ by the first paragraph of this subsection. Indeed, writing $w'=s'L(q')$, the inverse branch at $q'$ agrees with $\iota$ on a smaller sector about $w'$, since both images contain $F_{t,q'}$ for $t$ large. This proves the claim and the uniqueness of the limit for every realizing net.

The conditions on the right are open, since the Laurent polynomials are evaluated by localization on the open set where all $\xi(f_i)>0$. Thus \eqref{eq:torusfiber} identifies the union on the left homeomorphically with $\mathrm{trop}^{-1}(W)$. Continuity of the inverse follows from \eqref{eq:approximation}, uniformly over $W$. In these coordinates the map $\xi\mapsto a$ is $L^{-1}\circ\mathrm{trop}$.

\begin{prop}\label[prop]{prop:greatest}
The seminorm $e^{-v_a}$ is the greatest element of $\cL_a$ for the pointwise order. It belongs to $\cL_a^0$ and is the only element of $\cL_a$ lying on $\cS_G$.
\end{prop}

\begin{proof}
For a nonzero polynomial $p=\sum_mc_mf^m$ and $\xi\in\cL_a$ we have
$$
 \xi(p)\leq\max_{c_m\neq0}e^{\langle m,w\rangle}=e^{-v_a(p)}
$$
by the ultrametric inequality and \Cref{prop:cone}. For any nonzero regular function, take a truncation containing the terms of highest weight. Letting $A\to\infty$ in \eqref{eq:approximation} gives the same inequality. Given finitely many nonzero regular functions $p_i$, choose $z_\tau\in F_{\tau,a}$ maximizing $|\prod_ip_i|$. By \Cref{prop:cone} and the multiplicativity of $v_a$,
$$
 \sum_i\log\frac{\max_{F_{\tau,a}}|p_i|}{|p_i(z_\tau)|}=O(1),
$$
and all summands are nonnegative and finite for large $\tau$. Thus the values $e^{-v_a(p_i)}$ are attained simultaneously by some element of $\cL_a^0$. By compactness $e^{-v_a}\in\cL_a^0$.

Now suppose that $\xi=e^{-\nu}$ with $\nu\in\cS_G$. For rational functions $p_1,\ldots,p_N$ write
$$
 \mathrm{Jac}(p_1,\ldots,p_N)=\frac{dp_1\wedge\cdots\wedge dp_N}{\Omega}.
$$
For nonzero $p_i$ we have $\nu(\mathrm{Jac}(p_1,\ldots,p_N))\geq\sum_i\nu(p_i)$. Indeed, at a full crossing $\Omega$ is a unit times $\bigwedge_jd\log z_j$, and the operators $z_j\partial_{z_j}$ do not decrease the value of a monomial valuation, first on power series and then on quotients. For valuations on faces the inequality follows by continuity, since every simplex of $\Delta(D_0)$ is a face of a simplex of dimension $N-1$.

Let $F_\Pi=\prod_if_i$ and $J=\mathrm{Jac}(f_1,\ldots,f_N)/F_\Pi$. The numerator is regular on $M$, by normality and $\Div_{Y_0}(\Omega)=-D_0$. Choose a net realizing $\xi$ whose rescaled Hitchin base points tend to $a$. In logarithmic coordinates $J$ is the reciprocal of the Pfaffian of the matrix of $\iota^*\omega$. Hence $J(z_\tau)\to\mathrm{Pf}(\mathbf C)^{-1}\neq0$ by \Cref{prop:goldmantrace}, and $\xi(J)=1$, that is, $\nu(J)=0$. Replacing $f_i$ by a polynomial $Q(f)$ gives
$$
 \mathrm{Jac}(f_1,\ldots,Q(f),\ldots,f_N)=J\,(F_\Pi/f_i)\,(y_i\partial_{y_i}Q)(f),
$$
with $Q(f)$ in the $i$-th place. It follows that $\nu((y_i\partial_{y_i}Q)(f))\geq\nu(Q(f))$. On the finite set of exponents of $Q$, polynomial interpolation in the commuting operators $y_i\partial_{y_i}$ projects onto each monomial. Thus each term of $Q(f)$ has value at least $\nu(Q(f))$, and equality holds for the minimum. Since $\nu(f_i)=-w_i$, this proves $\xi(Q(f))=e^{-v_a(Q(f))}$, and by \eqref{eq:approximation} the two seminorms agree.
\end{proof}

\begin{prop}\label[prop]{prop:periodcriterion}
The space $\cL_a^0$ contains a closed cube of dimension $r(q)$, and $\dim\cL_a\leq r(q)$. The inclusion $\cL_a^0\subseteq\cL_a$ is strict if and only if $r(q)>0$.
\end{prop}

\begin{proof}
Write $r=r(q)$. By \Cref{lem:directed} and the continuation of the basis to $q$, the kernel of the real period homomorphism is identified with the lattice of relations $\{m\in\Z^N:\langle m,w\rangle=0\}$, which therefore has rank $r$. It is saturated. Extending a basis to an integral basis of $\Z^N$ gives Laurent monomials
$$
 u_1,\ldots,u_r,\quad v_1,\ldots,v_{N-r}
$$
in the $f_i$ such that $\xi(u_i)=1$ and $\xi(v_j)=e^{b_j}$ for every $\xi\in\cL_a$, where $b_1,\ldots,b_{N-r}$ are linearly independent over $\Q$. If $r=0$, every nonzero Laurent polynomial has a unique term of highest weight, so $\mathbb T_w$ is a single point, and \eqref{eq:torusfiber} and \Cref{prop:greatest} give the assertion.

Suppose that $r>0$. By \eqref{eq:tr} there is $c>0$ such that on $F_{\tau,a}$
$$
 \log|u_i|=O(e^{-c\tau}),\qquad \log|v_j|=\tau b_j+O(e^{-c\tau}).
$$
We claim that for every $\varepsilon\in[0,c/2]^r$ there is a point $\xi_\varepsilon\in\cL_a^0$ with
\begin{equation}\label{eq:periodcube}
 \xi_\varepsilon\Bigl(\sum_{\alpha,\beta}c_{\alpha\beta}(u-1)^\alpha v^\beta\Bigr)=\max_{c_{\alpha\beta}\neq0}\exp\bigl(\langle\beta,b\rangle-\langle\alpha,\varepsilon\rangle\bigr),
\end{equation}
where $\alpha\in\Z_{\geq0}^r$ and $\beta\in\Z^{N-r}$. This determines the seminorm, since we can clear negative powers of the $u_i$. 

Since the change of monomials is unimodular, \Cref{prop:tracebasis} gives a point of $F_{\tau,a}$ with $\arg u_i=\exp(\mathrm i\theta_i e^{-\tau\varepsilon_i})$ and $\arg v_j=\exp(\mathrm i\psi_j)$ for any given real numbers $\theta_i$ and $\psi_j$. At these points
$$
 e^{\tau\varepsilon_i}(u_i-1)\longrightarrow
 \begin{cases}
 \mathrm i\theta_i & \text{if }\varepsilon_i>0,\\
 e^{\mathrm i\theta_i}-1 & \text{if }\varepsilon_i=0,
 \end{cases}
 \qquad e^{-\tau b_j}v_j\longrightarrow e^{\mathrm i\psi_j}.
$$
The limiting tuples are Zariski dense in $\C^N$ as the angles vary. Given finitely many nonzero polynomials as in \eqref{eq:periodcube}, choose the angles so that the sums of their terms of highest weight do not vanish at the limiting tuple. Dividing each polynomial by the $\tau$-th power of the maximum in \eqref{eq:periodcube} gives a nonzero limit. A cluster subnet then gives a point of $\cL_a^0$ with the required values on this finite collection. By compactness, the closed conditions \eqref{eq:periodcube} can be satisfied simultaneously for all polynomials. The map $\varepsilon\mapsto\xi_\varepsilon$ is continuous by \eqref{eq:torusfiber} and injective since $\xi_\varepsilon(u_i-1)=e^{-\varepsilon_i}$, so it embeds the cube $[0,c/2]^r$. Since $|u_1|\to1$ uniformly on $F_{\tau,a}$, we have $\xi(u_1-2)=1$ for every $\xi\in\cL_a^0$. On the other hand, $\mathbb T_w$ contains a seminorm vanishing on $u_1-2$, obtained by substituting $u_1=2$ and taking the Gauss norm with the prescribed weights in the remaining variables. Hence $\cL_a^0\neq\cL_a$ by \eqref{eq:torusfiber}.

It remains to prove the upper bound for the covering dimension. Any finite open cover of $\cL_a$ can be refined by finitely many basic open sets. Collecting their defining evaluations gives a projection $\xi\mapsto(\xi(p_i))_{i=1}^k$ with compact image $\mathcal K\subset[0,R]^k$ for some $R>0$. The basic open sets are pulled back from an open cover of $\mathcal K$, so it suffices to refine the latter with multiplicity at most $r+1$.

For any $r+1$ of these functions, their positive values, after taking logarithms, lie in a finite union of proper affine hyperplanes of $\R^{r+1}$. To see this, take a nontrivial polynomial relation among the $r+1$ chosen functions and the $N-r$ functions $v_j$, which exists since $\dim M=N$. The seminorm extends to the localization at the $f_i$. When all chosen values are positive, at least two distinct monomials of the relation attain the largest value. Their exponents in the chosen functions differ, by the rational independence of the $b_j$, and equating their logarithmic values gives the required hyperplane.

Choose partitions of the coordinate intervals $[0,R]$ of mesh less than $\delta$, with division points in $(0,R)$ chosen so that the logarithms of any $r+1$ division points in distinct coordinates avoid the corresponding hyperplanes. Then no point of $\mathcal K$ lies on $r+1$ dividing planes in distinct coordinates, and by compactness we may choose thin strips about the dividing planes such that no $r+1$ strips meet on $\mathcal K$ and parallel strips are disjoint. In each coordinate, map the complement of the strips to the midpoints of the respective intervals and interpolate linearly across the strips. This moves points by at most $\delta$ in the maximum norm and maps $\mathcal K$ into the $r$-skeleton of the grid with vertices at the midpoints. Triangulate this skeleton compatibly with its faces. The inverse images of the open vertex stars cover $\mathcal K$ with multiplicity at most $r+1$ and diameter at most $4\delta$. Taking $4\delta$ less than a Lebesgue number proves the upper bound. Covering dimension is monotone on closed subspaces, since a finite open cover lifts to a family of open sets in the whole space to which we adjoin the complement of the subspace. As $[0,c/2]^r$ has dimension $r$ \cite{HW41} and both inclusions $[0,c/2]^r\hookrightarrow\cL_a^0\hookrightarrow\cL_a$ have closed image, we obtain $r\leq\dim\cL_a^0\leq\dim\cL_a\leq r$.
\end{proof}

\begin{rem}\label[rem]{rem:allranks}
Every integer from $0$ to $N-1$ occurs as $r(q)$, and hence as $\dim\cL_q^0$, in every nonempty open subset of $\cU$. To see this, choose a nonempty open ball in this subset contained in a single trace chart. The vectors $sL(q)$ with $s>0$ and $q$ in this ball form an open cone. For $1\leq k\leq N$, take a rational vector in this cone, keep its first entry fixed and successively perturb the next $k-1$ entries within the cone so that each is linearly independent over $\Q$ of the preceding ones. The resulting entries span a $\Q$-vector space of dimension $k$, so the lattice of relations has rank $N-k$.
\end{rem}

\subsection{A deformation of the logarithmic limits}\label{sec:deformation}

Under \eqref{eq:torusfiber} we can apply the homotopy of Berkovich and Thuillier \cite[Section~6.1]{Ber90}, \cite[Section~2]{Thu07}. We show that the deformations in different trace coordinates agree on the overlaps.

\begin{proof}[Proof of \Cref{thm:retraction}]
By \Cref{sec:limitdimension} it remains to construct the deformation. For $\xi\in\cL_a$, $0\leq\varrho\leq1$ and a polynomial $Q$, write
$$
 Q\bigl(y_1(1+T_1),\ldots,y_N(1+T_N)\bigr)=\sum_\alpha Q_\alpha(y)T^\alpha,
$$
and define $\Theta_\varrho(\xi)$ on polynomials in $f$ by
\begin{equation}\label{eq:gauss}
 \Theta_\varrho(\xi)(Q(f))=\max_\alpha\varrho^{|\alpha|}\,\xi(Q_\alpha(f)),\qquad 0^0=1.
\end{equation}
For $\varrho=0$ this is $\xi$. For $\varrho>0$ multiplicativity follows from the Gauss norm on polynomials in $T$ over the fraction field of the quotient by the kernel of $Q\mapsto\xi(Q(f))$. Given two nonzero polynomials over this field, choose for each the lexicographically largest index at which the maximum is attained; in the coefficient at the sum of these indices, the corresponding product strictly dominates all remaining terms. Since the values on the $f_i$ are unchanged, \eqref{eq:torusfiber} gives a continuous deformation of $\cL_a$. In the open charts of \Cref{sec:limitdimension} the formula is continuous also as $a$ varies.

Choose any net realizing $\xi$ in \eqref{eq:logpoint}, write $y_\tau=f(z_\tau)$ and for $0<c<1$ consider the polydisks
$$
 D_\tau(c)=\{y:\ |y_i/y_{\tau,i}-1|\leq c\varrho^\tau,\ 1\leq i\leq N\}.
$$
They lie in the sector for large $\tau$, and $\tau^{-1}\log|y|\to w$ uniformly on them. Hence any choice of points in $\iota(D_\tau(c))$ has rescaled Hitchin base points tending to $a$. For $\varrho>0$, the Cauchy inequalities for the coefficients of $Q(y_\tau(1+T))$ and the triangle inequality give
$$
 \lim_\tau\Bigl(\max_{D_\tau(c)}|Q|\Bigr)^{1/\tau}=\max_\alpha\varrho^{|\alpha|}\,\xi(Q_\alpha(f)).
$$
For $\varrho=0$ we evaluate at $y_\tau$. For Laurent polynomials we clear the monomial denominator, whose modulus to the power $1/\tau$ converges uniformly on $D_\tau(c)$ to a positive constant. By \eqref{eq:approximation} we obtain
\begin{equation}\label{eq:disks}
 \Theta_\varrho(\xi)(p)=\lim_\tau\Bigl(\max_{D_\tau(c)}|p\circ\iota|\Bigr)^{1/\tau},\qquad p\in\C[M].
\end{equation}
Indeed, the $\tau$-th roots of the maxima for $p\circ\iota$ and a truncation as in \eqref{eq:approximation} differ by at most $e^{-A}$, since $|x^{1/\tau}-y^{1/\tau}|\leq|x-y|^{1/\tau}$ for $x,y\geq0$ and $\tau\geq1$.

For $\varrho=1$, the maximum of the coefficient seminorms is unchanged by the translation $T_i\mapsto T_i-1$ of the variables, since this translation and its inverse have integral coefficients. Hence, for $Q=\sum_mc_my^m$,
$$
 \Theta_1(\xi)(Q(f))=\max_{c_m\neq0}e^{\langle m,w\rangle},
$$
so $\Theta_1(\xi)=e^{-v_a}$ by \Cref{prop:cone}. The point $e^{-v_a}$ is fixed throughout, because $\Theta_\varrho(\xi)\geq\xi$ by \eqref{eq:disks} and $e^{-v_a}$ is the greatest element of $\cL_a$ by \Cref{prop:greatest}.

Finally, take two charts at $q$. By \Cref{prop:sector} we may restrict both inverse branches to lie over the common ball of directions. On a fixed relative polydisk about $y_\tau$, the logarithmic derivative of the transition map is bounded independently of $\tau$, by \Cref{lem:change} and the Cauchy inequalities, and the same holds for its inverse. Writing $y'_\tau=f'(z_\tau)$ and integrating along segments in logarithmic coordinates gives
$$
 \|f'(\iota(y))/y'_\tau-1\|_\infty\leq C\,\|y/y_\tau-1\|_\infty
$$
on a smaller fixed relative polydisk, with coordinatewise division. Thus, for $0<\varrho<1$ and a sufficiently small fixed $c>0$, the image in $M$ of $D_\tau(c)$ for either chart lies in the image of $D_\tau(1/2)$ for the other chart, for all large $\tau$. Applying \eqref{eq:disks} in both directions gives equality, since the limit does not depend on $c$. At $\varrho=0,1$ the deformations already agree.
\end{proof}

\subsection{The limiting Hitchin map}\label{sec:global}

On the open set of \Cref{thm:retraction}, the growth rates of the traces determine the limiting Hitchin map via the real periods. We extend this map to $\cL_G$ by applying \cite[Theorem~B(1)]{Red} to the finite quotient described below. For affine generators $p_i$ of $\C[M]$ write $R_M=1+\max_i\log^+|p_i|$, with $\log^+u=\log\max\{1,u\}$. In \eqref{eq:logpoint}, $R_M(z_\tau)/\tau\to\max_i\log^+\xi(p_i)>0$ since the $p_i$ generate. Replacing $\tau$ by $\tau/u$ gives $\xi^u$ for $u>0$. Thus the logarithmic boundary, defined using $R_M$ in place of $\tau$, meets each ray in the unique point with $\max_i\log^+\xi(p_i)=1$.

For $0\ne\nu\in\cS_G$ we have $e^{-\nu}\in\cL_G$. Indeed, $\nu$ is negative on some regular function, since otherwise it would have centers both in $M$ and on $D_0$. For positive $\Q$-linearly independent weights at a full crossing, take $z_i=\exp(-\tau w_i)$ in local coordinates and argue as in \eqref{eq:generic}. Such weights are dense in $\cS_G$ by \Cref{thm:pl}, so approximation on finite sets of regular functions with arbitrarily large $\tau$ gives \eqref{eq:logpoint} for every $\nu\ne0$ in the skeleton.

We claim that for $\xi\in\cL_G$ the limit
\begin{equation}\label{eq:limitbase}
 U_G(\xi)=\lim_\tau\tau^{-1}\cdot h(\Psi^{-1}(z_\tau))\in\cA_G\setminus\{0\}
\end{equation}
exists for every net in \eqref{eq:logpoint}, depends continuously on $\xi$ and satisfies $U_G(\xi^u)=u\cdot U_G(\xi)$ for $u>0$. We reduce to a character variety of the closed curve.

Let $\bar G=\PGL_n(\C)$ for $G=\SL_n(\C)$ and $\bar G=\PGL_n(\C)\times\C^\times$ for $G=\GL_n(\C)$. Projectivization, together with the determinant in the latter case, gives a central isogeny with kernel $\mu_n$. Writing $\Gamma=\mathrm{Hom}(\pi_1(X),\mu_n)$, we obtain a finite morphism
\begin{equation}\label{eq:projectivization}
 \varpi:M\longrightarrow M_{\bar G}=M/\Gamma
\end{equation}
onto the component of the ordinary $\bar G$-character variety with lifting obstruction $\zeta$. Indeed, the lifts of the $2g$ handle matrices form a $\Gamma$-torsor before taking conjugacy classes. Their product of commutators is locally constant over the surface relation and independent of the lifts. Taking invariants under $\Gamma$ and simultaneous conjugation in either order gives \eqref{eq:projectivization}. In particular, $M_{\bar G}$ is normal and irreducible.

The characteristic coefficients of $\varphi-\frac1n\tr(\varphi)\id$, together with the trace in the general linear case, identify the Hitchin bases by a weighted homogeneous polynomial isomorphism. This identification is compatible with $\Psi$: the scalar factor $\|\sigma\|^{-2/n}$ in \Cref{sec:nah} disappears on projectivizing, and tensoring the determinant by $\mathcal O_X(-dx)$ of weight $d$ at $x$ gives a Higgs line bundle of degree and weight zero with Higgs field $\tr\varphi$.

Take affine generators $g_i$ of $\C[M_{\bar G}]$ and write $R=1+\max_i\log^+|g_i|$. Then
$$
 \frac{R(\varpi z_\tau)}{\tau}\longrightarrow\mathfrak r(\xi)=\max_i\log^+\xi(\varpi^*g_i)>0 .
$$
Indeed, if all the values $\xi(\varpi^*g_i)$ were at most one, integrality and the strong triangle inequality applied to a monic equation would give $\xi(p)\leq1$ for all $p\in\C[M]$. The logarithmic limit downstairs is given by
$$
 |g(\varpi z_\tau)|^{1/R(\varpi z_\tau)}\longrightarrow\xi(\varpi^*g)^{1/\mathfrak r(\xi)},\qquad g\in\C[M_{\bar G}].
$$
By \cite[Theorem~B(1) and Section~3.3]{Red}, the Hitchin coefficients of degree $j$ divided by $R^j$ extend continuously to this boundary and have no common zero there. Dilating their values at this boundary point by $\mathfrak r(\xi)$ gives \eqref{eq:limitbase} and proves continuity. Replacing $\xi$ by $\xi^u$ fixes the boundary point and multiplies $\mathfrak r(\xi)$ by $u$, proving homogeneity.

Thus $\cL_a=U_G^{-1}(a)$ for $a=s\cdot q$ with $s>0$ and $q\in\cU$. By \eqref{eq:gauss}, $\Theta_{\varrho^u}(\xi^u)=\Theta_\varrho(\xi)^u$ for $u>0$. Thus the maps $\Theta_{\varrho^s}$ on $\cL_{s\cdot q}$ induce a strong deformation retraction of the space of rays over $\cU$ onto $j(\cU)$.

On the rays of the skeleton, $U_G$ induces a map $\overline U_G:\Delta(D_0)\to S(\cA_G)$ with $\overline U_G^{-1}(q)=\{j(q)\}$ for $q\in\cU$ by \Cref{prop:greatest}. Let $B_3$, $c_*$ and $\beta$ be as in the proof of \Cref{cor:extension}. Since $\overline U_G^{-1}(B_3)=j(B_3)$ and $\overline U_G\circ j=\mathrm{id}$ on $B_3$, we have $
\beta=c_*\circ\overline U_G$. As $c_*\simeq\mathrm{id}$, it follows that
$$
\overline U_G\circ\mathrm{ev}_0\circ\Psi
\simeq\beta\circ\mathrm{ev}_0\circ\Psi\simeq\chi
$$
near infinity.


\bigskip

\noindent \textbf{Declaration of generative AI and AI-assisted technologies.} During the preparation of this work, the authors used OpenAI's ChatGPT 6.2 and 6.3 to explore proof strategies, develop and check mathematical arguments, and assist in drafting and revising the manuscript. The authors critically reviewed and edited all AI-assisted output, independently verified all mathematical statements and proofs, and take full responsibility for the content of the article.


\medskip
\linespread{0.965}\selectfont

\end{document}